\documentclass[11pt,reqno]{article}

\ifx\Umathchar\undefined
  \usepackage[T1]{fontenc}
  \usepackage[utf8]{inputenc}
\else
  \usepackage{fontspec}
\fi

\usepackage[margin=1in]{geometry}
\usepackage{amsmath,amssymb,amsthm,amsfonts}
\usepackage{array}
\usepackage{graphicx}
\usepackage{color}
\usepackage{tikz}
\PassOptionsToPackage{hyphens}{url}
\usepackage[unicode=true,psdextra]{hyperref}

\definecolor{coreblue}{rgb}{0.10,0.36,0.68}
\definecolor{lobecrimson}{rgb}{0.76,0.16,0.16}
\definecolor{lobecyan}{rgb}{0.08,0.50,0.64}
\definecolor{escapegreen}{rgb}{0.08,0.54,0.22}
\definecolor{softamber}{rgb}{0.98,0.91,0.87}
\definecolor{softcyan}{rgb}{0.88,0.95,0.98}
\definecolor{softblue}{rgb}{0.91,0.94,0.99}
\definecolor{darkgray}{rgb}{0.32,0.34,0.37}
\definecolor{darkred}{rgb}{0.7, 0.0, 0.0}

\hypersetup{
  colorlinks=true,
  linkcolor=blue,
  citecolor=blue,
  urlcolor=blue
}

\newtheorem{theorem}{Theorem}[section]
\newtheorem{proposition}[theorem]{Proposition}
\newtheorem{lemma}[theorem]{Lemma}
\newtheorem{corollary}[theorem]{Corollary}
\theoremstyle{definition}
\newtheorem{definition}[theorem]{Definition}

\newtheoremstyle{remark}
  {\topsep}{\topsep}{\normalfont}{0pt}{\itshape}{.}{5pt plus 1pt minus 1pt}{}
\theoremstyle{remark}
\newtheorem{remark}[theorem]{Remark}

\newcommand{\R}{\mathbb{R}}
\newcommand{\C}{\mathbb{C}}
\newcommand{\D}{\mathbb{D}}
\newcommand{\Sph}{\mathbb{S}^2}
\newcommand{\dd}{\,\mathrm{d}}
\newcommand{\ind}{\mathbf{1}}
\newcommand{\bmo}{\mathrm{bmo}}
\newcommand{\BMO}{\mathrm{BMO}}
\newcommand{\VMO}{\mathrm{VMO}}

\def\Xint#1{\mathchoice
   {\XXint\displaystyle\textstyle{#1}}%
   {\XXint\textstyle\scriptstyle{#1}}%
   {\XXint\scriptstyle\scriptscriptstyle{#1}}%
   {\XXint\scriptscriptstyle\scriptscriptstyle{#1}}%
   \!\int}
\def\XXint#1#2#3{{\setbox0=\hbox{$#1{#2#3}{\int}$}
     \vcenter{\hbox{$#2#3$}}\kern-.5\wd0}}
\newcommand{\fint}{\Xint-}

\title{\textbf{Logarithmic Scale Separation Between 1D Directional and 3D Volumetric Sparseness in Critical Navier--Stokes Vorticity Fields}}
\author{Zoran Gruji\'c\\
\small \texttt{zgrujic@uab.edu}}
\date{\today}

\begin{document}

\maketitle

\begin{abstract}
We investigate the quantitative relationship between the scale of one-sided one-dimensional (1D) directional $\delta$-sparseness, $r_{1\mathrm{D}}^+$, and the scale of three-dimensional (3D) volumetric $\delta$-sparseness, $R_{3\mathrm{D}}$, for super-level sets of vector fields in $\R^3$, establishing sharp directional-to-volumetric bounds and canonical prototypes exhibiting logarithmic scale separation $r_{1\mathrm{D}}^+ \ll R_{3\mathrm{D}}$. We then specialize to a dynamic build-up on $(t_0, T^*)$ toward a putative critical spatial point singularity of the 3D unforced incompressible Navier--Stokes equations ($|\omega(x,t)| = \mathcal{O}(|x|^{-2}) \in L^\infty_t L^{3/2,\infty}_x(\R^3)$), where 3D volumetric sparseness faces a borderline scaling stalemate with spatial analyticity. Across standard, physically plausible 3D singular candidate geometries -- compressed nodal layers, direction collars, swirling tornado eyes, curved braids, Lundgren spirals, and traveling dipole fronts -- solenoidality ($\nabla\cdot\omega = 0$) and incompressibility ($\operatorname{tr} S = 0$) force the signed vorticity components $\omega_i^\pm$ and intrinsic directional projections $\omega \cdot \xi(x_0, s)$ into sub-critical 1D directional sparseness $r_{1\mathrm{D}}^+ \ll R_{3\mathrm{D}}$. Whenever this scale separation reaches the inner peak scale, $r_{1\mathrm{D}}^+$ drops strictly below the spatial analyticity radius, closing an unconditional escape-time regularity contraction without smallness assumptions.
\end{abstract}

\tableofcontents

\section{Introduction}
\label{sec:intro}

Investigating possible singularity formation in the three-dimensional (3D) unforced incompressible Navier--Stokes equations (NSE) has been a central problem in mathematical physics. Under the natural scaling symmetry $u_\lambda(x,t) = \lambda u(\lambda x, \lambda^2 t)$ and $\omega_\lambda(x,t) = \lambda^2 \omega(\lambda x, \lambda^2 t)$ for the velocity $u$ and vorticity $\omega = \nabla \times u$, the regularity problem is structurally super-critical: a persistent scaling gap separates the a priori Leray kinetic energy bound $u \in L^\infty_t L^2_x \cap L^2_t \dot{H}^1_x$ from scaling-invariant regularity classes such as $u \in L^\infty_t L^3_x(\R^3)$ \cite{ESS03} or its weak-type Lorentz endpoint $u \in L^\infty_t L^{3,\infty}_x(\R^3)$, corresponding at the vorticity level to $\omega \in L^\infty_t L^{3/2,\infty}_x(\R^3)$.

Over the past three decades, two complementary geometric-analytic programs have sought to bridge or bypass this scaling barrier by exploiting the fine spatial structure of regions of intense vorticity:
\begin{enumerate}
\item \emph{Directional Coherence of Vorticity:} Starting with the foundational work of Constantin and Fefferman \cite{CF93}, who showed that Lipschitz coherence of the vorticity direction $\xi(x,t) := \omega(x,t)/|\omega(x,t)|$ regularizes the principal-value Biot--Savart kernel in the vortex-stretching rate $\alpha = \xi \cdot S \xi$, successive refinements lowered the regularity threshold to $\frac{1}{2}$-H\"older continuity \cite{BVB02}, arbitrary uniform continuity for Type I flows \cite{GM11}, spatially localized $\bmo$ and $L\log L$ bounds \cite{GR04,Gru09,GG10,BG15,BVGG16,DFGX20}, and, most recently, logarithmic decay of local mean oscillations $\xi \in \bmo_{1/|\log r|}$ in the companion two-part framework \cite{Gru26a,Gru26b}.
\item \emph{Spatial Analyticity and the $Z_\alpha$ Super-Level Sparseness Program:} Initiated in \cite{Gru01,Gru13} and developed in \cite{FGL17,BFG18,RBB+21,Gru22,AB22,GX24,FG25}, this framework combines local-in-time Gevrey and $L^\infty$ spatial analyticity estimates \cite{FT89,GK98,Gub10} with the harmonic measure maximum principle \cite{Ran95,Sol99}. Prior to a putative singular time $T^*$, each vorticity component $\omega_i(\cdot, s)$ extends holomorphically along active escape-time windows to a uniform complex tube of spatial analyticity radius $\rho_{\mathrm{anal}}(s) \asymp c\,\nu^{1/2} M(s)^{-1/2}$, where $M(s) := \|\omega(\cdot, s)\|_{L^\infty(\R^3)}$ and $M_\infty(s) := \max_{1\le i\le 3}\|\omega_i(\cdot, s)\|_{L^\infty(\R^3)}$ (with $c = (\nu/C_L)^{1/2}$ when anchored directly in the critical Lorentz bound below). Whenever the super-level sets of intense vorticity are $\delta$-sparse at a spatial scale $r_s \le \rho_{\mathrm{anal}}(s)$, subharmonic majorization produces a strict $L^\infty$ contraction at escape times that prevents blow-up.
\end{enumerate}

To bring the core difficulty into sharp focus, consider a dynamic build-up as $t \uparrow T^*$ toward a \emph{critical spatial point singularity}, in which the vorticity concentrates at the scaling-invariant rate $|\omega(x,t)| = \mathcal{O}(|x|^{-2})$ across an expanding annular region $\mathcal{A}(t) = \{l(t) < |x| < R_0\}$ regularized below the inner scale $l(t) \asymp \nu^{1/2} M(t)^{-1/2} \to 0^+$. This profile inhabits the critical Lorentz space $\omega \in L^\infty_t L^{3/2,\infty}_x(\R^3)$, where the global super-level volume obeys $|\{|\omega(\cdot, t)| > \lambda\}|_3 \le C_L^{3/2}\lambda^{-3/2}$. Along active escape-time windows at any threshold $\lambda(s) = \alpha M_\infty(s)$ proportional to the peak, the scale $R_{3\mathrm{D}}$ of \emph{3D volumetric $\delta$-sparseness} on volumetrically saturated cores scales as $R_{3\mathrm{D}} \asymp C_L^{1/2} M_\infty(s)^{-1/2}$, carrying the exact same $-1/2$ exponent as the Lorentz-anchored spatial analyticity radius $\rho_{\mathrm{anal}}(s) \asymp (\nu/C_L^{1/2}) M_\infty(s)^{-1/2}$. Consequently, 3D volumetric sparseness encounters a borderline scaling stalemate: unless the critical Lorentz constant $C_L$ is assumed small relative to viscosity $\nu$, $R_{3\mathrm{D}}$ can exceed $\rho_{\mathrm{anal}}(s)$, stalling any purely volumetric contraction argument.

The point of departure of the present paper is that 1D complexified harmonic-measure majorization does \emph{not} require 3D volumetric sparseness on balls $B_R(x_0)$, nor even symmetric two-sided 1D sparseness. Instead, it requires only \emph{existential one-sided 1D directional $\delta$-sparseness} -- the existence of a \emph{single} unit escape direction $e_* \in \Sph$ along which the one-sided ray intersection length $|S \cap I_r^+(x_0; e_*)|_1 \le \delta r$ (or centered length $|S \cap I_r(x_0; e_*)|_1 \le 2\delta r$) falls below threshold at a scale $r = r_{1\mathrm{D}}^+(x_0) \le r_{1\mathrm{D}}(x_0)$ -- and, moreover, applies independently both to the \emph{six signed Cartesian vorticity components} $\omega_i^\pm = \max(\pm\omega_i, 0)$ ($i \in \{1,2,3\}$) \cite{Gru13,BFG18,Gru22} and to the intrinsic $SO(3)$-covariant projection $\omega(\cdot, s) \cdot \xi(x_0, s)$ frozen at each test point $x_0$. Writing $r_{1\mathrm{D}}^+(x_0, s; \omega_i^\pm)$ and $R_{3\mathrm{D}}(x_0, s; \omega_i^\pm)$ for the $\delta$-sparseness scales of the super-level set $\{\omega_i^\pm(\cdot, s) > \alpha M_\infty(s)\}$, any logarithmic -- or Karamata slowly varying -- scale separation across the near-peak zone of the form
\begin{equation}
\label{eq:intro-log-gap}
r_{1\mathrm{D}}^+\big(x_0, s; \omega_i^\pm\big) \;\lesssim\; \frac{R_{3\mathrm{D}}\big(x_0, s; \omega_i^\pm\big)}{\big|\log R_{3\mathrm{D}}\big(x_0, s; \omega_i^\pm\big)\big|^\gamma} \;\ll\; R_{3\mathrm{D}}\big(x_0, s; \omega_i^\pm\big) \qquad (\gamma > 0)
\end{equation}
asymptotically breaks the critical scaling stalemate as $M_\infty(s) \to \infty$, driving $r_{1\mathrm{D}}^+ / \rho_{\mathrm{anal}}(s) \lesssim (\log M_\infty(s))^{-\gamma} \to 0$ and closing the regularity bootstrap unconditionally with respect to $\|\omega\|_{L^{3/2,\infty}}$.

The purpose of this work is threefold: (i) to develop the sharp harmonic-analytic theory and canonical prototypes governing logarithmic separations $r_{1\mathrm{D}}^+ \le r_{1\mathrm{D}} \ll R_{3\mathrm{D}}$ in $\R^3$; (ii) to demonstrate how solenoidality ($\nabla\cdot\omega = 0$) and velocity incompressibility ($\operatorname{tr} S = 0$) generate signed nodal, collar, and chimney structures whose compression, shear, or winding enforces $r_{1\mathrm{D}}^+ \ll R_{3\mathrm{D}}$ (and polynomial sub-criticality $r_{1\mathrm{D}}^+ \ll \rho_{\mathrm{anal}}$ in two-scale rings) across candidate 3D singular vortex geometries (including the recent two-scale and one-scale axisymmetric traveling wave profiles of Hou and Huang \cite{HH22,HH23,Hou23}); and (iii) to establish an intrinsic $SO(3)$-covariant and signed-component spatial analyticity bootstrap that unconditionally rules out finite-time blow-up whenever sub-critical one-sided 1D directional sparseness persists across the inner near-peak zone, without any critical Lorentz smallness hypotheses. The classification, kinematic/dynamic elimination, and singularity-selection analysis of residual ``1D-rigid'' configurations ($r_{1\mathrm{D}}^+ \asymp R_{3\mathrm{D}}$) that resist straight-ray directional escape are carried out in the companion study \cite{Gru26d}.

More specifically, our analysis proceeds in three stages:
\begin{enumerate}
\item \textbf{Spherical Bathtub Theory, Directional Maximal Bounds, and Canonical Prototypes (Sections~\ref{sec:sparseness-scales} and \ref{sec:prototypes}).} In Section~\ref{sec:sparseness-scales}, we establish the existence of optimal escape directions $e_*^+(x_0, r), e_*(x_0, r) \in \Sph$ and Lipschitz scale continuity of the directional minimum densities (Lemma~\ref{lem:attainment}), prove exact dimension-free 1D-to-3D weak-$(1,1)$ constant transfers and multi-scale segment upgrades via Riesz's Rising Sun Lemma \cite{Rie32} and Melas's centered maximal constant $C_{\mathrm{Melas}} = \frac{11+\sqrt{61}}{12}$ \cite{Mel03} (Proposition~\ref{prop:rising-sun-upgrade}), and derive exponential and algebraic 1D sparseness bounds from local directional $\BMO_{e,R}$ and log-weighted $\bmo_{1/|\log r|}$ semi-norms \cite{JN61,GG10,Gru26a} (Proposition~\ref{prop:JN-sparseness}). We then prove the raywise and spherical bathtub sandwich (Theorem~\ref{thm:bathtub} and Corollary~\ref{cor:antipodal-sandwich}), along with an exact radial integration-by-parts identity showing that at any finite first hitting scale $r_* \in (0, \infty)$ where the spherical-average 1D density reaches $\delta$, the outer-shell factor of $3$ vanishes identically ($\delta_3(x_0, r_*) \le \overline{\delta}_1(x_0, r_*)$). Consequently, $r_{1\mathrm{D}}^+ \le r_{1\mathrm{D}} \ll R_{3\mathrm{D}}$ is governed purely by angular anisotropy between $\min_{e\in\Sph}\delta_1^+(e)$ and $\fint_{\Sph}\delta_1^+(e)\dd\sigma(e)$. Section~\ref{sec:prototypes} realizes this mechanism in four explicit prototypes: real-analytic Lorentzian polar-depleted potentials (Proposition~\ref{prop:log-algebraic}), Karamata slowly varying modulations \cite{BGT87} (Corollary~\ref{cor:karamata}), genuine unweighted $\BMO(\R^3)$ lattice potentials (Proposition~\ref{prop:BMO-prototype}), and fixed flaring horns and thin planar/cylindrical escape channels (Proposition~\ref{prop:fixed-sets}).
\item \textbf{Dynamic Critical Build-Up, Exact Spherical Hodge--Biot--Savart Calculus, and Six 3D Vortex Geometries (Sections~\ref{sec:critical-nse} and \ref{sec:configurations}).} In Section~\ref{sec:critical-nse}, we formalize the dynamic build-up on $(t_0, T^*)$ in a translating frame without imposing artificial sub-scale gradient bounds (Definition~\ref{def:dynamic-buildup} and Remark~\ref{rem:scale-invariant-smoothness}), record Biot--Savart, Constantin--Fefferman, and sharp Lorentz--$L^\infty$ interpolation bounds (Lemmas~\ref{lem:lorentz-biot-savart} and \ref{lem:lorentz-supremum-interp}), and exploit the exact cancellation between the 3D spherical Jacobian $r^2$ and the critical envelope $r^{-2}$ to establish both a spherical Hodge--de Rham characterization of $\nabla\cdot\omega = 0$ (Proposition~\ref{prop:solenoidal-char}) and an exact sphere-local poloidal/toroidal Biot--Savart inversion paired with the global $(x\cdot\omega)$ moment PDE (Proposition~\ref{prop:spherical-hodge-bs}). In Section~\ref{sec:configurations}, we prove $r_{1\mathrm{D}}^+ \ll R_{3\mathrm{D}}$ across six canonical 3D fluid configurations: biaxial strain nodal interfaces and dipole tongues for $\omega_i^\pm$ \cite{Kid85,Ash87,Pel01} (Proposition~\ref{prop:config1-nodal}); equatorial direction collars $\{\xi\cdot e_i = 0\}$ even when $|\omega| = C_0|x|^{-2}$ is completely isotropic (Proposition~\ref{prop:config2-collar}); axisymmetric swirling vortices with a Type-II depleted tornado eye \cite{CSTY09,KNSS09} (Proposition~\ref{prop:config3-tornado}); curved inter-braid channels governed by a three-tier chord--sagitta hierarchy $w \ll r_{1\mathrm{D}}^+ \asymp \sqrt{w/\kappa} \ll R_{3\mathrm{D}}$ \cite{MK19a,Gru25} (Proposition~\ref{prop:chord-sagitta}); logarithmically wound Lundgren spiral sheets \cite{Lun82} (Proposition~\ref{prop:config5-lundgren}); and both the two-scale and one-scale axisymmetric traveling wave/dipole front geometries of Hou and Huang \cite{HH22,HH23,Hou23} (Propositions~\ref{prop:hou-huang-twoscale} and \ref{prop:onescale-dipole}).
\item \textbf{Intrinsic $SO(3)$-Covariant One-Sided Harmonic-Measure Bootstrap Closure (Section~\ref{sec:analyticity-bootstrap}).} Combining $L^\infty \cap L^2$ vorticity complexification anchored in Lemma~\ref{lem:lorentz-supremum-interp} \cite{GK98,BFG18,ONe63} (Theorem~\ref{thm:vorticity-analyticity}) with subharmonic majorization \cite{Ran95} applied to the \emph{harmonic real part} $\operatorname{Re}(f_0 \cdot W)$ on slit discs and Solynin's sharp polarization constants $h_*(\delta) = \frac{2}{\pi}\arcsin\frac{1-\delta^2}{1+\delta^2}$ (two-sided) and $h_*^+(\delta) = \frac{2}{\pi}\arcsin\frac{1-\delta}{1+\delta}$ (one-sided) \cite{Sol99} (Lemma~\ref{lem:ransford-solynin}), Theorem~\ref{thm:bootstrap-closure} proves at escape times that one-sided sub-criticality \eqref{eq:intro-log-gap} at the peak scale rules out blow-up for every $\delta \in (0, 1)$, unifying magnitude troughs and orthogonal rotational collars without any $\sqrt{3}$ vector-norm loss or Lorentz smallness hypothesis.
\end{enumerate}

The remainder of the paper is organized following the three stages above, concluding in Section~\ref{sec:conclusions} with a synthesis of the complementarity between directional coherence and one-sided 1D sparseness, a structural comparison between signed projections and the unsigned vorticity magnitude, and an outlook on residual 1D-rigid geometries \cite{Gru26d}.

\section{Quantitative Sparseness Scales and the Spherical Bathtub Sandwich}
\label{sec:sparseness-scales}

We begin by developing the sharp real-variable and geometric inequalities relating 1D directional densities, local directional maximal operators, local directional $\BMO$ spaces, and 3D volumetric densities in $\R^3$.

\subsection{Definitions of 1D Directional and 3D Volumetric Sparseness}

Let $S \subset \R^3$ be a Borel measurable set (in applications, an open super-level set $S_\lambda = \{x \in \R^3 : \allowbreak |f(x)| > \lambda\}$ or a signed component super-level set $S_\lambda^{i,\pm} = \{x \in \R^3 : \allowbreak f_i^\pm(x) > \lambda\}$ of a continuous vector field $f$). Given a reference point $x_0 \in \R^3$, a spatial scale $r > 0$, and a unit direction vector $e \in \Sph$, we denote the one-sided open ray segment and the centered open line segment by
\begin{equation}
\label{eq:segments}
I_r^+(x_0; e) := \{x_0 + t e : t \in (0, r)\}, \qquad I_r(x_0; e) := \{x_0 + t e : t \in (-r, r)\}.
\end{equation}
We write $|E|_1 = \mathcal{H}^1(E)$ for 1D length (Hausdorff measure) along a line, $\sigma$ for the standard surface measure on the unit sphere $\Sph$ (with $|\Sph|_2 = \sigma(\Sph) = 4\pi$), and $|U|_3 = \mathcal{L}^3(U)$ for 3D Lebesgue volume, where $B_R(x_0) = \{x \in \R^3 : |x - x_0| < R\}$ has volume $|B_R(x_0)|_3 = \frac{4}{3}\pi R^3$.

\begin{definition}[Directional and Volumetric Densities and First Sparseness Scales]
\label{def:sparseness-scales}
Fix a sparseness threshold $\delta \in (0,1)$ and a reference point $x_0 \in \R^3$.
\begin{enumerate}
\item[(i)] The \emph{one-sided 1D directional density}, \emph{centered 1D directional density}, and \emph{3D volumetric density} of $S$ around $x_0$ are defined for $r, R > 0$ and $e \in \Sph$ by
\begin{equation}
\label{eq:densities}
\begin{aligned}
\delta_1^+(e; x_0, r) &:= \frac{|S \cap I_r^+(x_0; e)|_1}{r}, \qquad
\delta_1(e; x_0, r) := \frac{|S \cap I_r(x_0; e)|_1}{2r}, \\
\delta_3(x_0, R) &:= \frac{|S \cap B_R(x_0)|_3}{|B_R(x_0)|_3}.
\end{aligned}
\end{equation}
We say that $S$ is \emph{1D $\delta$-sparse around $x_0$ at scale $r$ in direction $e$} if $\delta_1(e; x_0, r) \le \delta$ (respectively, \emph{one-sidedly 1D $\delta$-sparse} if $\delta_1^+(e; x_0, r) \le \delta$), and \emph{3D $\delta$-sparse around $x_0$ at scale $R$} if $\delta_3(x_0, R) \le \delta$ (cf.~\cite{Gru13,BFG18,Gru22}).
\item[(ii)] The \emph{first scales of existential 1D $\delta$-sparseness} (one-sided and centered) and the \emph{first scale of 3D volumetric $\delta$-sparseness} at $x_0$ are defined by
\begin{align}
\label{eq:r1D-def}
r_{1\mathrm{D}}^+(x_0) &:= \inf\left\{ r > 0 : \inf_{e \in \Sph} \delta_1^+(e; x_0, r) \le \delta \right\}, \\
\label{eq:r1D-centered-def}
r_{1\mathrm{D}}(x_0) &:= \inf\left\{ r > 0 : \inf_{e \in \Sph} \delta_1(e; x_0, r) \le \delta \right\}, \\
\label{eq:R3D-def}
R_{3\mathrm{D}}(x_0) &:= \inf\left\{ R > 0 : \delta_3(x_0, R) \le \delta \right\},
\end{align}
with the convention $\inf \emptyset := +\infty$.
\end{enumerate}
\end{definition}

Note immediately from \eqref{eq:segments}--\eqref{eq:densities} that for every $e \in \Sph$ and $r > 0$, the centered density is the antipodal average of the one-sided densities:
\begin{equation}
\label{eq:antipodal-average}
\delta_1(e; x_0, r) = \frac{\delta_1^+(e; x_0, r) + \delta_1^+(-e; x_0, r)}{2}.
\end{equation}
Consequently, $\inf_{e \in \Sph} \delta_1^+(e; x_0, r) \le \inf_{e \in \Sph} \delta_1(e; x_0, r) \le \frac{1}{2}\big(1 + \inf_{e \in \Sph} \delta_1^+(e; x_0, r)\big)$, and therefore $r_{1\mathrm{D}}^+(x_0) \le r_{1\mathrm{D}}(x_0)$ always holds. Before proceeding, we verify that for open super-level sets around an active point $x_0 \in S$, the directional infima in \eqref{eq:r1D-def}--\eqref{eq:r1D-centered-def} are genuine minima attained at optimal escape directions $e_*^+(x_0, r), e_*(x_0, r) \in \Sph$, and the scales $r_{1\mathrm{D}}^+(x_0), r_{1\mathrm{D}}(x_0), R_{3\mathrm{D}}(x_0)$ are strictly positive and attained whenever finite.

\begin{lemma}[Existence of Optimal Escape Directions and Positivity of Sparseness Scales]
\label{lem:attainment}
Let $S \subsetneq \R^3$ be a proper open set and let $x_0 \in S$ (if $S = \R^3$, all densities equal $1$ and all sparseness scales equal $+\infty$).
\begin{enumerate}
\item[(i)] There exists $r_0 = \operatorname{dist}(x_0, \partial S) > 0$ such that $B_{r_0}(x_0) \subset S$. Consequently, $\delta_1^+(e; x_0, r) = \delta_1(e; x_0, r) = \delta_3(x_0, r) = 1$ for all $r \in (0, r_0]$ and $e \in \Sph$, so that
\begin{equation}
\label{eq:lower-r0}
r_{1\mathrm{D}}^+(x_0) \ge \frac{r_0}{\delta} > 0, \qquad r_{1\mathrm{D}}(x_0) \ge \frac{r_0}{\delta} > 0, \qquad R_{3\mathrm{D}}(x_0) \ge \frac{r_0}{\delta^{1/3}} > 0.
\end{equation}
\item[(ii)] For every $r > 0$, the functions $e \mapsto \delta_1^+(e; x_0, r)$ and $e \mapsto \delta_1(e; x_0, r)$ are lower semicontinuous on $\Sph$ (and continuous whenever $\partial S \cap \partial B_\rho(x_0)$ has $\mathcal{H}^2$-measure zero for a.e.~$\rho \in (0, r)$). In particular, there always exist optimal escape directions $e_*^+(x_0, r), e_*(x_0, r) \in \Sph$ such that
\begin{equation}
\delta_1^+\big(e_*^+(x_0, r); x_0, r\big) = \min_{e \in \Sph} \delta_1^+(e; x_0, r), \qquad \delta_1\big(e_*(x_0, r); x_0, r\big) = \min_{e \in \Sph} \delta_1(e; x_0, r),
\end{equation}
and the minimum functions $r \mapsto \min_{e \in \Sph} \delta_1^+(e; x_0, r)$ and $r \mapsto \min_{e \in \Sph} \delta_1(e; x_0, r)$ are Lipschitz continuous on $(0, \infty)$ with Lipschitz constant $1/r_0$. In particular, whenever $r_{1\mathrm{D}}^+(x_0) < \infty$ (respectively $r_{1\mathrm{D}}(x_0) < \infty$ or $R_{3\mathrm{D}}(x_0) < \infty$), the infimum in \eqref{eq:r1D-def}--\eqref{eq:R3D-def} is attained with equality $\min_{e \in \Sph} \delta_1^+(e; x_0, r_{1\mathrm{D}}^+(x_0)) = \delta$ (respectively $\min_{e \in \Sph} \delta_1(e; x_0, r_{1\mathrm{D}}(x_0)) = \delta$, $\delta_3(x_0, R_{3\mathrm{D}}(x_0)) = \delta$).
\end{enumerate}
\end{lemma}

\begin{proof}
(i) Since $S$ is open and $x_0 \in S$, $r_0 := \operatorname{dist}(x_0, \partial S) > 0$ and $B_{r_0}(x_0) \subset S$. For any $r > r_0$ and $e \in \Sph$, $I_{r_0}^+(x_0; e) \subset S \cap I_r^+(x_0; e)$, so $\delta_1^+(e; x_0, r) \ge r_0/r$. Setting $r_0/r \le \delta$ forces $r \ge r_0/\delta$, and similarly $B_{r_0}(x_0) \subset S \cap B_R(x_0)$ forces $\delta_3(x_0, R) \ge (r_0/R)^3$, yielding \eqref{eq:lower-r0}.

(ii) Fix $r > 0$. Because $S$ is open, its indicator function $\ind_S$ is lower semicontinuous on $\R^3$: for any sequence $e_n \to e$ in $\Sph$ and every $t \in (0, r)$, $\liminf_{n\to\infty} \ind_S(x_0 + t e_n) \ge \ind_S(x_0 + te)$. Fatou's lemma then gives $\liminf_{n\to\infty} \delta_1^+(e_n; x_0, r) \ge \delta_1^+(e; x_0, r)$, so $e \mapsto \delta_1^+(e; x_0, r)$ and $e \mapsto \delta_1(e; x_0, r)$ are lower semicontinuous on the compact sphere $\Sph$ and therefore attain their minima on $\Sph$. When $\partial S \cap \partial B_t(x_0)$ has $\mathcal{H}^2$-measure zero for a.e.~$t \in (0,r)$, $\ind_S(x_0 + t e_n) \to \ind_S(x_0 + te)$ for a.e.~$t \in (0,r)$ and bounded convergence gives full continuity. Finally, both densities equal $1$ on $(0, r_0]$, while for $r_1, r_2 \ge r_0$ and any $e \in \Sph$,
\[
\big|\delta_1^+(e; x_0, r_1) - \delta_1^+(e; x_0, r_2)\big| \le \frac{|r_1 - r_2|}{\max(r_1, r_2)} \le \frac{|r_1 - r_2|}{r_0},
\]
which passes to the minimum over $e \in \Sph$ on $(0, \infty)$ (and similarly for $\delta_1$). Since $\min_{e \in \Sph} \delta_1^+(e; x_0, r_0) = \min_{e \in \Sph} \delta_1(e; x_0, r_0) = \delta_3(x_0, r_0) = 1 > \delta$ and all three scale profiles are continuous on $[r_0, \infty)$, each infimum in \eqref{eq:r1D-def}--\eqref{eq:R3D-def} is attained with equality whenever finite.
\end{proof}

\subsection{Local Directional Maximal Operators and the Rising Sun Multi-Scale Upgrade}

Fixed-scale 1D sparseness at scale $R$ controls the single average $A_{e,R}(\ind_S)(x_0) := \delta_1(e; x_0, R)$, whereas multi-scale harmonic analysis arguments often require control across all sub-scales $0 < r \le R$. For a locally integrable function $f : \R^3 \to \R$, a direction $e \in \Sph$, and a localization scale $R > 0$, we define the \emph{centered and one-sided local directional maximal operators}:
\begin{equation}
\label{eq:dir-maximal}
M_{e,R}f(x) := \sup_{0 < r \le R} \frac{1}{2r}\int_{-r}^{r} |f(x + te)| \dd t, \qquad M_{e,R}^+ f(x) := \sup_{0 < r \le R} \frac{1}{r}\int_{0}^{r} |f(x + te)| \dd t.
\end{equation}
Thus $M_{e,R}(\ind_S)(x_0) = \sup_{0 < r \le R} \delta_1(e; x_0, r)$ and $M_{e,R}^+(\ind_S)(x_0) = \sup_{0 < r \le R} \delta_1^+(e; x_0, r)$ encode \emph{uniform multi-scale 1D sparseness} up to scale $R$.

Because $M_{e,R}$ and $M_{e,R}^+$ act purely along 1D fibers parallel to a fixed $e \in \Sph$, decomposing $\R^3 = e^\perp \oplus \R e$ avoids both 3D Vitali/Besicovitch covering losses \cite{Ste93,SS83} and the $L\log L$ losses of multi-parameter strong maximal operators \cite{CF75}, transferring the sharp 1D weak-$(1,1)$ constants of Riesz \cite{Rie32} and Melas \cite{Mel03} directly to $\R^3$. Moreover, it upgrades fixed-scale 1D $\delta$-sparseness at scale $R$ to uniform multi-scale 1D $\eta$-sparseness across nearly the entire segment.

\begin{proposition}[1D-to-3D Constant Transfer and Rising Sun Multi-Scale Upgrade]
\label{prop:rising-sun-upgrade}
Fix $e \in \Sph$ and $R > 0$.
\begin{enumerate}
\item[(i)] \emph{(Exact 1D-to-3D Weak-$(1,1)$ Transfer.)} For every $f \in L^1(\R^3)$, $\lambda > 0$, and truncation parameter $\gamma \in [0, 1)$, setting $S_{\gamma\lambda} = \{x \in \R^3 : |f(x)| > \gamma\lambda\}$ and $C_{\mathrm{Melas}} := \frac{11 + \sqrt{61}}{12} \approx 1.56752$,
\begin{align}
\label{eq:3D-rising-sun}
\big|\{x \in \R^3 : M_{e,R}^+ f(x) > \lambda\}\big|_3 &\le \frac{1}{(1-\gamma)\lambda} \int_{S_{\gamma\lambda}} |f(x)| \dd x, \\
\label{eq:3D-melas}
\big|\{x \in \R^3 : M_{e,R} f(x) > \lambda\}\big|_3 &\le \frac{C_{\mathrm{Melas}}}{(1-\gamma)\lambda} \int_{S_{\gamma\lambda}} |f(x)| \dd x.
\end{align}
\item[(ii)] \emph{(Multi-Scale Sparseness Upgrade Along a Segment.)} Suppose $S \subset \R^3$ is 1D $\delta$-sparse at scale $R$ around $x_0$ in direction $e$, i.e.~$\delta_1(e; x_0, R) \le \delta$. Then for any target threshold $\eta \in (\delta, 1)$, the subset of points $x_0 + se \in I_R(x_0; e)$ where uniform multi-scale 1D $\eta$-sparseness fails for sub-segments contained in $I_R(x_0; e)$ satisfies
\begin{align}
\label{eq:upgrade-onesided}
\frac{1}{2R} \Big|\Big\{s \in (-R, R) : \sup_{0 < r \le R - s} \delta_1^+(e; x_0 + se, r) > \eta \Big\}\Big|_1 &\le \frac{\delta}{\eta}, \\
\label{eq:upgrade-centered}
\frac{1}{2R} \Big|\Big\{s \in (-R, R) : \sup_{0 < r \le R - |s|} \delta_1(e; x_0 + se, r) > \eta \Big\}\Big|_1 &\le C_{\mathrm{Melas}}\,\frac{\delta}{\eta}.
\end{align}
In particular, if $S$ satisfies $\delta_1(e; x_0, 2R) \le \delta$ on the doubled segment $I_{2R}(x_0; e)$, then for every $s \in (-R, R)$ outside an exceptional set of relative 1D measure at most $2 C_{\mathrm{Melas}} \delta/\eta$, $S$ is uniformly 1D $\eta$-sparse across \emph{all} scales $r \in (0, R]$ around $x_0 + se$: $M_{e,R}(\ind_S)(x_0 + se) \le \eta$.
\end{enumerate}
\end{proposition}

\begin{proof}
(i) Decompose $|f| = |f|\ind_{S_{\gamma\lambda}} + |f|\ind_{S_{\gamma\lambda}^c}$. Since $M_{e,R}(|f|\ind_{S_{\gamma\lambda}^c}) \le \gamma\lambda$ pointwise, $\{M_{e,R} f > \lambda\} \subset \{M_{e,R}(|f|\ind_{S_{\gamma\lambda}}) > (1-\gamma)\lambda\}$ (and identically for $M_{e,R}^+$). Writing $x = y + se$ with $y \in e^\perp \cong \R^2$ and $s \in \R$, the fiber function $g_y(s) := |f(y + se)|\ind_{S_{\gamma\lambda}}(y + se)$ belongs to $L^1(\R)$ for $\mathcal{H}^2$-a.e.~$y \in e^\perp$, and $M_{e,R}(|f|\ind_{S_{\gamma\lambda}})(y + se) \le M_{1\mathrm{D}} g_y(s)$, where $M_{1\mathrm{D}}$ is the global 1D Hardy--Littlewood maximal operator on $\R$ \cite{HL30}. For the one-sided operator $M_{1\mathrm{D}}^+ g_y(s) = \sup_{h>0} \frac{1}{h}\int_s^{s+h} g_y(\tau)\dd\tau$, Riesz's Rising Sun Lemma \cite{Rie32} decomposes the open set $E_y := \{s \in \R : \allowbreak M_{1\mathrm{D}}^+ g_y(s) > (1-\gamma)\lambda\} = \bigsqcup_k (a_k, b_k)$ into disjoint open intervals satisfying $\int_{a_k}^{b_k} g_y(\tau)\dd\tau = (1-\gamma)\lambda (b_k - a_k)$, whence $|E_y|_1 = \frac{1}{(1-\gamma)\lambda}\int_{E_y} g_y(\tau)\dd\tau \le \frac{1}{(1-\gamma)\lambda}\|g_y\|_{L^1(\R)}$. For the centered 1D operator $M_{1\mathrm{D}}$, Melas's theorem \cite{Mel03} gives $|\{s \in \R : \allowbreak M_{1\mathrm{D}} g_y(s) > (1-\gamma)\lambda\}|_1 \le \frac{C_{\mathrm{Melas}}}{(1-\gamma)\lambda}\|g_y\|_{L^1(\R)}$. Integrating over $y \in e^\perp$ via Fubini's theorem (Cavalieri's principle) yields \eqref{eq:3D-rising-sun} and \eqref{eq:3D-melas} (where continuity in $r$ reduces the suprema in \eqref{eq:dir-maximal} to rational $r \in (0, R]\cap\mathbb{Q}$, ensuring $\mathcal{L}^3$-measurability).

(ii) Define the localized 1D indicator $\phi(s) := \ind_{S \cap I_R(x_0; e)}(x_0 + se)$ for $s \in \R$, which is supported in $(-R, R)$ and satisfies $\|\phi\|_{L^1(\R)} = |S \cap I_R(x_0; e)|_1 = 2R\,\delta_1(e; x_0, R) \le 2R\delta$. For any $s \in (-R, R)$ and any scale $0 < r \le R - s$, the ray segment $I_r^+(x_0 + se; e) = \{x_0 + \tau e : \tau \in (s, s+r)\}$ is contained entirely inside $I_R(x_0; e)$, so $\delta_1^+(e; x_0 + se, r) = \frac{1}{r}\int_s^{s+r} \phi(\tau)\dd\tau$. Thus
\[
\sup_{0 < r \le R - s} \delta_1^+(e; x_0 + se, r) \le M_{1\mathrm{D}}^+ \phi(s).
\]
Applying Riesz's Rising Sun inequality \cite{Rie32} at threshold $\eta$ gives $|\{s \in (-R, R) : M_{1\mathrm{D}}^+ \phi(s) > \eta\}|_1 \le \frac{1}{\eta}\|\phi\|_{L^1(\R)} \le \frac{2R\delta}{\eta}$, and dividing by $2R$ yields \eqref{eq:upgrade-onesided}. Similarly, for $0 < r \le R - |s|$, the centered segment $I_r(x_0 + se; e) \subset I_R(x_0; e)$, so $\sup_{0 < r \le R-|s|} \delta_1(e; x_0+se, r) \le M_{1\mathrm{D}}\phi(s)$, and Melas's bound \cite{Mel03} gives \eqref{eq:upgrade-centered}. Finally, if $\delta_1(e; x_0, 2R) \le \delta$, applying \eqref{eq:upgrade-centered} on $I_{2R}(x_0; e)$ (which has length $4R$) and restricting to $s \in (-R, R)$ (where $2R - |s| \ge R$) proves the final claim.
\end{proof}

\subsection{Peak Contraction and Exponential Sparseness from Local Directional BMO}

We next record the two-way interaction between $M_{e,R} f$, $L^\infty$ peak attenuation, and local directional bounded mean oscillation.

\begin{proposition}[Layer-Cake Peak Contraction Under Uniform 1D Sparseness]
\label{prop:peak-contraction}
Let $f \in L^\infty(I_R(x_0; e))$ with $M := \|f\|_{L^\infty(I_R(x_0; e))} > 0$. For any threshold fraction $\alpha \in (0, 1)$, let $S_{\alpha M} = \{x : |f(x)| > \alpha M\}$. Then
\begin{equation}
\label{eq:layer-cake-contraction}
\begin{aligned}
M_{e,R} f(x_0) &\le \alpha M + \int_{\alpha M}^{M} M_{e,R}(\ind_{S_\lambda})(x_0) \dd\lambda \\
&\le \Big(\alpha + (1-\alpha) M_{e,R}(\ind_{S_{\alpha M}})(x_0)\Big) \|f\|_{L^\infty(I_R(x_0; e))}.
\end{aligned}
\end{equation}
In particular, if $S_{\alpha M}$ is uniformly 1D $\delta$-sparse up to scale $R$ in direction $e$ ($M_{e,R}(\ind_{S_{\alpha M}})(x_0) \le \delta < 1$), then $M_{e,R} f(x_0) \le \big(1 - (1-\alpha)(1-\delta)\big) \|f\|_{L^\infty(I_R(x_0; e))} < \|f\|_{L^\infty(I_R(x_0; e))}$.
\end{proposition}

\begin{proof}
For $\mathcal{H}^1$-a.e.~$x \in I_R(x_0; e)$, the elementary layer-cake decomposition gives $|f(x)| \le \alpha M + \int_{\alpha M}^M \ind_{S_\lambda}(x)\dd\lambda$. Averaging over $I_r(x_0; e)$ for $r \in (0, R]$ via Fubini's theorem yields $\frac{1}{2r}\int_{-r}^r |f(x_0 + te)|\dd t \le \alpha M + \int_{\alpha M}^M \delta_1(e; x_0, r; S_\lambda)\dd\lambda$. Taking the supremum over $r \in (0, R]$ and using $\ind_{S_\lambda} \le \ind_{S_{\alpha M}}$ for all $\lambda \ge \alpha M$ establishes \eqref{eq:layer-cake-contraction}.
\end{proof}

Conversely, bounds on the local directional mean oscillation of $f$ (or on the logarithmically weighted $\bmo_{1/|\log r|}$ semi-norm introduced in \cite{GG10,Gru26a,Gru26b}) force exponential 1D $\delta$-sparseness of the super-level sets via the localized John--Nirenberg inequality \cite{JN61}. For $e \in \Sph$ and $R > 0$, define the \emph{local scale-$R$ directional $\BMO$ semi-norm} on $I_R(x_0; e)$ by
\begin{equation}
\label{eq:BMO-dir-def}
\|f\|_{\BMO_{e,R}(x_0)} := \sup_{J \subset I_R(x_0; e)} \frac{1}{|J|_1} \int_J \big|f(y) - \langle f \rangle_J\big| \dd\mathcal{H}^1(y), \quad \langle f \rangle_J := \frac{1}{|J|_1}\int_J f \dd\mathcal{H}^1,
\end{equation}
where the supremum runs over all non-degenerate sub-intervals $J \subset I_R(x_0; e)$. Similarly, for $R \le 1/e$, define the \emph{logarithmically weighted local directional $\bmo_{1/|\log r|}$ semi-norm} by
\begin{equation}
\label{eq:bmo-log-def}
\|f\|_{\bmo_{e, 1/|\log r|}(x_0; R)} := \sup_{J \subset I_R(x_0; e)} \big|\log\big(\tfrac{1}{2}|J|_1\big)\big| \frac{1}{|J|_1} \int_J \big|f(y) - \langle f \rangle_J\big| \dd\mathcal{H}^1(y).
\end{equation}

\begin{proposition}[Exponential 1D Sparseness from Local Directional and Log-Weighted BMO]
\label{prop:JN-sparseness}
There exist universal 1D John--Nirenberg constants $C_{\mathrm{JN}} = e < 3$ and $c_{\mathrm{JN}} = \frac{1}{2e} > 0$ such that for every locally integrable function $f$ on $I_R(x_0; e)$:
\begin{enumerate}
\item[(i)] \emph{(Unweighted Directional $\BMO_{e,R}$.)} If $0 < \|f\|_{\BMO_{e,R}(x_0)} < \infty$, then for every scale $r \in (0, R]$ and every threshold $\lambda > |\langle f \rangle_{I_r(x_0; e)}|$, the super-level set $S_\lambda = \{|f| > \lambda\}$ satisfies
\begin{equation}
\label{eq:JN-1D-bound}
\delta_1(e; x_0, r; S_\lambda) \le C_{\mathrm{JN}} \exp\left( - c_{\mathrm{JN}} \frac{\lambda - |\langle f \rangle_{I_r(x_0; e)}|}{\|f\|_{\BMO_{e,R}(x_0)}} \right).
\end{equation}
Consequently, for any $\delta \in (0, 1)$, $S_\lambda$ is 1D $\delta$-sparse at scale $r$ in direction $e$ whenever $\lambda \ge |\langle f \rangle_{I_r(x_0; e)}| + \frac{1}{c_{\mathrm{JN}}}\|f\|_{\BMO_{e,R}(x_0)} \log(C_{\mathrm{JN}}/\delta)$.
\item[(ii)] \emph{(Log-Weighted Directional $\bmo_{1/|\log r|}$.)} Suppose $R \le 1/e$ and $0 < B_{\log} := \|f\|_{\bmo_{e, 1/|\log r|}(x_0; R)} < \infty$ (if $B_{\log} = 0$, $f$ is $\mathcal{H}^1$-a.e.~constant on $I_R(x_0; e)$ and $|E_\Delta(x_0, r)|_1 = 0$). Then on every sub-interval $I_r(x_0; e)$ ($0 < r \le R$), the restricted $\BMO$ norm satisfies $\|f\|_{\BMO_{e,r}(x_0)} \le B_{\log} |\log r|^{-1}$. Consequently, for any fixed deviation $\Delta > 0$, the super-level set $E_\Delta(x_0, r) := \{x \in I_r(x_0; e) : \allowbreak |f(x) - \langle f \rangle_{I_r(x_0; e)}| > \Delta\}$ satisfies the power-law 1D sparseness decay
\begin{equation}
\label{eq:JN-log-bmo}
\frac{|E_\Delta(x_0, r)|_1}{2r} \le C_{\mathrm{JN}} \exp\big(-c_{\mathrm{JN}} \Delta B_{\log}^{-1} |\log r|\big) = C_{\mathrm{JN}}\, r^{c_{\mathrm{JN}}\Delta / B_{\log}} \longrightarrow 0 \;\; \text{as } r \to 0^+.
\end{equation}
\end{enumerate}
\end{proposition}

\begin{proof}
(i) Fix $r \in (0, R]$, write $I := I_r(x_0; e)$ and $B := \|f\|_{\BMO_{e,R}(x_0)} > 0$. We construct by induction for each integer $m \ge 1$ a family of pairwise disjoint dyadic sub-intervals $\{J_k^{(m)}\}$ of $I$ such that: (a) $|f(y) - \langle f \rangle_I| \le (2m - 1)eB$ for $\mathcal{H}^1$-a.e.~$y \in I \setminus \bigcup_k J_k^{(m)}$; (b) $|\langle f \rangle_{J_k^{(m)}} - \langle f \rangle_I| \le 2meB$; and (c) $\sum_k |J_k^{(m)}|_1 \le e^{-m}|I|_1$. For $m = 1$, applying the 1D Calder\'on--Zygmund decomposition \cite{Ste69,Ste93} on $I$ to $u_I(y) := |f(y) - \langle f \rangle_I|$ at level $\alpha = eB > B \ge \langle u_I \rangle_I$ yields disjoint maximal dyadic sub-intervals $\{J_k^{(1)}\}$ of $I$ with $u_I(y) \le eB$ a.e.~outside $\bigcup_k J_k^{(1)}$, $|\langle f \rangle_{J_k^{(1)}} - \langle f \rangle_I| \le \langle u_I \rangle_{J_k^{(1)}} \le 2eB$, and $\sum_k |J_k^{(1)}|_1 \le (eB)^{-1}\int_I u_I \dd\mathcal{H}^1 \le e^{-1}|I|_1$. Given $\{J_k^{(m-1)}\}$ ($m \ge 2$), on each $J = J_k^{(m-1)} \subset I_R(x_0; e)$ the function $u_J(y) := |f(y) - \langle f \rangle_J|$ satisfies $\langle u_J \rangle_J \le B < eB$ directly by \eqref{eq:BMO-dir-def}. Applying the 1D Calder\'on--Zygmund decomposition to $u_J$ on $J$ at level $eB$ produces disjoint maximal dyadic sub-intervals $\{J_{k,j}^{(m)}\}$ of $J$ with $\sum_j |J_{k,j}^{(m)}|_1 \le e^{-1}|J|_1$, $|\langle f \rangle_{J_{k,j}^{(m)}} - \langle f \rangle_I| \le \langle u_J \rangle_{J_{k,j}^{(m)}} + |\langle f \rangle_J - \langle f \rangle_I| \le 2meB$, and $|f(y) - \langle f \rangle_I| \le u_J(y) + 2(m-1)eB \le (2m - 1)eB$ for a.e.~$y \in J \setminus \bigcup_j J_{k,j}^{(m)}$. Relabeling $\{J_{k,j}^{(m)}\}$ as $\{J_l^{(m)}\}$ completes the induction and implies $|\{y \in I : |f(y) - \langle f \rangle_I| > 2meB\}|_1 \le e^{-m}|I|_1$ for all integers $m \ge 0$. For any $\mu := \lambda - |\langle f \rangle_I| > 0$, choosing the integer $m \ge 0$ with $2meB \le \mu < 2(m+1)eB$ gives
\[
\frac{|\{t \in (-r, r) : |f(x_0 + te)| > \lambda\}|_1}{2r} \le \frac{|\{y \in I : |f(y) - \langle f \rangle_I| > \mu\}|_1}{|I|_1} \le e^{-m} \le e \exp\left(-\frac{\mu}{2e B}\right),
\]
which is \eqref{eq:JN-1D-bound}.

(ii) For any non-degenerate sub-interval $J \subset I_r(x_0; e)$ with $0 < r \le R \le 1/e$, we have $\frac{1}{2}|J|_1 \le r \le 1/e$, so $|\log(\frac{1}{2}|J|_1)| \ge |\log r| \ge 1$. Definition \eqref{eq:bmo-log-def} then implies $\frac{1}{|J|_1}\int_J |f - \langle f \rangle_J|\dd\mathcal{H}^1 \le B_{\log}|\log(\frac{1}{2}|J|_1)|^{-1} \le B_{\log}|\log r|^{-1}$. Taking the supremum over $J \subset I_r(x_0; e)$ gives $\|f\|_{\BMO_{e,r}(x_0)} \le B_{\log}|\log r|^{-1}$, and applying \eqref{eq:JN-1D-bound} to the mean-zero shift $f - \langle f \rangle_{I_r(x_0; e)}$ at localization scale $R = r$ yields \eqref{eq:JN-log-bmo} (trivially when $\|f\|_{\BMO_{e,r}(x_0)} = 0$).
\end{proof}

\subsection{The Spherical Bathtub Sandwich and Exact First-Scale Identity}

We now establish the sharp conversion inequalities between the 1D directional densities $\delta_1^+(e; x_0, R)$, $\delta_1(e; x_0, R)$ and the 3D volumetric density $\delta_3(x_0, R)$. Expressing $B_R(x_0)$ in spherical coordinates $x = x_0 + \rho e$ ($\rho \in (0, R)$, $e \in \Sph$) gives
\begin{equation}
\label{eq:spherical-decomp}
\delta_3(x_0, R) = \frac{1}{4\pi} \int_{\Sph} \left( \frac{3}{R^3} \int_0^R \ind_S(x_0 + \rho e)\,\rho^2 \dd\rho \right) \dd\sigma(e).
\end{equation}

\begin{theorem}[Raywise and Spherical Bathtub Sandwich]
\label{thm:bathtub}
Let $S \subset \R^3$ be Borel measurable, $x_0 \in \R^3$, and $R > 0$.
\begin{enumerate}
\item[(i)] \emph{(Sharp Pointwise Ray Inequality.)} For every direction $e \in \Sph$,
\begin{equation}
\label{eq:ray-bathtub}
\begin{aligned}
\big(\delta_1^+(e; x_0, R)\big)^3 &\le \frac{3}{R^3} \int_0^R \ind_S(x_0 + \rho e)\,\rho^2 \dd\rho \\
&\le 1 - \big(1 - \delta_1^+(e; x_0, R)\big)^3 \le 3\,\delta_1^+(e; x_0, R).
\end{aligned}
\end{equation}
The lower bound in \eqref{eq:ray-bathtub} is attained if and only if $S \cap I_R^+(x_0; e)$ coincides up to an $\mathcal{H}^1$-null set with the inner core segment $x_0 + (0, \delta_1^+(e; x_0, R) R)e$, and the upper bound $1 - (1 - \delta_1^+(e; x_0, R))^3$ is attained if and only if $S \cap I_R^+(x_0; e)$ coincides up to an $\mathcal{H}^1$-null set with the outer shell segment $x_0 + ((1 - \delta_1^+(e; x_0, R))R, R)e$.
\item[(ii)] \emph{(Spherical Average Sandwich.)} Let $\overline{\delta}_1(x_0, R) := \frac{1}{4\pi}\int_{\Sph} \delta_1^+(e; x_0, R)\dd\sigma(e)$ (which equals $\frac{1}{4\pi}\int_{\Sph} \delta_1(e; x_0, R)\dd\sigma(e)$) be the spherical average of the 1D directional density. Then
\begin{equation}
\label{eq:spherical-sandwich}
\begin{aligned}
\big(\overline{\delta}_1(x_0, R)\big)^3 \le \frac{1}{4\pi}\int_{\Sph} \big(\delta_1^+(e; x_0, R)\big)^3 \dd\sigma(e) &\le \delta_3(x_0, R) \\
&\le 1 - \big(1 - \overline{\delta}_1(x_0, R)\big)^3 \le 3\,\overline{\delta}_1(x_0, R).
\end{aligned}
\end{equation}
\item[(iii)] \emph{(Exact Radial-Directional Identity and Factor-Free First Hitting Bound.)} For every $r > 0$, $\delta_3(x_0, r)$ and $\overline{\delta}_1(x_0, r)$ satisfy the exact integration-by-parts identity
\begin{equation}
\label{eq:exact-spherical-identity}
\begin{aligned}
\delta_3(x_0, r) &= 3\,\overline{\delta}_1(x_0, r) - \frac{6}{r^3}\int_0^r \overline{\delta}_1(x_0, \rho)\,\rho^2 \dd\rho \\
&= \overline{\delta}_1(x_0, r) + \frac{6}{r^3}\int_0^r \big(\overline{\delta}_1(x_0, r) - \overline{\delta}_1(x_0, \rho)\big)\rho^2 \dd\rho.
\end{aligned}
\end{equation}
In particular, whenever the first hitting scale $r_* := \inf\{r > 0 : \overline{\delta}_1(x_0, r) \le \delta\}$ satisfies $0 < r_* < \infty$ (which holds automatically for bounded open sets $S$ with $x_0 \in S$ by Lemma~\ref{lem:attainment}(i)), continuity of $r \mapsto \overline{\delta}_1(x_0, r)$ on $(0, \infty)$ gives $\overline{\delta}_1(x_0, r_*) = \delta \le \overline{\delta}_1(x_0, \rho)$ for all $\rho \in (0, r_*]$, so the shell factor of $3$ vanishes completely:
\begin{equation}
\label{eq:first-scale-factor-free}
\delta_3(x_0, r_*) \le \overline{\delta}_1(x_0, r_*) = \delta, \qquad R_{3\mathrm{D}}(x_0) \le r_*.
\end{equation}
\end{enumerate}
\end{theorem}

\begin{proof}
(i) Fix $e \in \Sph$ and write $\delta_1^+ := \delta_1^+(e; x_0, R) \in [0, 1]$, so that $E := \{\rho \in (0, R) : x_0 + \rho e \in S\}$ has 1D measure $|E|_1 = \delta_1^+ R$. Because $\rho \mapsto \frac{3}{R^3}\rho^2$ is strictly increasing on $(0, R)$, the bathtub principle (1D Hardy--Littlewood rearrangement inequality \cite{BS88,LL01}) implies that among all measurable subsets $E \subset (0, R)$ of fixed measure $|E|_1 = \delta_1^+ R$, the integral $\frac{3}{R^3}\int_E \rho^2\dd\rho$ is uniquely minimized by $E_* = (0, \delta_1^+ R)$ and uniquely maximized by $E^* = ((1-\delta_1^+)R, R)$:
\[
\frac{3}{R^3}\int_0^{\delta_1^+ R} \rho^2 \dd\rho = (\delta_1^+)^3 \le \frac{3}{R^3}\int_E \rho^2 \dd\rho \le \frac{3}{R^3}\int_{(1-\delta_1^+)R}^R \rho^2 \dd\rho = 1 - (1 - \delta_1^+)^3 \le 3\delta_1^+.
\]

(ii) Averaging \eqref{eq:ray-bathtub} over $\Sph$ with respect to $\frac{\dd\sigma(e)}{4\pi}$ and applying Jensen's inequality to the convex function $t \mapsto t^3$ and concave function $t \mapsto 1 - (1-t)^3$ on $[0, 1]$ yields \eqref{eq:spherical-sandwich}.

(iii) Define $m(e, \rho) := \int_0^\rho \ind_S(x_0 + te)\dd t = \rho\,\delta_1^+(e; x_0, \rho)$. Integrating $\int_0^r \rho^2 \partial_\rho m(e, \rho)\dd\rho = r^3 \delta_1^+(e; x_0, r) - \int_0^r 2\rho^2 \delta_1^+(e; x_0, \rho)\dd\rho$ by parts, multiplying by $3/r^3$, and averaging over $e \in \Sph$ establishes \eqref{eq:exact-spherical-identity}. Since $\overline{\delta}_1(x_0, r) = \frac{1}{4\pi r}\int_{B_r(x_0)} \ind_S(y)|y - x_0|^{-2}\dd y$ is continuous for $r \in (0, \infty)$ by integrability of $|y - x_0|^{-2}$ on balls in $\R^3$, whenever $0 < r_* < \infty$ we have $\overline{\delta}_1(x_0, r_*) = \delta$ and $\overline{\delta}_1(x_0, r_*) - \overline{\delta}_1(x_0, \rho) \le 0$ on $(0, r_*]$, giving \eqref{eq:first-scale-factor-free}.
\end{proof}

\begin{corollary}[Antipodal Sandwich for Centered 1D Sparseness]
\label{cor:antipodal-sandwich}
For every Borel measurable set $S \subset \R^3$, $x_0 \in \R^3$, and $R > 0$, the centered 1D density satisfies
\begin{equation}
\label{eq:centered-sandwich}
\begin{aligned}
\big(\overline{\delta}_1(x_0, R)\big)^3 \le \frac{1}{4\pi}\int_{\Sph} \big(\delta_1(e; x_0, R)\big)^3 \dd\sigma(e) &\le \delta_3(x_0, R) \\
&\le 1 - \frac{1}{4\pi}\int_{\Sph} \big(1 - \delta_1(e; x_0, R)\big)^3 \dd\sigma(e),
\end{aligned}
\end{equation}
and consequently $\inf_{e \in \Sph} \delta_1^+(e; x_0, R) \le \inf_{e \in \Sph} \delta_1(e; x_0, R) \le \big(\delta_3(x_0, R)\big)^{1/3}$ (attained as minima on $\Sph$ when $S$ is open).
\end{corollary}

\begin{proof}
Apply midpoint convexity of $t \mapsto t^3$ and midpoint concavity of $t \mapsto 1 - (1-t)^3$ to \eqref{eq:antipodal-average} and integrate over $\Sph$.
\end{proof}

\section{Canonical Analytical and Geometric Prototypes (\texorpdfstring{$r_{1\mathrm{D}}^+ \ll R_{3\mathrm{D}}$}{r1D+ << R3D})}
\label{sec:prototypes}

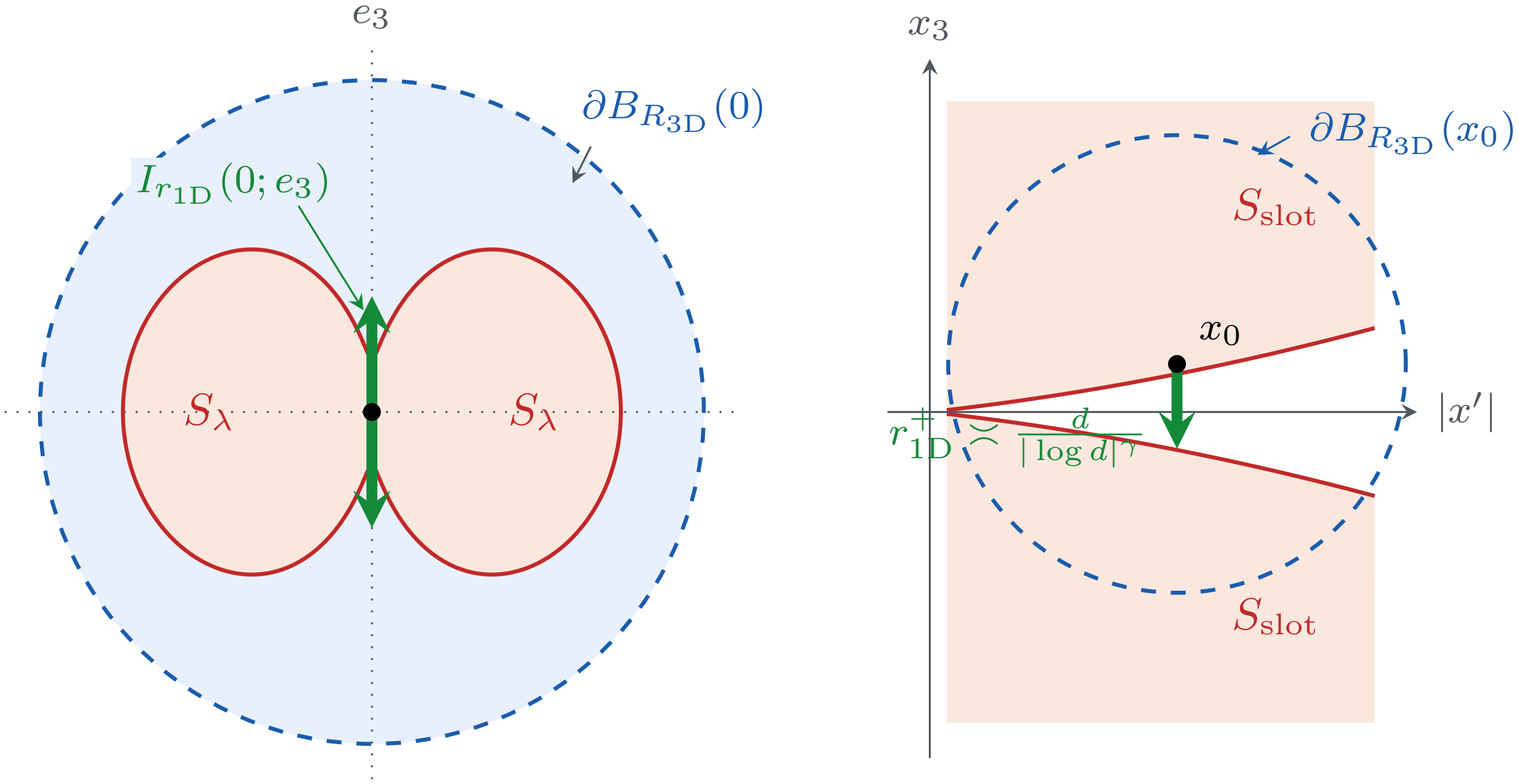
\begin{figure}[htbp]
\centering
\noindent\resizebox{\textwidth}{!}{%
\begin{tikzpicture}[>=stealth]
  \begin{scope}[shift={(0, 0)}]
    \fill[softblue] (0,0) circle (2.35);
    \draw[dashed, thick, coreblue] (0,0) circle (2.35);
    \draw[thick, lobecrimson, fill=softamber]
      plot[domain=0:360, samples=180, smooth, variable=\t]
      ({ (2.05 / (1 + 4.4 / (1 + 26 * cos(\t) * cos(\t)))) * cos(\t) },
       { (2.05 / (1 + 4.4 / (1 + 26 * cos(\t) * cos(\t)))) * sin(\t) }) -- cycle;
    \draw[dotted, darkgray] (-2.6, 0) -- (2.6, 0);
    \draw[dotted, darkgray] (0, -2.6) -- (0, 2.6);
    \draw[line width=2.2pt, escapegreen, <->] (0, -0.82) -- (0, 0.82);
    \fill[black] (0,0) circle (1.8pt);
    \node[font=\footnotesize, lobecrimson] at (-1.15, 0.0) {$S_\lambda$};
    \node[font=\footnotesize, lobecrimson] at (1.15, 0.0) {$S_\lambda$};
    \node[font=\scriptsize, escapegreen, fill=softblue, inner sep=1pt] at (-0.98, 1.62) {$I_{r_{1\mathrm{D}}}(0; e_3)$};
    \draw[->, thin, escapegreen] (-0.52, 1.46) -- (-0.06, 0.72);
    \node[font=\scriptsize, coreblue, anchor=south west] at (1.35, 1.85) {$\partial B_{R_{3\mathrm{D}}}(0)$};
    \draw[->, thin, darkgray] (1.55, 1.88) -- (1.42, 1.62);
    \node[font=\scriptsize, darkgray, anchor=south] at (0, 2.58) {$e_3$};
    \node[font=\footnotesize, anchor=north, align=center] at (0, -2.72) {\textbf{(a)} Polar-depleted star-shaped $S_\lambda$\\(Prop.~\ref{prop:log-algebraic}B)};
  \end{scope}

  \begin{scope}[shift={(3.95, 0)}]
    \fill[softamber] (0.12, 0.02)
      -- plot[domain=0.12:3.15, samples=60, variable=\x] (\x, {0.11*\x + 0.025*\x*\x})
      -- (3.15, 2.20) -- (0.12, 2.20) -- cycle;
    \draw[thick, lobecrimson]
      plot[domain=0.12:3.15, samples=60, variable=\x] (\x, {0.11*\x + 0.025*\x*\x});
    \fill[softamber] (0.12, -0.02)
      -- plot[domain=0.12:3.15, samples=60, variable=\x] (\x, {-0.11*\x - 0.025*\x*\x})
      -- (3.15, -2.20) -- (0.12, -2.20) -- cycle;
    \draw[thick, lobecrimson]
      plot[domain=0.12:3.15, samples=60, variable=\x] (\x, {-0.11*\x - 0.025*\x*\x});
    \draw[->, darkgray] (-0.3, 0) -- (3.45, 0) node[right, font=\scriptsize] {$|x'|$};
    \draw[->, darkgray] (0, -2.45) -- (0, 2.50) node[above, font=\scriptsize] {$x_3$};
    \draw[dashed, thick, coreblue] (1.75, 0.34) circle (1.62);
    \draw[line width=2.2pt, escapegreen, ->] (1.75, 0.34) -- (1.75, -0.26);
    \fill[black] (1.75, 0.34) circle (1.8pt);
    \node[font=\scriptsize, anchor=south west] at (1.77, 0.34) {$x_0$};
    \node[font=\footnotesize, lobecrimson] at (2.45, 1.45) {$S_{\mathrm{slot}}$};
    \node[font=\footnotesize, lobecrimson] at (2.45, -1.45) {$S_{\mathrm{slot}}$};
    \node[font=\scriptsize, escapegreen, anchor=east] at (1.68, -0.18) {$r_{1\mathrm{D}}^+ \asymp \frac{d}{|\log d|^\gamma}$};
    \node[font=\scriptsize, coreblue, anchor=west] at (2.55, 1.98) {$\partial B_{R_{3\mathrm{D}}}(x_0)$};
    \draw[->, thin, coreblue] (2.55, 1.95) -- (2.32, 1.82);
    \node[font=\footnotesize, anchor=north, align=center] at (1.65, -2.72) {\textbf{(b)} Thin planar escape slot $S_{\mathrm{slot}}$\\(Prop.~\ref{prop:fixed-sets}B)};
  \end{scope}
\end{tikzpicture}%
}
\caption{Canonical analytical and geometric prototypes with $r_{1\mathrm{D}}^+ \ll R_{3\mathrm{D}}$. \textbf{(a)} The super-level set $S_\lambda$ of the real-analytic Lorentzian potential \eqref{eq:f-lorentzian} fills nearly all solid angles out to $\lambda^{-1/\alpha}$ ($R_{3\mathrm{D}} \asymp \lambda^{-1/\alpha}$) while admitting a polar escape segment $I_{r_{1\mathrm{D}}}(0; e_3)$ at scale $r_{1\mathrm{D}}^+ = r_{1\mathrm{D}} \asymp R_{3\mathrm{D}}|\log R_{3\mathrm{D}}|^{-\gamma}$. \textbf{(b)} At macro-distance $d = |x'|$, a one-sided ray from $x_0 \in S_{\mathrm{slot}}$ traverses the depleted slot $S_{\mathrm{slot}}^c$ of width $2d|\log d|^{-\gamma}$ ($r_{1\mathrm{D}}^+ \asymp d|\log d|^{-\gamma}$), whereas $B_R(x_0)$ remains volumetrically saturated up to $R_{3\mathrm{D}} \asymp d$.}
\label{fig:prototypes}
\end{figure}

Theorem~\ref{thm:bathtub}(iii) and Corollary~\ref{cor:antipodal-sandwich} show that $r_{1\mathrm{D}}^+(x_0) \le r_{1\mathrm{D}}(x_0) \ll R_{3\mathrm{D}}(x_0)$ is driven purely by the angular gap between the directional minimum $\min_{e \in \Sph} \delta_1^+(e; x_0, r)$ and the spherical average $\overline{\delta}_1(x_0, r)$. In this section, we construct four analytical and geometric prototypes exhibiting a logarithmic---or general Karamata slowly varying---scale separation $R_{3\mathrm{D}} / r_{1\mathrm{D}}^+ \asymp |\log r_{1\mathrm{D}}^+|^\gamma$ (illustrated schematically in Figure~\ref{fig:prototypes}).

\subsection{Prototype 3.1: Anisotropic Log-Modulated Algebraic Potentials (Cap-Supported and Real-Analytic Lorentzian Channels)}

Consider a singular potential on $B_{1/e}(0) \setminus \{0\} \subset \R^3$ whose algebraic blow-up $|x|^{-\alpha}$ ($\alpha > 0$) is damped along a polar escape axis by $|\log|x||^\gamma$ ($\gamma > 0$). To maintain $R_{3\mathrm{D}}(\lambda) \asymp \lambda^{-1/\alpha}$ while $r_{1\mathrm{D}}(\lambda) \asymp \lambda^{-1/\alpha}(\log\lambda)^{-\gamma}$, the logarithmic damping must be localized either to a polar cap of solid angle $< 4\pi(1-\delta)$ or to a real-analytic Lorentzian polar channel whose angular width narrows with $|\log|x||$.

\begin{proposition}[Logarithmic Scale Separation for Anisotropic Algebraic Potentials]
\label{prop:log-algebraic}
Fix $\alpha > 0$, $\gamma > 0$, and $\delta \in (0, 1)$, and consider the super-level sets $S_\lambda = \{x \in B_{1/e}(0)\setminus\{0\} : f(x) > \lambda\}$ around $x_0 = 0$ as $\lambda \to \infty$ in either of the following two regimes:
\begin{enumerate}
\item[(A)] \emph{(Smooth Cap-Supported Angular Profile.)} Let $\eta \in C^\infty(\Sph)$ satisfy $0 \le \eta(e) \le 1$, $\eta(\pm e_3) = 1$, and $\sigma(\{e \in \Sph : \eta(e) = 0\}) =: 4\pi \kappa_0 > 4\pi \delta$, and define
\begin{equation}
\label{eq:f-cap}
f(x) := \frac{1}{|x|^\alpha \big(1 + \eta(x/|x|)\big|\log|x|\big|^\gamma\big)^\alpha}.
\end{equation}
\item[(B)] \emph{(Real-Analytic Lorentzian Polar Depletion Channel.)} Fix $\beta > \gamma/2$ and define the real-analytic potential on $B_{1/e}(0) \setminus \{0\}$:
\begin{equation}
\label{eq:f-lorentzian}
f(x) := \frac{1}{|x|^\alpha \left(1 + \frac{\big|\log|x|\big|^\gamma}{1 + \big|\log|x|\big|^{2\beta} |e \times e_3|^2}\right)^\alpha}, \qquad e = \frac{x}{|x|} \in \Sph.
\end{equation}
\end{enumerate}
Then in both Regimes (A) and (B), for $\lambda > e^{\alpha\max(1,\gamma)}$, $S_\lambda \cup \{0\}$ is star-shaped with respect to $x_0 = 0$, and as $\lambda \to \infty$ the existential 1D $\delta$-sparseness scales (both one-sided and centered) and the 3D volumetric $\delta$-sparseness scale satisfy:
\begin{align}
\label{eq:r1D-alg}
r_{1\mathrm{D}}^+(0; \lambda) = r_{1\mathrm{D}}(0; \lambda) &= \frac{\alpha^\gamma}{\delta} \lambda^{-1/\alpha} (\log\lambda)^{-\gamma} \big(1 + o(1)\big), \\
\label{eq:R3D-alg}
R_{3\mathrm{D}}(0; \lambda) &= c_{\delta}\,\lambda^{-1/\alpha} \big(1 + o(1)\big),
\end{align}
where $c_\delta = (\kappa_0/\delta)^{1/3}$ in Regime (A) and $c_\delta = \delta^{-1/3}$ in Regime (B). Consequently, eliminating $\lambda$ yields the asymptotic logarithmic scale separation
\begin{equation}
\label{eq:ratio-alg}
\frac{R_{3\mathrm{D}}(0; \lambda)}{r_{1\mathrm{D}}(0; \lambda)} = c_\delta \delta\,\big|\log r_{1\mathrm{D}}(0; \lambda)\big|^\gamma \big(1 + o(1)\big) \asymp \big|\log R_{3\mathrm{D}}(0; \lambda)\big|^\gamma \qquad \text{as } \lambda \to \infty.
\end{equation}
\end{proposition}

\begin{proof}
For each direction $e \in \Sph$, let $g_e(\rho) := f(\rho e)$ for $\rho \in (0, 1/e)$. In both Regimes (A) and (B), $\frac{\dd}{\dd\rho}\big(g_e(\rho)^{-1/\alpha}\big) > 0$ for all $\rho \in (0, \min(1/e, e^{-\gamma}))$ and $e \in \Sph$, while $f(x) \le |x|^{-\alpha} \le e^{\alpha\max(1,\gamma)} < \lambda$ whenever $\rho \in [\min(1/e, e^{-\gamma}), 1/e)$. Thus for $\lambda > e^{\alpha\max(1,\gamma)}$, $S_\lambda \cap I_{1/e}^+(0; e) = (0, \rho_\lambda(e))e$ is a single connected ray interval starting at the origin, where $\rho_\lambda(e) \in (0, \min(1/e, e^{-\gamma}))$ is the unique solution of $g_e(\rho_\lambda(e)) = \lambda$ (and since $S_\lambda \subset B_{1/e}(0)$, $\delta_1^+(e; 0, r) = \min(1, \rho_\lambda(e)/r)$ for all $r > 0$). Because $g_e(\rho) \ge g_{\pm e_3}(\rho)$ for every $e \in \Sph$, we have $\rho_\lambda(e) \ge \rho_\lambda(e_3) = \rho_\lambda(-e_3)$, so $\min_{e \in \Sph} \delta_1(e; 0, r) = \min_{e \in \Sph} \delta_1^+(e; 0, r) = \min(1, \rho_\lambda(e_3)/r)$.

Along $e_* = \pm e_3$, $\rho_\lambda(e_3)\big(1 + |\log\rho_\lambda(e_3)|^\gamma\big) = \lambda^{-1/\alpha}$, which gives $|\log\rho_\lambda(e_3)| = \alpha^{-1}\log\lambda\,(1 + o(1))$ and $\rho_\lambda(e_3) = \alpha^\gamma \lambda^{-1/\alpha}(\log\lambda)^{-\gamma}(1 + o(1))$. Setting $\rho_\lambda(e_3)/r = \delta$ gives \eqref{eq:r1D-alg}. For the 3D scale,
\begin{equation}
\label{eq:delta3-star}
\delta_3(0, R) = \frac{1}{4\pi}\int_{\Sph} \min\left(1, \, \frac{\rho_\lambda(e)^3}{R^3}\right) \dd\sigma(e).
\end{equation}
In Regime (A), $\rho_\lambda(e) = \lambda^{-1/\alpha}$ on $\{\eta = 0\}$ of measure $4\pi\kappa_0 > 4\pi\delta$, whereas $\rho_\lambda(e)/\lambda^{-1/\alpha} \to 0$ pointwise on $\{\eta > 0\}$, so dominated convergence in \eqref{eq:delta3-star} gives $R_{3\mathrm{D}}(0; \lambda) = (\kappa_0/\delta)^{1/3}\lambda^{-1/\alpha}(1 + o(1))$. In Regime (B), outside the polar cone $|e \times e_3| < \varepsilon_\lambda := (\log\lambda)^{-(2\beta-\gamma)/4}$ of solid angle $\mathcal{O}(\varepsilon_\lambda^2) \to 0$, $\rho_\lambda(e) = \lambda^{-1/\alpha}(1 - o(1))$ uniformly, yielding $R_{3\mathrm{D}}(0; \lambda) = \delta^{-1/3}\lambda^{-1/\alpha}(1 + o(1))$ and \eqref{eq:ratio-alg}.
\end{proof}

\subsection{Prototype 3.2: General Karamata Slowly Varying Modulations}

Proposition~\ref{prop:log-algebraic} generalizes immediately to any positive function $L : (0, \infty) \to (0, \infty)$ that is \emph{slowly varying at infinity in the sense of Karamata} \cite{BGT87}, meaning $\lim_{u\to\infty} L(cu)/L(u) = 1$ for every $c > 0$.

\begin{corollary}[Karamata Slowly Varying Scale Separation]
\label{cor:karamata}
Let $L : [1, \infty) \to [1, \infty)$ be a smooth, non-decreasing Karamata slowly varying function with $\lim_{u\to\infty} L(u) = \infty$, $u L'(u)/L(u) \to 0$, and $L(u L(u)) \sim L(u)$ as $u \to \infty$. Replace $|\log|x||^\gamma$ in \eqref{eq:f-cap} by $L(1/|x|)$:
\begin{equation}
\label{eq:f-karamata}
f(x) = \frac{1}{|x|^\alpha \big(1 + \eta(x/|x|) L(1/|x|)\big)^\alpha}, \qquad x \in B_{1}(0) \setminus \{0\}.
\end{equation}
Then as $\lambda \to \infty$, $R_{3\mathrm{D}}(0; \lambda) \asymp \lambda^{-1/\alpha}$ and $r_{1\mathrm{D}}^+(0; \lambda) = r_{1\mathrm{D}}(0; \lambda) = \delta^{-1}\lambda^{-1/\alpha} L(\lambda^{1/\alpha})^{-1}(1 + o(1))$, so that
\begin{equation}
\label{eq:karamata-ratio}
\frac{R_{3\mathrm{D}}(0; \lambda)}{r_{1\mathrm{D}}(0; \lambda)} \asymp L\left(\frac{1}{R_{3\mathrm{D}}(0; \lambda)}\right) \sim L\left(\frac{1}{r_{1\mathrm{D}}(0; \lambda)}\right).
\end{equation}
\end{corollary}

\begin{proof}
Choosing $u_0 \ge 1$ so that $u L'(u)/L(u) \le 1/2$ for all $u \ge u_0$, $g_e(\rho) = f(\rho e)$ is strictly decreasing on $(0, 1/u_0)$ while $f(x) \le u_0^\alpha < \lambda$ on $\{1/u_0 \le |x| < 1\}$ for $\lambda > u_0^\alpha$. Along $e = \pm e_3$, $v_\lambda := 1/\rho_\lambda(e_3)$ solves $H(v_\lambda) := v_\lambda/(1 + L(v_\lambda)) = u_\lambda$ with $u_\lambda := \lambda^{1/\alpha}$. Since $H$ is strictly increasing on $[u_0, \infty)$ and $H((1+\varepsilon)u_\lambda L(u_\lambda))/u_\lambda \to 1 + \varepsilon$ for every $\varepsilon > 0$ by $L(u L(u)) \sim L(u)$, asymptotic inversion \cite[Cor.~2.3.4]{BGT87} gives $L(v_\lambda) \sim L(u_\lambda)$, whence $\rho_\lambda(e_3) \sim u_\lambda^{-1} L(u_\lambda)^{-1}$ and \eqref{eq:karamata-ratio} follows as in Proposition~\ref{prop:log-algebraic}.
\end{proof}

\subsection{Prototype 3.3: Genuine Unweighted \texorpdfstring{$\BMO(\R^3)$}{BMO(R3)} Potential with Polar Logarithmic Trough}

To construct a potential in the \emph{unweighted} John--Nirenberg space $\BMO(\R^3)$ \cite{JN61} achieving $R_{3\mathrm{D}}(\lambda)/r_{1\mathrm{D}}(\lambda) \asymp |\log r_{1\mathrm{D}}(\lambda)|^\alpha$, the polar trough of depth $\alpha \log\log|x|^{-1}$ must be confined to a cone around the $x_3$-axis whose solid angle shrinks polynomially in $|\log|x||^{-1}$.

\begin{proposition}[Unweighted $\BMO(\R^3)$ Potential Achieving $R_{3\mathrm{D}}/r_{1\mathrm{D}} \asymp |\log r_{1\mathrm{D}}|^\alpha$]
\label{prop:BMO-prototype}
Fix parameters $\alpha > 0$, $\beta > 0$, and $\gamma > 0$. For $x = (x', x_3) \in B_{1/e}(0) \setminus \{0\}$ with $x' = (x_1, x_2)$ (with $\log(|x|/|x'|) := +\infty$ on $\{x' = 0\}$), define
\begin{equation}
\label{eq:BMO-potential}
f(x) := \log\frac{1}{|x|} - \min\left( \alpha \log\log\frac{1}{|x|} , \; \gamma \left( \log\frac{|x|}{|x'|} - \beta \log\log\frac{1}{|x|} \right)_+ \right).
\end{equation}
Then $f \in \BMO(B_{1/e}(0))$ with $\|f\|_{\BMO} \le C(1 + \alpha + \gamma + \beta\gamma) < \infty$, and for $S_\lambda = \{x \in B_{1/e}(0) : f(x) > \lambda\}$ around $x_0 = 0$ as $\lambda \to \infty$:
\begin{equation}
\label{eq:BMO-scales}
\begin{aligned}
r_{1\mathrm{D}}^+(0; \lambda) = r_{1\mathrm{D}}(0; \lambda) &= \delta^{-1} e^{-\lambda} \lambda^{-\alpha}\big(1 + o(1)\big), \\
R_{3\mathrm{D}}(0; \lambda) &= \delta^{-1/3} e^{-\lambda}\big(1 + \mathcal{O}(\lambda^{-2\beta})\big),
\end{aligned}
\end{equation}
and therefore $\frac{R_{3\mathrm{D}}(0; \lambda)}{r_{1\mathrm{D}}(0; \lambda)} = \delta^{2/3} \big|\log r_{1\mathrm{D}}(0; \lambda)\big|^\alpha \big(1 + o(1)\big)$.
\end{proposition}

\begin{proof}
Since $u(x) = \log|x|^{-1} \in \BMO(\R^3)$, $v(x) = \log(|x|/|x'|) \in \BMO(\R^3)$, and $w(x) = \log\log|x|^{-1} \in \VMO(B_{1/e}(0)) \subset \BMO(B_{1/e}(0))$ (extending to $\BMO(\R^3)$ via $\log\max(1, \log|x|^{-1})$), closure of $\BMO$ under lattice operations ($\max, \min$) ensures $f \in \BMO(B_{1/e}(0))$. For $\lambda > \max(2, 2\alpha)$, $\tau \mapsto f(e^{-\tau}e)$ is bounded by $\tau \le \lambda/2$ on $(1, \lambda/2]$ and strictly increasing on $(\lambda/2, \infty)$, so $S_\lambda \cap I_{1/e}^+(0; e) = (0, \rho_\lambda(e))e$ with $\rho_\lambda(e) \ge \rho_\lambda(\pm e_3)$. Along $e = \pm e_3$ ($|x'| = 0$), $f(\rho e_3) = \log\rho^{-1} - \alpha \log\log\rho^{-1}$, giving $\rho_\lambda(\pm e_3) = e^{-\lambda}\lambda^{-\alpha}(1 + o(1))$, whereas outside the cone $|e \times e_3| < (\lambda/2)^{-\beta}$ of solid angle $\mathcal{O}(\lambda^{-2\beta})$, $f(\rho e) = \log\rho^{-1}$ for all $\rho \le e^{-\lambda/2}$ (while $f(\rho e) \le \lambda/2 < \lambda$ for $\rho > e^{-\lambda/2}$), giving $\rho_\lambda(e) = e^{-\lambda}$ and \eqref{eq:BMO-scales}.
\end{proof}

\subsection{Prototype 3.4: Fixed Geometric Sets (Multi-Scale Flaring Horns and Thin Escape Slots/Tunnels)}

\begin{proposition}[Single Fixed Sets with Logarithmic 1D-vs-3D Scale Separation]
\label{prop:fixed-sets}
Fix $\delta \in (0, 1)$ and $\gamma > 0$.
\begin{enumerate}
\item[(A)] \emph{(Logarithmically Flaring Escape Horn at $x_0 = 0$.)} For $r_0 \in (0, 1/e)$, define $\mathcal{H}_{\log}(r_0) := \{\rho e \in B_1(0) : \allowbreak \rho > r_0 \text{ and } |e \cdot e_3| > 1 - \Theta(\rho)\}$ with $\Theta(\rho) := \min\big(1, \frac{\log(\rho/r_0)}{\gamma \log|\log r_0|}\big)$, and set $S := B_1(0) \setminus \mathcal{H}_{\log}(r_0)$. Then around $x_0 = 0$,
\begin{equation}
\label{eq:horn-scales}
r_{1\mathrm{D}}^+(0) = r_{1\mathrm{D}}(0) = \frac{r_0}{\delta}, \qquad R_{3\mathrm{D}}(0) \ge \min\Big(1, \, r_0\,\big|\log r_0\big|^{(1-\delta)\gamma}\Big),
\end{equation}
so $R_{3\mathrm{D}}(0) \ge r_0|\log r_0|^{(1-\delta)\gamma}$ whenever $r_0 \in (0, 1/e)$ satisfies $r_0|\log r_0|^{(1-\delta)\gamma} \le 1$.
\item[(B)] \emph{(Logarithmically Thin Planar Escape Slot and Cylindrical Escape Tunnel.)} Define in $B_{1/e}(0)$:
\begin{align}
\label{eq:planar-slot}
S_{\mathrm{slot}} &:= \left\{ (x', x_3) \in B_{1/e}(0) : |x_3| \ge \frac{|x'|}{\big|\log|x'|\big|^\gamma} \text{ and } |x'| \le 2d \right\}, \\
S_{\mathrm{tunnel}} &:= \left\{ (x_1, x_\perp) \in B_{1/e}(0) : |x_\perp| \ge c_\delta\frac{|x_1|}{\big|\log|x_1|\big|^\gamma} \text{ or } |x_1 - d| \le \frac{\delta d}{\big|\log d\big|^\gamma} \right\} \notag \\
\label{eq:cyl-tunnel}
&\qquad \cap \{|x_1| \le 2d\},
\end{align}
where $c_\delta := \frac{1}{2}\delta(1 - \delta)$. Then as $d \to 0^+$ ($d \in (0, 1/e^2)$), at an active slot-wall point $x_0 = \big(d, 0, \frac{1+\delta}{1-\delta}\frac{d}{|\log d|^\gamma}\big) \in S_{\mathrm{slot}}$ at macro-distance $d$ from the origin, $r_{1\mathrm{D}}^+(x_0) \asymp d|\log d|^{-\gamma}$ while $R_{3\mathrm{D}}(x_0) \asymp d$ for every $\delta \in (0, 1)$ (and at $x_0'' = (d, 0, 0) \in S_{\mathrm{tunnel}}$, both $r_{1\mathrm{D}}^+(x_0'') = r_{1\mathrm{D}}(x_0'') = d|\log d|^{-\gamma}$ while $R_{3\mathrm{D}}(x_0'') \asymp d$), yielding $\frac{R_{3\mathrm{D}}(x_0)}{r_{1\mathrm{D}}^+(x_0)} \asymp |\log r_{1\mathrm{D}}^+(x_0)|^\gamma$.
\end{enumerate}
\end{proposition}

\begin{proof}
In (A), $S \cap I_r(0; e_3) = [-r_0, r_0]e_3$ for $r \ge r_0$ gives $r_{1\mathrm{D}}^+(0) = r_{1\mathrm{D}}(0) = r_0/\delta$. On each sphere $\partial B_\rho(0)$ with $\rho \in (r_0, 1)$, the two polar caps $\{|e \cdot e_3| > 1 - \Theta(\rho)\}$ occupy surface fraction $\Theta(\rho)$, so $S \cap \partial B_\rho(0)$ occupies surface fraction $1 - \Theta(\rho) \ge 1 - \Theta(R)$ for all $\rho \in (r_0, R]$ whenever $R \in (r_0, 1]$. Integrating over $\rho \in (0, R)$ gives $\delta_3(0, R) \ge 1 - \Theta(R)$ for all $R \in (r_0, 1]$, forcing either $R_{3\mathrm{D}}(0) \ge 1$ or $\Theta(R_{3\mathrm{D}}(0)) \ge 1 - \delta$, which yields \eqref{eq:horn-scales}. In (B), setting $w_\rho := \rho|\log\rho|^{-\gamma}$ for $\rho \in (0, 1/e)$, $h := \frac{2\delta}{1-\delta}w_d$, and $r_{\mathrm{slot}} := h + 2w_d = \frac{2}{1-\delta}w_d$ for sufficiently small $d \in (0, 1/e^2)$, the downward ray $I_{r_{\mathrm{slot}}}^+(x_0; -e_3)$ enters the empty slot $\{|x_3| < w_d\} \subset S_{\mathrm{slot}}^c$ at $t = h$ and remains inside $\{|x_3| < w_d\}$ up to $t = r_{\mathrm{slot}}$ (where $x_3 = -w_d$), giving $\delta_1^+(-e_3; x_0, r_{\mathrm{slot}}) = \delta$, while $\operatorname{dist}(x_0, S_{\mathrm{slot}}^c) = h(1 - o(1))$ gives $r_{1\mathrm{D}}^+(x_0) = r_{\mathrm{slot}}(1 - o(1)) \asymp w_d$ by Lemma~\ref{lem:attainment}(i) for every $\delta \in (0, 1)$. Likewise, $B_{\delta w_d}(x_0'') \subset S_{\mathrm{tunnel}}$ and $I_r(x_0''; e_1)$ stays in the empty cylindrical tunnel outside $[-\delta w_d, \delta w_d]e_1$ for $r \in [w_d, d/2]$ (giving $r_{1\mathrm{D}}^+(x_0'') = r_{1\mathrm{D}}(x_0'') = w_d$). For the 3D scales, rescaling $S_{\mathrm{slot}}$ by $w_d$ around $(d, 0, 0)$ on $0 < R \le \sqrt{d w_d}$ yields $\delta_3(x_0, R) \ge 1 - \frac{1-\delta}{2\sqrt{1+\delta+\delta^2}} - o(1) \ge \frac{1+\delta}{2} - o(1) > \delta$, while on $R \in [\sqrt{d w_d}, d/2]$ we have $w_{|x'|} \le 2w_d$ and $1 - \delta_3(x_0, R) \le 3w_d/R \to 0$; similarly, $\delta_3(x_0'', R) = 1$ for $R \le \delta w_d$ and $1 - \delta_3(x_0'', R) \le \frac{3(\frac{4}{3}c_\delta w_d)^2}{2R^2} < \frac{2}{3}(1-\delta)^2 < 1 - \delta$ for all $R \in (\delta w_d, d/2]$, whereas $|S_{\mathrm{slot}} \cap B_R(x_0)|_3 \le 8\pi d^2 R$ and $|S_{\mathrm{tunnel}} \cap B_R(x_0'')|_3 \le 4\pi d R^2$ for $R > 2d$, locking $R_{3\mathrm{D}}(x_0) \asymp d$ and $R_{3\mathrm{D}}(x_0'') \asymp d$ for every $\delta \in (0, 1)$.
\end{proof}

\section{Critical Navier--Stokes Singularities (\texorpdfstring{$\omega \in L^{3/2,\infty}$}{omega in L(3/2,infinity)}) and Exact Solenoidality}
\label{sec:critical-nse}

Consider the 3D unforced incompressible Navier--Stokes equations on $\R^3 \times (0, T^*)$ in vorticity-velocity formulation:
\begin{equation}
\label{eq:nse-vorticity}
\partial_t \omega + (u \cdot \nabla)\omega = S\omega + \nu \Delta \omega, \qquad \nabla \cdot u = 0, \qquad \omega = \nabla \times u,
\end{equation}
where $\nu > 0$ is the kinematic viscosity, $S = \frac{1}{2}(\nabla u + \nabla u^\top)$ is the symmetric rate-of-strain tensor (so $(\omega \cdot \nabla)u = S\omega$ since $\frac{1}{2}(\nabla u - \nabla u^\top)\omega = \frac{1}{2}\omega \times \omega = 0$, and equivalently $\partial_t\omega + \nabla \times (\omega \times u) = \nu\Delta\omega$), and $u(x,t)$ is reconstructed from $\omega(x,t)$ via the Biot--Savart law
\begin{equation}
\label{eq:biot-savart}
u(x,t) = -\frac{1}{4\pi} \int_{\R^3} \frac{(x-y) \times \omega(y,t)}{|x-y|^3} \dd y.
\end{equation}
By the classical Beale--Kato--Majda continuation criterion \cite{BKM84} (and its $\BMO$ refinement by Kozono and Taniuchi \cite{KT00}), a smooth solution $u$ on $(0, T^*)$ blows up at $T^*$ if and only if $\int_0^{T^*} \|\omega(\cdot, t)\|_{L^\infty(\R^3)}\dd t = \infty$, which requires $M(t) := \|\omega(\cdot, t)\|_{L^\infty(\R^3)}$ to satisfy $\limsup_{t \uparrow T^*} M(t) = \infty$ (with $M(t) \gtrsim (T^* - t)^{-1}$ under Type I scaling).

Under the natural Navier--Stokes scaling $u_\lambda(x,t) = \lambda u(\lambda x, \lambda^2 t)$ and $\omega_\lambda(x,t) = \lambda^2 \omega(\lambda x, \lambda^2 t)$, a spatial point concentration at a trajectory $X(t) \to x_* \in \R^3$ as $t \uparrow T^*$ is \emph{critical} if $|\omega(x,t)| = \mathcal{O}(|x - X(t)|^{-2})$. This concentration rate places $\omega(\cdot, t)$ in the scaling-invariant weak Lebesgue (Lorentz) space $L^{3/2,\infty}(\R^3)$ and the velocity $u(\cdot, t)$ in the critical Lorentz space $L^{3,\infty}(\R^3)$ (the weak-type endpoint of the Escauriaza--Seregin--\v{S}ver\'ak regularity class $L^\infty_t L^3_x(\R^3)$ \cite{ESS03}; see \cite{Gru26a,Gru26b}).

\subsection{Dynamic Build-Up Profile on \texorpdfstring{$(t_0, T^*)$}{(t0, T*)} in a Translating Frame}

Because any strong solution $u_{\mathrm{lab}}$ on $(0, T^*)$ is smooth and spatially analytic prior to the first putative singular time $T^*$ \cite{FT89,GK98,Gub10}, a singular $|x_{\mathrm{lab}} - X(t)|^{-2}$ profile cannot hold literally at $x_{\mathrm{lab}} = X(t)$ for $t < T^*$. Instead, as $t \uparrow T^*$, the solution undergoes a \emph{dynamic build-up} across an expanding annular range of scales $\mathcal{A}(t) = \{l(t) < |x_{\mathrm{lab}} - X(t)| < R_0\}$ regularized below a shrinking inner scale $l(t) \to 0^+$ (cf.~Section~3 of \cite{Gru26b}).

By passing to the translating coordinate frame $x = x_{\mathrm{lab}} - X(t)$ attached to a singular center trajectory $X \in C^1((0, T^*); \R^3)$ with $\lim_{t \uparrow T^*} X(t) = x_* \in \R^3$---denoting by $u(x,t) := u_{\mathrm{lab}}(x + X(t), t)$ the intrinsic Biot--Savart velocity, $\omega(x,t) := \nabla \times u(x,t)$, $p(x,t) := p_{\mathrm{lab}}(x + X(t), t)$, and $v(x,t) := u(x,t) - \dot{X}(t)$ the frame-relative advective velocity (where the vorticity equation \eqref{eq:nse-vorticity} is completely invariant with $u$ replaced by $v$, since a spatially uniform acceleration $\ddot{X}(t)$ is a pure pressure gradient \cite{Gru26b}, and $v \equiv u$ whenever $X(t) \equiv x_*$)---we may without loss of generality center the dynamic build-up at the origin $x = 0$.

\begin{definition}[Dynamic Build-Up to a Critical Spatial Point Singularity]
\label{def:dynamic-buildup}
Let $(u_{\mathrm{lab}}, p_{\mathrm{lab}})$ be a smooth strong solution to \eqref{eq:nse-vorticity} on $\R^3 \times (0, T^*)$, where $T^* > 0$ is the first putative singular time, and let $M(t) := \|\omega_{\mathrm{lab}}(\cdot, t)\|_{L^\infty(\R^3)}$ (so $\limsup_{t \uparrow T^*} M(t) = \infty$). We say that the flow exhibits a \emph{dynamic build-up to a critical spatial point singularity at $(0, T^*)$} (in a translating frame $x = x_{\mathrm{lab}} - X(t)$ with $X(t) \to x_* \in \R^3$) if there exist $t_0 \in (0, T^*)$, a macro-radius $R_0 \in (0, 1/e)$, a positive inner regularization scale $l \in C((t_0, T^*); (0, R_0/4))$ satisfying
\begin{equation}
\label{eq:inner-scale}
c_{\mathrm{core}} \nu^{1/2} M(t)^{-1/2} \le l(t) \le C_{\mathrm{core}} \nu^{1/2} M(t)^{-1/2}, \qquad \liminf_{t \uparrow T^*} l(t) = 0,
\end{equation}
and a time-dependent vector shape profile $\boldsymbol{\Phi}(x,t) = \Phi(x,t)\,\xi(x,t)$ (where $\Phi(x,t) \ge 0$ is the scalar magnitude shape factor and $\xi(x,t) := \omega(x,t)/|\omega(x,t)| \in \Sph$ is the unit vorticity direction wherever $|\omega(x,t)| > 0$) such that on the expanding annular build-up region
\begin{equation}
\label{eq:annulus-A}
\mathcal{A}(t) := \big\{x \in \R^3 : l(t) < |x| < R_0\big\}, \qquad t \in (t_0, T^*),
\end{equation}
the following properties hold uniformly for $t \in (t_0, T^*)$:
\begin{enumerate}
\item[(i)] \emph{(Critical Annular Representation and One-Sided Upper Envelope.)} On $\mathcal{A}(t)$,
\begin{equation}
\label{eq:critical-envelope}
\omega(x,t) = \frac{\boldsymbol{\Phi}(x,t)}{|x|^2} = \frac{\Phi(x,t)}{|x|^2}\,\xi(x,t), \qquad 0 \le \Phi(x,t) \le C_0,
\end{equation}
and for the six signed Cartesian components $\omega_i^\pm(x,t) := \max(\pm \omega_i(x,t), 0) = \Phi_i^\pm(x,t)|x|^{-2}$ ($i \in \{1,2,3\}$), we have $\Phi_i^\pm(x,t) = \Phi(x,t)\big(\xi(x,t)\cdot e_i\big)^\pm \in [0, C_0]$.
\item[(ii)] \emph{(Inner Core Regularization and Far-Field Control.)} Inside the inner ball $|x| \le l(t)$, $|\omega(x,t)| \le C_0 l(t)^{-2} \asymp M(t)$ with $\sup_{|x| \le 2l(t)} |\omega(x,t)| \ge c_0 l(t)^{-2}$ ($c_0 > 0$). Outside $B_{R_0}(0)$, writing $\|f\|_{L^{3/2,\infty}(\Omega)} := \sup_{\lambda > 0} \lambda\,|\{x \in \Omega : |f(x)| > \lambda\}|_3^{2/3}$, the far-field vorticity satisfies $\sup_{t \in (t_0, T^*)} \allowbreak \big(\|\omega(\cdot, t)\|_{L^\infty(\R^3 \setminus B_{R_0}(0))} + \allowbreak \|\omega(\cdot, t)\|_{L^{3/2,\infty}(\R^3 \setminus B_{R_0}(0))}\big) \le C_{\mathrm{ext}} < \infty$, generating a bounded far-field Biot--Savart velocity $u_{\mathrm{far}}(x,t) := -\frac{1}{4\pi}\int_{\R^3 \setminus B_{R_0}(0)} \frac{(x-y)\times\omega(y,t)}{|x-y|^3}\dd y$ with $C_{\mathrm{far}} := \allowbreak \sup_{t \in (t_0, T^*)} \allowbreak \sup_{|x| \le R_0/2} |u_{\mathrm{far}}(x,t)| < \infty$ (automatic from $C_{\mathrm{ext}} < \infty$ by Lemma~\ref{lem:lorentz-supremum-interp}).
\end{enumerate}
\end{definition}

\begin{remark}[Scale-Invariant Core Smoothness Versus Sub-Scale Gradient Growth]
\label{rem:scale-invariant-smoothness}
Definition~\ref{def:dynamic-buildup} deliberately imposes no a priori pointwise bound on the dimensionless core gradient modulus $\mathcal{G}(x,t) := \max(|x|, l(t))\big(|\nabla \ln \Phi(x,t)| + |\nabla \xi(x,t)|\big)$ wherever $\Phi(x,t) > 0$ in $B_{R_0}(0)$. A build-up core (or subregion thereof) is said to be \emph{scale-invariantly smooth} when there exist time-independent constants $C_\Phi, C_1 > 0$ such that
\begin{equation}
\label{eq:direction-gradient}
|\nabla \ln \Phi(x,t)| \le \frac{C_\Phi}{\max(|x|, l(t))}, \qquad |\nabla \xi(x,t)| \le \frac{C_1}{\max(|x|, l(t))}.
\end{equation}
Differentiating $\omega = \Phi|x|^{-2}\xi$ shows that \eqref{eq:direction-gradient} implies $|\nabla \omega_i(x,t)| \le C_0(C_\Phi + 2 + C_1)|x|^{-3}$ on $\mathcal{A}(t)$, which by the Mean Value Theorem and Lemma~\ref{lem:attainment}(i) forces $r_{1\mathrm{D}}^+(x_0(t), t) \asymp d(t) \asymp R_{3\mathrm{D}}(x_0(t), t)$ around every strictly active annular point ($\omega_i^\pm(x_0(t), t) \ge (1+c)\lambda(t)$ at $|x_0(t)| = d(t) \in [2l(t), R_0/2]$, $\lambda(t) \asymp d(t)^{-2}$) and confines the flow to scale-invariant ``1D-rigid'' geometries (investigated in the companion work \cite{Gru26d}). Conversely, unbounded growth $\mathcal{G}(x,t) \gg 1$ (such as $\mathcal{G}(x,t) \gtrsim |\log|x||^\gamma$ across thin nodal shear layers, directional collars, or spiral turns) is the exact analytical mechanism generating either the sub-critical escape channels of Section~\ref{sec:configurations} ($r_{1\mathrm{D}}^+ \ll R_{3\mathrm{D}}$) or super-critical viscous dissipation.
\end{remark}

\begin{remark}[Dynamic Thresholds $\lambda(t)$, Active Scales $d(t)$, and Translation Invariance]
\label{rem:dynamic-thresholds}
For any $t \in (t_0, T^*)$ and threshold $\lambda(t) \in [C_0 R_0^{-2}, \alpha M(t)]$ ($\alpha \in (0, 1)$), the time-slice super-level sets
\begin{equation}
\label{eq:dynamic-superlevel}
S_{\lambda(t)}(t) := \big\{x \in \R^3 : |\omega(x,t)| > \lambda(t)\big\}, \quad S_{\lambda(t)}^{i,\pm}(t) := \big\{x \in \R^3 : \omega_i^\pm(x,t) > \lambda(t)\big\}
\end{equation}
are evaluated at active reference points $x_0(t) \in B_{R_0/2}(0)$ at dynamic scale $d(t) := \allowbreak \max(|x_0(t)|,\allowbreak l(t)) \asymp \allowbreak \lambda(t)^{-1/2} \in [l(t), R_0/2]$. Because Lebesgue measure and Euclidean balls/segments are translation-invariant, shifting $x_{\mathrm{lab}} \mapsto x_{\mathrm{lab}} - X(t)$ leaves $\delta_1^+(e; x_0(t), r)$, $\delta_1(e; x_0(t), r)$, $\delta_3(x_0(t), R)$, $r_{1\mathrm{D}}^+(x_0(t), t)$, $r_{1\mathrm{D}}(x_0(t), t)$, and $R_{3\mathrm{D}}(x_0(t), t)$ completely unchanged. Whenever an active lobe of $S_{\lambda(t)}^{i,\pm}(t)$ occupies a solid-angle fraction $> \delta$ inside balls around $x_0(t)$ up to radius $\asymp d(t)$, the 3D volumetric $\delta$-sparseness scale is locked at the critical scale:
\begin{equation}
\label{eq:R3D-critical}
R_{3\mathrm{D}}\big(x_0(t), t; \omega_i^\pm\big) \asymp d(t) \asymp \lambda(t)^{-1/2}.
\end{equation}
\end{remark}

We next verify that Definition~\ref{def:dynamic-buildup} implies uniform $L^{3/2,\infty}(\R^3)$ vorticity bounds, critical $L^{3,\infty}(\R^3)$ Biot--Savart velocity bounds, global $L^2(\R^3)$ vorticity and $L^\infty(\R^3)$ velocity interpolation bounds without auxiliary $L^1$ hypotheses, and the singular-integral representation of the rate-of-strain tensor $S(x,t)$.

\begin{lemma}[Lorentz Distribution Bound and Core Biot--Savart Velocity/Strain Estimates]
\label{lem:lorentz-biot-savart}
Suppose $\omega(\cdot, t)$ satisfies Definition~\ref{def:dynamic-buildup} on $(t_0, T^*)$. Then for every $t \in (t_0, T^*)$:
\begin{enumerate}
\item[(i)] \emph{(Uniform Weak-$L^{3/2}$ Distribution Bound.)} For every threshold $\lambda > 0$,
\begin{equation}
\label{eq:lorentz-bound}
\big|\{x \in \R^3 : |\omega(x,t)| > \lambda\}\big|_3 \le \left(\tfrac{4\pi}{3} C_0^{3/2} + C_{\mathrm{ext}}^{3/2}\right) \lambda^{-3/2} =: C_L^{3/2} \lambda^{-3/2},
\end{equation}
and the global 3D volumetric $\delta$-sparseness scale around any point $x_0 \in \R^3$ is bounded above by $R_{3\mathrm{D}}(x_0, t; S_\lambda(t)) \le \big(\frac{C_0^{3/2} + \frac{3}{4\pi}C_{\mathrm{ext}}^{3/2}}{\delta}\big)^{1/3} \lambda^{-1/2}$.
\item[(ii)] \emph{(Pointwise Core Velocity and $L^{3,\infty}$ Bound.)} Decomposing $u = u_{\mathrm{near}} + u_{\mathrm{far}}$ via \eqref{eq:biot-savart} with $u_{\mathrm{near}}(x,t) := \frac{1}{4\pi}\nabla \times \int_{B_{R_0}(0)} |x-y|^{-1}\omega(y,t)\dd y = -\frac{1}{4\pi}\int_{B_{R_0}(0)} \frac{(x-y)\times\omega(y,t)}{|x-y|^3}\dd y$, we have $|u_{\mathrm{near}}(x,t)| \le \frac{\pi^2 C_0}{4|x|}$ for all $x \in \R^3 \setminus \{0\}$, and for all $|x| \le R_0/2$:
\begin{equation}
\label{eq:core-velocity-bound}
\begin{aligned}
|u(x,t)| &\le \frac{\pi^2 C_0}{2\max(|x|, l(t))} + C_{\mathrm{far}} \le \frac{C_u}{\max(|x|, l(t))}, \\
C_u &:= \frac{\pi^2 C_0}{2} + \frac{R_0}{2}C_{\mathrm{far}}.
\end{aligned}
\end{equation}
\item[(iii)] \emph{(Singular Integral Representation of Strain and Stretching.)} For $x \in \R^3$, the rate-of-strain tensor $S(x,t) = \frac{1}{2}(\nabla u + \nabla u^\top)$ and (wherever $|\omega(x,t)| > 0$) the scalar stretching rate $\alpha(x,t) = \xi(x,t) \cdot S(x,t)\xi(x,t)$ are given by the principal-value singular integrals \cite{CF93,Gru09,Gru26a}
\begin{align}
\label{eq:strain-p-v}
S(x,t) &= \frac{3}{8\pi}\,\mathrm{p.v.}\int_{\R^3} \Big[\big(\hat{y}\times\omega(x-y,t)\big)\otimes\hat{y} \nonumber\\
&\qquad\qquad\qquad + \hat{y}\otimes\big(\hat{y}\times\omega(x-y,t)\big)\Big] \frac{\dd y}{|y|^3}, \\
\label{eq:CF-stretching}
\alpha(x,t) &= \frac{3}{4\pi}\,\mathrm{p.v.}\int_{\R^3} (\xi(x,t)\cdot\hat{y})\det\big[\hat{y}, \xi(x-y,t), \xi(x,t)\big] \nonumber\\
&\qquad\qquad\qquad \times |\omega(x-y,t)|\,\frac{\dd y}{|y|^3},
\end{align}
where $\hat{y} = y/|y|$ and $\xi(x-y,t)|\omega(x-y,t)| := \omega(x-y,t)$. In particular, the geometric kernel $\mathcal{K}(x,y,t) := (\xi(x,t)\cdot\hat{y})\allowbreak\det[\hat{y}, \xi(x-y,t), \xi(x,t)]$ vanishes identically whenever $\xi(x-y,t) = \pm \xi(x,t)$.
\end{enumerate}
\end{lemma}

\begin{proof}
(i) By Definition~\ref{def:dynamic-buildup}(i)--(ii), $|\omega(x,t)| \le C_0 \min(|x|^{-2}, l(t)^{-2})$ on $B_{R_0}(0)$. Hence $\{x \in B_{R_0}(0) : |\omega(x,t)| > \lambda\}$ is empty if $\lambda \ge C_0 l(t)^{-2}$ and is contained in the ball $B_{(C_0/\lambda)^{1/2}}(0)$ of volume $\frac{4\pi}{3}(C_0/\lambda)^{3/2}$ if $\lambda < C_0 l(t)^{-2}$. Adding the exterior distribution bound $|\{x \in \R^3 \setminus B_{R_0}(0) : |\omega(x,t)| > \lambda\}|_3 \le C_{\mathrm{ext}}^{3/2}\lambda^{-3/2}$ yields \eqref{eq:lorentz-bound}. Since $\delta_3(x_0, R; S_\lambda(t)) \le \frac{|S_\lambda(t)|_3}{\frac{4}{3}\pi R^3} \le \frac{C_L^{3/2}\lambda^{-3/2}}{\frac{4}{3}\pi R^3}$, setting the right-hand side equal to $\delta$ gives the upper bound on $R_{3\mathrm{D}}$.

(ii) Using the exact Riesz convolution identity $\int_{\R^3} |y|^{-2}|x-y|^{-2}\dd y = \pi^3 |x|^{-1}$ (which follows from $\mathcal{F}(|\cdot|^{-2})(\xi) = 2\pi^2|\xi|^{-1}$ and $\mathcal{F}(|\cdot|^{-1})(\xi) = 4\pi|\xi|^{-2}$; cf.~Section~7.2 of \cite{Gru26b}), since $|\omega(y,t)| \le C_0\min(|y|^{-2}, l(t)^{-2}) \le C_0|y|^{-2}$ throughout $B_{R_0}(0)\setminus\{0\}$, we have for all $x \in \R^3 \setminus \{0\}$:
\[
|u_{\mathrm{near}}(x,t)| \le \frac{1}{4\pi}\int_{B_{R_0}(0)} \frac{|\omega(y,t)|}{|x-y|^2}\dd y \le \frac{C_0}{4\pi}\int_{\R^3} \frac{\dd y}{|y|^2|x-y|^2} = \frac{\pi^2 C_0}{4|x|}.
\]
For $|x| < l(t)$, splitting the integral into $|y| \le 2l(t)$ (where $|\omega(y,t)| \le C_0 l(t)^{-2}$ and, by symmetric decreasing rearrangement, $\int_{|y|\le 2l(t)} |x-y|^{-2}\dd y \le \int_{|y|\le 2l(t)} |y|^{-2}\dd y = 8\pi l(t)$) and $2l(t) < |y| < R_0$ (where $|x-y| \ge |y|/2$, $|\omega(y,t)| \le C_0 |y|^{-2}$, and $\int_{2l(t)}^{R_0} 4r^{-2}\dd r \le 2 l(t)^{-1}$) gives $|u_{\mathrm{near}}(x,t)| \le \frac{2C_0}{l(t)} + \frac{2C_0}{l(t)} = \frac{4C_0}{l(t)} \le \frac{\pi^2 C_0}{2 l(t)}$, proving \eqref{eq:core-velocity-bound}.

(iii) Differentiating \eqref{eq:biot-savart} inside the Calder\'on--Zygmund principal value \cite{CF93,Ste93} yields \eqref{eq:strain-p-v}, since the local Dirac delta term $-\frac{1}{3}\omega(x,t)\times(\cdot)$ is skew-symmetric and drops out upon symmetrizing $\nabla u$. Contracting \eqref{eq:strain-p-v} with $\xi(x,t) \otimes \xi(x,t)$ and using $(\hat{y}\times\xi(x-y,t))\cdot\xi(x,t) = \det[\hat{y}, \xi(x-y,t), \xi(x,t)]$ yields \eqref{eq:CF-stretching}.
\end{proof}

\begin{lemma}[Sharp Lorentz--Supremum $L^2$ Vorticity and $L^\infty$ Biot--Savart Interpolation]
\label{lem:lorentz-supremum-interp}
Let $\omega : \R^3 \to \R^3$ be measurable with $\|\omega\|_{L^\infty(\R^3)} = M < \infty$ and $|\{x \in \R^3 : |\omega(x)| > \lambda\}|_3 \le C_L^{3/2}\lambda^{-3/2}$ for all $\lambda > 0$. Then $\omega \in L^2(\R^3)$ and the Biot--Savart velocity $u(x) = -\frac{1}{4\pi}\int_{\R^3} \frac{(x-y)\times\omega(y)}{|x-y|^3}\dd y$ belongs to $L^\infty(\R^3)$, satisfying the sharp universal bounds
\begin{equation}
\label{eq:lorentz-L2-Linfty}
\|\omega\|_{L^2(\R^3)} \le 2\,C_L^{3/4}\,M^{1/4}, \qquad \|u\|_{L^\infty(\R^3)} \le \left(\frac{6}{\pi}\right)^{1/3} C_L^{1/2}\,M^{1/2}.
\end{equation}
In particular, under Definition~\ref{def:dynamic-buildup}(ii), the exterior vorticity $\omega\ind_{\R^3 \setminus B_{R_0}(0)}$ automatically generates a globally bounded far-field velocity $\|u_{\mathrm{far}}(\cdot, t)\|_{L^\infty(\R^3)} \le (6/\pi)^{1/3} C_{\mathrm{ext}}$ for all $t \in (t_0, T^*)$.
\end{lemma}

\begin{proof}
Layer-cake integration gives $\|\omega\|_{L^2(\R^3)}^2 = 2\int_0^M \lambda\,|\{|\omega| > \lambda\}|_3\dd\lambda \le 2 C_L^{3/2}\int_0^M \lambda^{-1/2}\dd\lambda = 4 C_L^{3/2} M^{1/2}$, yielding the $L^2$ bound. For the velocity bound, $|u(x)| \le \frac{1}{4\pi}\int_{\R^3} |\omega(x - z)|\,|z|^{-2}\dd z$. Denoting the one-dimensional non-increasing rearrangements on $(0, \infty)$ by $|\omega|^*(v) \le \min(M, C_L v^{-2/3})$ and $K^*(v) = \frac{1}{4\pi}\big(\frac{4\pi}{3v}\big)^{2/3}$, the Hardy--Littlewood rearrangement inequality \cite{BS88,LL01} (cf.~O'Neil's Lorentz convolution inequality \cite{ONe63}) split at the transition volume $V_* := (C_L / M)^{3/2}$ gives
\[
|u(x)| \le \int_0^{V_*} M\,\frac{1}{4\pi}\left(\frac{4\pi}{3v}\right)^{2/3}\dd v + \int_{V_*}^\infty C_L v^{-2/3}\,\frac{1}{4\pi}\left(\frac{4\pi}{3v}\right)^{2/3}\dd v = \left(\frac{6}{\pi}\right)^{1/3} C_L^{1/2}\,M^{1/2},
\]
establishing \eqref{eq:lorentz-L2-Linfty}. Applying the second bound to $\omega\ind_{\R^3\setminus B_{R_0}(0)}$ with $M, C_L \le C_{\mathrm{ext}}$ yields the global bound on $u_{\mathrm{far}}$.
\end{proof}

\subsection{Exact Spherical Hodge--de Rham Solenoidality and Poloidal--Toroidal Biot--Savart Calculus}

A remarkable algebraic property of the critical Navier--Stokes exponent $|x|^{-2}$ in dimension $d = 3$ is that the spherical volume Jacobian $r^2$ in the divergence operator $\nabla \cdot \mathbf{V} = \frac{1}{r^2}\partial_r(r^2 V_{\mathrm{rad}}) + \frac{1}{r}\operatorname{div}_{\Sph} \mathbf{V}_{\mathrm{tan}}$ exactly cancels the radial factor $r^{-2}$. Combining this cancellation with the Hodge--de Rham decomposition on $\Sph$ and Gauss's theorem on half-annuli yields an exact structural characterization of all solenoidal critical profiles on $\mathcal{A}(t)$, together with an explicit sphere-local inversion of the Biot--Savart law for the poloidal component.

\begin{proposition}[Spherical Hodge--de Rham Solenoidality and Equatorial Flux Balance on $\mathcal{A}(t)$]
\label{prop:solenoidal-char}
Write $r = |x| \in (l(t), R_0)$, $e = x/|x| \in \Sph$, and $\tau := \log(1/|x|) \in (\log(1/R_0), \log(1/l(t)))$, and decompose the vector shape factor in \eqref{eq:critical-envelope} into its radial and tangential spherical components:
\begin{equation}
\label{eq:radial-tan-decomp}
\omega(x,t) = \frac{1}{|x|^2} \Big( \Phi_{\mathrm{rad}}(e, \tau, t)\,e + \boldsymbol{\Omega}_{\mathrm{tan}}(e, \tau, t) \Big), \qquad \boldsymbol{\Omega}_{\mathrm{tan}}(e, \tau, t) \cdot e = 0.
\end{equation}
Then for each $t \in (t_0, T^*)$, $\omega(\cdot, t)$ satisfies $\nabla \cdot \omega(\cdot, t) = 0$ on $\mathcal{A}(t)$ with zero net core flux $\int_{\partial B_{l(t)}(0)} \omega(y,t)\cdot(y/|y|)\dd\mathcal{H}^2(y) = 0$ (which holds automatically for every smooth solenoidal field on $\R^3$, and characterizes smooth solenoidal extendability across $\overline{B_{l(t)}(0)}$) if and only if conditions (i) and (ii) below hold; under these conditions, the flux balance (iii) also holds:
\begin{enumerate}
\item[(i)] \emph{(Pointwise Spherical Divergence Balance and Hodge--de Rham Decomposition.)} On $\Sph \times (\log(1/R_0), \log(1/l(t)))$,
\begin{equation}
\label{eq:spherical-div-balance}
\operatorname{div}_{\Sph} \boldsymbol{\Omega}_{\mathrm{tan}}(e, \tau, t) = \partial_\tau \Phi_{\mathrm{rad}}(e, \tau, t),
\end{equation}
and consequently $\boldsymbol{\Omega}_{\mathrm{tan}}$ admits the unique orthogonal $L^2(\Sph)$ Hodge--de Rham decomposition
\begin{equation}
\label{eq:spherical-hodge}
\boldsymbol{\Omega}_{\mathrm{tan}}(e, \tau, t) = \nabla_{\Sph}\Delta_{\Sph}^{-1}\big(\partial_\tau \Phi_{\mathrm{rad}}(e, \tau, t)\big) + e \times \nabla_{\Sph}\Psi_{\mathrm{swirl}}(e, \tau, t),
\end{equation}
where $\Psi_{\mathrm{swirl}}(\cdot, \tau, t) \in C^\infty(\Sph)$ is a zero-mean toroidal stream function on $\Sph$ generating closed spherical vortex loops ($\operatorname{div}_{\Sph}(e \times \nabla_{\Sph}\Psi_{\mathrm{swirl}}) \equiv 0$).
\item[(ii)] \emph{(Zero Spherical Mean Condition.)} For every logarithmic scale $\tau \in (\log(1/R_0), \log(1/l(t)))$,
\begin{equation}
\label{eq:zero-spherical-mean}
\int_{\Sph} \Phi_{\mathrm{rad}}(e, \tau, t) \dd\sigma(e) = 0.
\end{equation}
Whenever $\Phi_{\mathrm{rad}}(e, \tau, t)$ varies with scale through a logarithmic modulation $\tau^{-\gamma} = |\log|x||^{-\gamma}$ with $\tau$-uniform $C^k(\Sph)$ angular regularity (and unconditionally for $k = 0$), its logarithmic scale derivative $\partial_\tau \Phi_{\mathrm{rad}} = \mathcal{O}(\tau^{-\gamma-1})$ is one full logarithmic order smaller, and the irrotational tangential correction $\boldsymbol{\Omega}_{\mathrm{tan}}^{\mathrm{irr}} := \nabla_{\Sph} \Delta_{\Sph}^{-1}(\partial_\tau \Phi_{\mathrm{rad}})$ satisfies
\begin{equation}
\label{eq:tan-correction-small}
\|\boldsymbol{\Omega}_{\mathrm{tan}}^{\mathrm{irr}}(\cdot, \tau, t)\|_{C^k(\Sph)} \le C_k \|\partial_\tau \Phi_{\mathrm{rad}}(\cdot, \tau, t)\|_{C^k(\Sph)} = \mathcal{O}\big(|\log|x||^{-\gamma-1}\big) \quad \text{as } |x| \to 0.
\end{equation}
\item[(iii)] \emph{(Equatorial Hemispherical Flux Balance and One-Sidedness of Definition~\ref{def:dynamic-buildup}.)} For any unit vector $n \in \Sph$ and any radii $l(t) \le \rho_1 < \rho_2 < R_0$, let $P_n(\rho_1, \rho_2) := \{x \in \R^3 : \allowbreak x \cdot n = 0, \, \rho_1 < |x| < \rho_2\}$ denote the equatorial planar annulus and $\Gamma_n(r, t) := \int_{\{e \in \Sph : e \cdot n > 0\}} \Phi_{\mathrm{rad}}(e, -\log r, t)\dd\sigma(e)$ the hemispherical cap flux. Then
\begin{equation}
\label{eq:equatorial-flux-identity}
\begin{aligned}
\int_{P_n(\rho_1, \rho_2)} \omega(x,t) \cdot n \dd\mathcal{H}^2(x) &= \Gamma_n(\rho_2, t) - \Gamma_n(\rho_1, t), \\
\left|\int_{P_n(\rho_1, \rho_2)} \omega(x,t) \cdot n \dd\mathcal{H}^2(x)\right| &\le 4\pi C_0,
\end{aligned}
\end{equation}
independently of the ratio $\rho_2/\rho_1$.
\end{enumerate}
\end{proposition}

\begin{proof}
(i)--(ii) In spherical coordinates $(r, e) \in (l(t), R_0) \times \Sph$ with $\tau = -\log r$ (so $r\partial_r = -\partial_\tau$), substituting $V_{\mathrm{rad}} = r^{-2}\Phi_{\mathrm{rad}}(e, \tau, t)$ and $\mathbf{V}_{\mathrm{tan}} = r^{-2}\boldsymbol{\Omega}_{\mathrm{tan}}(e, \tau, t)$ into the 3D divergence operator yields
\[
\nabla \cdot \omega(x,t) = \frac{1}{r^2}\partial_r\big(\Phi_{\mathrm{rad}}(e, \tau, t)\big) + \frac{1}{r^3}\operatorname{div}_{\Sph} \boldsymbol{\Omega}_{\mathrm{tan}}(e, \tau, t) = \frac{1}{r^3}\Big(-\partial_\tau \Phi_{\mathrm{rad}}(e, \tau, t) + \operatorname{div}_{\Sph} \boldsymbol{\Omega}_{\mathrm{tan}}(e, \tau, t)\Big),
\]
which vanishes on $\mathcal{A}(t)$ if and only if \eqref{eq:spherical-div-balance} holds. Applying Gauss's divergence theorem on the spherical shell $\{l(t) < |y| < r\}$ ($r = e^{-\tau} \in (l(t), R_0)$) together with zero net core flux across $\partial B_{l(t)}(0)$ gives
\[
0 = \int_{\partial B_r(0)} \omega(y,t) \cdot \frac{y}{|y|} \dd\mathcal{H}^2(y) = \int_{\Sph} \Phi_{\mathrm{rad}}(e, \tau, t) \dd\sigma(e),
\]
proving \eqref{eq:zero-spherical-mean}. Differentiating \eqref{eq:zero-spherical-mean} with respect to $\tau$ ensures $\int_{\Sph} \partial_\tau \Phi_{\mathrm{rad}}(e, \tau, t)\dd\sigma(e) = 0$. Since the first de Rham cohomology group of $\Sph$ is trivial ($H^1_{\mathrm{dR}}(\Sph) = 0$), every smooth tangential vector field on $\Sph$ decomposes orthogonally as $\boldsymbol{\Omega}_{\mathrm{tan}} = \nabla_{\Sph}\varphi + e \times \nabla_{\Sph}\Psi_{\mathrm{swirl}}$, where $\operatorname{div}_{\Sph}\boldsymbol{\Omega}_{\mathrm{tan}} = \Delta_{\Sph}\varphi = \partial_\tau \Phi_{\mathrm{rad}}$ uniquely determines the zero-mean potential $\varphi = \Delta_{\Sph}^{-1}(\partial_\tau\Phi_{\mathrm{rad}})$, establishing \eqref{eq:spherical-hodge} and \eqref{eq:tan-correction-small} (since $\nabla_{\Sph}\Delta_{\Sph}^{-1}$ has integrable kernel $\mathcal{O}(|e-e'|^{-1})$ on $\Sph$ and commutes equivariantly with $SO(3)$ rotations).

(iii) Apply the divergence theorem to $\nabla \cdot \omega = 0$ on the upper half-annulus $H_n(\rho_1, \rho_2) := \{x \in \R^3 : x \cdot n > 0, \, \rho_1 < |x| < \rho_2\}$, whose oriented boundary consists of the outer hemisphere $\{|x|=\rho_2, \, x\cdot n > 0\}$ (outward normal $+\hat{x}$), the inner hemisphere $\{|x|=\rho_1, \, x\cdot n > 0\}$ (outward normal $-\hat{x}$), and the planar annulus $P_n(\rho_1, \rho_2)$ (outward normal $-n$). Since $|\Phi_{\mathrm{rad}}| \le \Phi \le C_0$ on $\mathcal{A}(t)$ and each hemisphere has surface measure $2\pi$, $|\Gamma_n(r,t)| \le 2\pi C_0$ for all $r \in [\rho_1, \rho_2]$, yielding \eqref{eq:equatorial-flux-identity} (cf.~Proposition~3.3 of \cite{Gru26b}).
\end{proof}

\begin{proposition}[Exact Spherical Hodge--Biot--Savart Inversion and Global Radial Vorticity Moment Equation]
\label{prop:spherical-hodge-bs}
Under the Hodge--de Rham decomposition \eqref{eq:radial-tan-decomp}--\eqref{eq:spherical-hodge} on $\mathcal{A}(t) = \{l(t) < r < R_0\}$ ($e = x/r \in \Sph$, $\tau = -\log r$), write $\omega = \omega_{\mathrm{pol}} + \omega_{\mathrm{tor}}$ with
\begin{equation}
\label{eq:pol-tor-vorticity}
\begin{aligned}
\omega_{\mathrm{pol}}(x,t) &:= \frac{1}{r^2}\Big(\Phi_{\mathrm{rad}}(e, \tau, t)\,e - \nabla_{\Sph}\big(\partial_\tau \chi(e, \tau, t)\big)\Big), \\
\omega_{\mathrm{tor}}(x,t) &:= \frac{1}{r^2}\,e \times \nabla_{\Sph}\Psi_{\mathrm{swirl}}(e, \tau, t),
\end{aligned}
\end{equation}
where $\chi(\cdot, \tau, t) := (-\Delta_{\Sph})^{-1}\Phi_{\mathrm{rad}}(\cdot, \tau, t)$ has zero mean on $\Sph$. Then:
\begin{enumerate}
\item[(i)] \emph{(Exact Sphere-Local Poloidal Velocity and Toroidal Green's Operator.)} For \emph{arbitrary} radial scale dependence in $\tau$, the divergence-free velocity fields
\begin{equation}
\label{eq:pol-tor-velocity}
\begin{aligned}
u_{\mathrm{pol}}(x,t) &:= -\frac{1}{r}\,e \times \nabla_{\Sph}\chi(e, \tau, t), \\
u_{\mathrm{tor}}(x,t) &:= -\frac{1}{r}\Big((-\Delta_{\Sph} F)\,e + \nabla_{\Sph}(F - \partial_\tau F)\Big),
\end{aligned}
\end{equation}
where $F(e, \tau, t)$ solves $\big(-\partial_\tau^2 + \partial_\tau - \Delta_{\Sph}\big)F = \Psi_{\mathrm{swirl}}$, satisfy $\nabla \cdot u_{\mathrm{pol}} = \nabla \cdot u_{\mathrm{tor}} = 0$, $\nabla \times u_{\mathrm{pol}} = \omega_{\mathrm{pol}}$, and $\nabla \times u_{\mathrm{tor}} = \omega_{\mathrm{tor}}$ identically on $\mathcal{A}(t)$ (so $u = u_{\mathrm{pol}} + u_{\mathrm{tor}} + \nabla h_{\mathrm{harm}}$ with $\Delta h_{\mathrm{harm}} = 0$ on $\mathcal{A}(t)$). In particular, $u_{\mathrm{pol}} \cdot e \equiv 0$ vanishes identically: modulo core and exterior boundary-harmonic tails $\nabla h_{\mathrm{harm}}$ on $\mathcal{A}(t)$, all self-induced radial velocity $u_r$ and radial strain $S_{rr} = \partial_r u_r$ arise from the toroidal swirl $\Psi_{\mathrm{swirl}}$.
\item[(ii)] \emph{(Global Translating-Frame Radial Vorticity PDE and Spherical Surface-Divergence Law.)} For any smooth solution in a translating frame $x = x_{\mathrm{lab}} - X(t)$ with $v(x,t) := u(x,t) - \dot{X}(t)$ (solving $\partial_t\omega + (v\cdot\nabla)\omega = S\omega + \nu\Delta\omega$), the scalar radial vorticity moment $x \cdot \omega(x,t)$ satisfies globally on $\R^3 \times (0, T^*)$
\begin{equation}
\label{eq:global-radial-vorticity-pde}
(\partial_t + v \cdot \nabla - \nu \Delta)(x \cdot \omega) = (\omega \cdot \nabla)(x \cdot v),
\end{equation}
while on every sphere $\partial B_r(0)$ the tangential projection $u_{\mathrm{tan}} = u - u_r e$ of any divergence-free velocity field obeys the exact identity
\begin{equation}
\label{eq:surface-div-law}
\operatorname{div}_{\Sph}(u_{\mathrm{tan}}) = -\big(2 u_r + r S_{rr}\big), \qquad S_{rr} = \partial_r u_r.
\end{equation}
\end{enumerate}
\end{proposition}

\begin{proof}
(i) Since $u_{\mathrm{pol}} \cdot e = 0$ and $\operatorname{div}_{\Sph}(e \times \nabla_{\Sph}\chi) = 0$, $\nabla \cdot u_{\mathrm{pol}} = 0$. Using $r\partial_r = -\partial_\tau$, the spherical curl formula gives $e \cdot (\nabla \times u_{\mathrm{pol}}) = \frac{1}{r}\operatorname{div}_{\Sph}\big(e \times u_{\mathrm{pol}}\big) = \frac{1}{r^2}(-\Delta_{\Sph}\chi) = \frac{1}{r^2}\Phi_{\mathrm{rad}}$ and $(\nabla \times u_{\mathrm{pol}})_{\mathrm{tan}} = \frac{1}{r}e \times \partial_r(r u_{\mathrm{pol}}) = -\frac{1}{r^2}\nabla_{\Sph}(\partial_\tau\chi)$, matching $\omega_{\mathrm{pol}}$. Setting $A_{\mathrm{tor}} := e \times \nabla_{\Sph} F$, we have $u_{\mathrm{tor}} := \nabla \times A_{\mathrm{tor}}$, which yields the second formula in \eqref{eq:pol-tor-velocity}, satisfies $\nabla \cdot u_{\mathrm{tor}} = 0$, and on each spherical harmonic mode $Y_{\ell m}$ ($-\Delta_{\Sph}Y_{\ell m} = \ell(\ell+1)Y_{\ell m}$, $\ell \ge 1$, where characteristic roots $\ell+1$ and $-\ell$ yield a smooth zero-mean Dirichlet solution $F$ on $\Sph\times(\log(1/R_0), \log(1/l(t)))$) gives $\nabla \times u_{\mathrm{tor}} = -\Delta A_{\mathrm{tor}} = \frac{1}{r^2}\big(-\partial_\tau^2 + \partial_\tau + \ell(\ell+1)\big)F_{\ell m}\,e \times \nabla_{\Sph}Y_{\ell m} = \omega_{\mathrm{tor}}$.

(ii) Expanding $(v \cdot \nabla)(x \cdot \omega) = v \cdot \omega + x \cdot (v \cdot \nabla)\omega$, $(\omega \cdot \nabla)(x \cdot v) = \omega \cdot v + x \cdot (\omega \cdot \nabla)v$, and $\Delta(x_k\omega_k) = x_k\Delta\omega_k + 2\partial_k\omega_k = x \cdot \Delta\omega$ (since $\nabla \cdot \omega = 0$) yields \eqref{eq:global-radial-vorticity-pde}. Expanding $0 = \nabla \cdot u = \frac{1}{r^2}\partial_r(r^2 u_r) + \frac{1}{r}\operatorname{div}_{\Sph}(u_{\mathrm{tan}}) = \frac{1}{r}(2u_r + r\partial_r u_r + \operatorname{div}_{\Sph} u_{\mathrm{tan}})$ yields \eqref{eq:surface-div-law}.
\end{proof}

\begin{remark}[Kinematic Role of Spherical Hodge--Biot--Savart Inversion]
\label{rem:hodge-bs-bridge}
Proposition~\ref{prop:spherical-hodge-bs} isolates the exact mechanism driving compressive and swirling shear in Section~\ref{sec:configurations}: because $u_{\mathrm{pol}} \cdot e \equiv 0$, purely poloidal vorticity cores induce zero radial velocity and zero radial normal strain $S_{rr} = \partial_r u_r$ modulo core/exterior harmonic tails $\nabla h_{\mathrm{harm}}$, so annular self-induced biaxial stagnation compression ($S_{rr} \ne 0$) and centrifugal swirl are driven by the toroidal stream function $\Psi_{\mathrm{swirl}}$ via \eqref{eq:pol-tor-velocity} and \eqref{eq:surface-div-law}. Together with the global moment law \eqref{eq:global-radial-vorticity-pde}, this decomposition also provides the dynamical backbone for the companion analysis \cite{Gru26d} of residual 1D-rigid critical configurations ($r_{1\mathrm{D}}^+ \asymp R_{3\mathrm{D}}$).
\end{remark}

\section{Canonical 3D Vortex Configurations (\texorpdfstring{$r_{1\mathrm{D}}^+ \ll R_{3\mathrm{D}}$}{r1D+ << R3D})}
\label{sec:configurations}

Equipped with Definition~\ref{def:dynamic-buildup} and Proposition~\ref{prop:solenoidal-char}, we now analyze six canonical 3D Navier--Stokes vortex configurations during a dynamic critical build-up on $(t_0, T^*)$, demonstrating in each case how solenoidality ($\nabla\cdot\omega = 0$) and incompressibility ($\operatorname{tr} S = 0$) generate signed nodal, collar, and axial-chimney structures whose compression, shear, or winding enforces $r_{1\mathrm{D}}^+(x_0(t), t) \ll R_{3\mathrm{D}}(x_0(t), t)$ (and polynomial sub-criticality $r_{1\mathrm{D}}^+ \ll \rho_{\mathrm{anal}}(t)$ in two-scale rings) at active points $x_0(t)$ at scale $d(t) = \max(|x_0(t)|, l(t)) \asymp \lambda(t)^{-1/2}$.

\subsection{Configuration 1: Signed Component Nodal Interfaces (\texorpdfstring{$\omega_i^\pm$}{omega\_i\^+-}) Under Biaxial Strain}

Passing from the scalar magnitude $|\omega|$ to the six signed Cartesian components $\omega_i^\pm(x,t) = \max(\pm\omega_i(x,t), 0)$ ($i \in \{1,2,3\}$) immediately unlocks the sign cancellations mandated by $\nabla \cdot \omega = 0$. Specifically, for every coordinate index $i \in \{1,2,3\}$, Stokes' theorem on planar discs $D_R(c) := \{x \in \R^3 : x_i = c, \, |x - c e_i| < R\}$ implies $\lim_{R_k \to \infty} \int_{D_{R_k}(c)} \omega_i(x,t)\dd\mathcal{H}^2(x) = 0$ for a.e.~$c \in \R$ whenever $u(\cdot, t) \in L^2(\R^3)$ (and for all $c \in \R$ when $|u(x,t)| = o(|x|^{-1})$ as $|x|\to\infty$), while unconditionally on $\mathcal{A}(t)$ by Proposition~\ref{prop:solenoidal-char}(ii)--(iii) ($l(t) \le \rho_1 < \rho_2 < R_0$, $r \in (l(t), R_0)$),
\begin{equation}
\label{eq:zero-component-integrals}
\left|\int_{P_{e_i}(\rho_1, \rho_2)} \omega_i(x,t) \dd\mathcal{H}^2(x)\right| \le 4\pi C_0, \qquad \int_{\Sph} \Phi_{\mathrm{rad}}(e, -\log r, t) \dd\sigma(e) = 0.
\end{equation}
Consequently, every nontrivial component $\omega_i(\cdot, t)$ changes sign across a nodal zero set $\mathcal{N}_i(t) := \{x \in \R^3 : \omega_i(x,t) = 0\}$ separating the positive super-level set $S_{\lambda(t)}^{i,+}(t) = \{\omega_i^+ > \lambda(t)\}$ from the negative region $\{\omega_i^- > 0\}$ (throughout which $\omega_i^+ \equiv 0$).

In simulated Navier--Stokes turbulence \cite{Ash87}, high-symmetry stagnation flows such as the Taylor--Green vortex and Kida--Pelz octant-symmetric flows \cite{Kid85,Pel01,RBB+21}, and anti-parallel vortex tube collisions \cite{MK19a,LH14,Hou23}, the rate-of-strain tensor $S = \frac{1}{2}(\nabla u + \nabla u^\top)$ near $\mathcal{N}_i(t)$ predominantly exhibits \emph{biaxial stretching} ($\mu_1(x,t), \mu_2(x,t) > 0$ tangent to $\mathcal{N}_i(t)$) paired by $\operatorname{tr}(S) = \mu_1 + \mu_2 + \mu_3 = 0$ with a strong \emph{compressive eigenvalue} $\mu_3(x,t) = -(\mu_1 + \mu_2) < 0$ along the unit normal $e_{\mathrm{comp}}(x,t)$ to $\mathcal{N}_i(t)$ (Figure~\ref{fig:nodal-tornado}a). Along the normal coordinate $s = (x - x_{\mathcal{N}})\cdot e_{\mathrm{comp}}$, the advection-diffusion balance $\partial_t \omega_i - |\mu_3| s \partial_s \omega_i - \nu \partial_{ss}\omega_i \approx \mu_i \omega_i$ squeezes the intense positive lobe $\{\omega_i^+ > \lambda(t)\}$ against the opposing negative lobe $\{\omega_i^- > \lambda(t)\}$ across a nodal shear layer of thickness $\delta_{\mathrm{nodal}}(d(t), t) \asymp d(t)|\log d(t)|^{-\gamma}$ (or drives a thin counter-vorticity dipole tongue of $\{\omega_i^- > 0\}$ of width $\delta_{\mathrm{nodal}}(d(t), t)$ into the positive lobe).

\begin{proposition}[Logarithmic 1D Escape Across Biaxial Strain Nodal Interfaces and Dipole Tongues]
\label{prop:config1-nodal}
Fix any $\delta \in (0, 1)$, and suppose at scale $d(t) \in [l(t), R_0/2]$ and threshold $\lambda(t) \asymp d(t)^{-2}$ that the positive lobe $S_{\lambda(t)}^{i,+}(t) = \{\omega_i^+(\cdot, t) > \lambda(t)\}$ occupies volume fraction $> \delta$ on balls $B_R(x_0(t))$ for all $R \in (0, c_0 d(t)]$, while $x_0(t) \in S_{\lambda(t)}^{i,+}(t)$ lies within distance $\operatorname{dist}(x_0(t), \mathcal{N}_i(t)) \le w_{\mathrm{nodal}}(d(t), t) := c_1 d(t)|\log d(t)|^{-\gamma}$ ($\gamma > 0$) of $\mathcal{N}_i(t)$ across which $\omega_i \le 0$ along the inward ray from a closest point $y_0 \in \mathcal{N}_i(t)$ over a thickness of at least $\frac{1-\delta}{\delta} w_{\mathrm{nodal}}(d(t), t)$. Then for sufficiently small $d(t)$:
\begin{equation}
\label{eq:config1-scale}
\begin{aligned}
r_{1\mathrm{D}}^+\big(x_0(t), t; \omega_i^+\big) &\le \frac{1}{\delta} w_{\mathrm{nodal}}\big(d(t), t\big) \\
&\asymp \frac{R_{3\mathrm{D}}\big(x_0(t), t; \omega_i^+\big)}{\big|\log R_{3\mathrm{D}}\big(x_0(t), t; \omega_i^+\big)\big|^\gamma} \ll R_{3\mathrm{D}}\big(x_0(t), t; \omega_i^+\big),
\end{aligned}
\end{equation}
and when $\delta \in (1/2, 1)$ and $\operatorname{dist}(x_0(t), \mathcal{N}_i(t)) \le \frac{2\delta - 1}{2\delta}w_{\mathrm{nodal}}(d(t), t)$, the centered scale $r_{1\mathrm{D}}(x_0(t), t; \omega_i^+) \le \frac{1}{2\delta}w_{\mathrm{nodal}}(d(t), t)$ satisfies the identical bound with no restriction on the active lobe behind $x_0(t)$.
\end{proposition}

\begin{proof}
Since $\mathcal{N}_i(t)$ is closed and $x_0(t) \in S_{\lambda(t)}^{i,+}(t) \subset \mathcal{N}_i(t)^c$, there exists a closest point $y_0 \in \mathcal{N}_i(t)$ to $x_0(t)$, with $h := |x_0(t) - y_0| \in (0, w_{\mathrm{nodal}}(d(t), t)]$ and unit vector $e_{\mathrm{comp}} := (y_0 - x_0(t))/h \in \Sph$ (normal to $\mathcal{N}_i(t)$ whenever $\mathcal{N}_i(t)$ is smooth at $y_0$). Along the forward ray $x_0(t) + s e_{\mathrm{comp}} = y_0 + (s - h)e_{\mathrm{comp}}$, we have $\omega_i^+(x_0(t) + s e_{\mathrm{comp}}, t) = 0$ for all $s \in [h, h + \frac{1-\delta}{\delta}w_{\mathrm{nodal}}(d(t), t)] \supset [h, h/\delta]$. Consequently, at scale $r := h/\delta \le \delta^{-1} w_{\mathrm{nodal}}(d(t), t)$,
\[
\delta_1^+\big(e_{\mathrm{comp}}; x_0(t), r; S_{\lambda(t)}^{i,+}(t)\big) = \frac{\big|S_{\lambda(t)}^{i,+}(t) \cap I_r^+(x_0(t); e_{\mathrm{comp}})\big|_1}{r} \le \frac{h}{r} = \delta.
\]
Meanwhile, $\delta_3(x_0(t), R; S_{\lambda(t)}^{i,+}(t)) > \delta$ on $(0, c_0 d(t)]$ and Lemma~\ref{lem:lorentz-biot-savart}(i) yield $c_0 d(t) \le R_{3\mathrm{D}}(x_0(t), t;\allowbreak \omega_i^+) \lesssim \lambda(t)^{-1/2} \asymp d(t)$, establishing \eqref{eq:config1-scale} for sufficiently small $d(t)$. Finally, if $\delta \in (1/2, 1)$ and $h \le \frac{2\delta - 1}{2\delta}w_{\mathrm{nodal}}$, then $r_{\mathrm{cent}} := \frac{h}{2\delta - 1} \le \frac{1}{2\delta}w_{\mathrm{nodal}}$ satisfies $r_{\mathrm{cent}} - h = \frac{2(1-\delta)}{2\delta - 1}h \le \frac{1-\delta}{\delta}w_{\mathrm{nodal}}$, so $\omega_i^+ = 0$ on $[h, r_{\mathrm{cent}}]$ and $\delta_1(e_{\mathrm{comp}}; x_0(t), r_{\mathrm{cent}}) \le \frac{r_{\mathrm{cent}} + h}{2r_{\mathrm{cent}}} = \delta$.
\end{proof}

\subsection{Configuration 2: Directional Orthogonality Collars (\texorpdfstring{$\xi \cdot e_i = 0$}{xi . e\_i = 0}) Under Isotropic \texorpdfstring{$|\omega|$}{|omega|}}

Remarkably, even in the extreme scenario where the vorticity \emph{magnitude} $|\omega(x,t)| = C_0 |x|^{-2}$ on $\mathcal{A}(t)$ is completely isotropic (with $B_{l(t)}(0) \subset S_{\lambda(t)}(t)$ and $\lambda(t) > C_{\mathrm{ext}}$, so $S_{\lambda(t)}(t) = B_{(C_0/\lambda(t))^{1/2}}(0)$ is a solid ball with $r_{1\mathrm{D}}^+(|\omega|) \asymp R_{3\mathrm{D}}(|\omega|) \asymp \lambda(t)^{-1/2}$), the \emph{signed components} $\omega_i^\pm(x,t) = |\omega(x,t)|\big(\xi(x,t)\cdot e_i\big)^\pm$ still develop $r_{1\mathrm{D}}^+ \ll R_{3\mathrm{D}}$ through directional collars where $\mathcal{G}(x,t) \gg 1$ (Remark~\ref{rem:scale-invariant-smoothness}).

\begin{proposition}[Component Sparseness via Directional Orthogonality Collars Under Isotropic Magnitude]
\label{prop:config2-collar}
Suppose on $\mathcal{A}(t)$ that $|\omega(x,t)| = C_0 |x|^{-2}$ is completely isotropic, while for some coordinate axis $e_i \in \{e_1, e_2, e_3\}$ and a smooth simple closed curve $\Gamma_i(t) \subset \Sph$ (for instance, $\Gamma_i(t) = \{e \in \Sph : e \cdot e_i = 0\}$ in a toroidal ring or spherical Hill-type vortex) the vorticity direction turns orthogonal or near-orthogonal to $e_i$ along the conical surface $\Sigma_i(t) := \{x \in \mathcal{A}(t) : x/|x| \in \Gamma_i(t)\}$ within a logarithmically pinched Lorentzian collar ($\gamma > 0$):
\begin{equation}
\label{eq:config2-collar}
\big(\xi(x,t)\cdot e_i\big)^+ \le \left(1 + \frac{\big|\log|x|\big|^\gamma}{1 + \big|\log|x|\big|^{3\gamma}\operatorname{dist}_{\Sph}\!\big(x/|x|, \Gamma_i(t)\big)^2}\right)^{-2},
\end{equation}
while $\sigma\big(\{e \in \Sph : \xi(r e, t)\cdot e_i \ge 1/2\}\big) \ge 4\pi\kappa_0 > 4\pi\delta$ for $r \in (l(t), R_0)$. Fix any $\alpha \in (0, 1/4)$, set $\lambda(t) = \alpha C_0 d(t)^{-2}$ and $c_\alpha := \frac{1}{2}\alpha^{1/4}$. Then for sufficiently small $d(t)$:
\begin{equation}
\label{eq:config2-scales}
r_{1\mathrm{D}}^+\big(x_0(t), t; \omega_i^+\big) \lesssim \frac{d(t)}{\big|\log d(t)\big|^\gamma} \ll R_{3\mathrm{D}}\big(x_0(t), t; \omega_i^+\big) \asymp d(t) \asymp \lambda(t)^{-1/2},
\end{equation}
both at the core center $x_0 = 0$ when $B_{l(t)}(0) \subset S_{\lambda(t)}^{i,+}(t)$ and $l(t) \lesssim d(t)|\log d(t)|^{-\gamma}$ (where simultaneously $r_{1\mathrm{D}}^+(0, t; |\omega|) \asymp R_{3\mathrm{D}}(0, t; |\omega|) \asymp d(t)$), and at active collar-wall points $x_0(t) \in S_{\lambda(t)}^{i,+}(t)$ with $|x_0(t)| = d(t) \in [2l(t), R_0/2]$ within distance $\frac{\delta}{1-\delta}c_\alpha d(t)|\log d(t)|^{-\gamma}$ of the depleted sub-collar $\{\operatorname{dist}_{\Sph}(x/|x|, \Gamma_i(t)) < c_\alpha |\log|x||^{-\gamma}\}$ whenever $S_{\lambda(t)}^{i,+}(t)$ fills volume fraction $> \delta$ on balls $B_R(x_0(t))$ up to $R \asymp d(t)$ (e.g., for $\delta \in (0, 1/2)$ across sign-changing collars, or for every $\delta \in (0, 1)$ at wall offset $\frac{1+\delta}{1-\delta}w_\alpha$ across two-sided collars of half-width $w_\alpha \asymp d(t)|\log d(t)|^{-\gamma}$ as in Proposition~\ref{prop:fixed-sets}(B)).
\end{proposition}

\begin{proof}
For any purely toroidal spherical profile ($\boldsymbol{\Omega}_{\mathrm{tan}} = e \times \nabla_{\Sph}\Psi_{\mathrm{swirl}}$ in \eqref{eq:spherical-hodge}), the divergence theorem on $\Sph$ gives $\int_{\partial B_r(0)} \omega_i\dd\mathcal{H}^2 = \int_{\Sph} \operatorname{div}_{\Sph}\big(\Psi_{\mathrm{swirl}}(e_i \times e)\big)\dd\sigma(e) = 0$, ensuring $\{\xi(r\cdot, t)\cdot e_i = 0\} \ne \emptyset$ on $\Sph$. Under \eqref{eq:config2-collar}, along any $e_* \in \Gamma_i(t)$ ($\operatorname{dist}_{\Sph} = 0$) we have $\omega_i^+(r e_*, t) \le C_0 r^{-2}(1 + |\log r|^\gamma)^{-2}$ on $\mathcal{A}(t)$, so $r_{1\mathrm{D}}^+(0, t; \omega_i^+) \lesssim \max(l(t), d(t)|\log d(t)|^{-\gamma}) \lesssim d(t)|\log d(t)|^{-\gamma}$, whereas $B_{l(t)}(0) \subset S_{\lambda(t)}^{i,+}(t)$ and $\frac{1}{2}C_0 r^{-2} > \alpha C_0 d(t)^{-2}$ for $r \in (l(t), (2\alpha)^{-1/2}d(t))$ yield $\delta_3(0, R; S_{\lambda(t)}^{i,+}(t)) \ge \kappa_0 > \delta$ on $(0, (2\alpha)^{-1/2}d(t)]$ and hence $R_{3\mathrm{D}}(0, t; \omega_i^+) \asymp d(t)$. Moreover, on $B_{d(t)/4}(x_0(t))$ around $|x_0(t)| = d(t)$ with $L := |\log|x||$, whenever $\vartheta := \operatorname{dist}_{\Sph}(x/|x|, \Gamma_i(t)) < c_\alpha L^{-\gamma}$ and $d(t)$ is small enough that $\frac{1}{4}\alpha^{1/2}L^\gamma \ge 1$, we have $1 + L^{3\gamma}\vartheta^2 \le \frac{1}{2}\alpha^{1/2}L^\gamma$ and $\omega_i^+(x, t) \le \frac{16}{9} C_0 d(t)^{-2}(1 + 2\alpha^{-1/2})^{-2} < \frac{4}{9}\alpha C_0 d(t)^{-2} < \lambda(t)$, whereas $\xi(x,t)\cdot e_i \ge 1/2$ implies $\omega_i^+(x,t) \ge \frac{8}{25}C_0 d(t)^{-2} > \lambda(t)$ since $\alpha < 1/4$. Thus the sub-collar of full normal thickness $2 c_\alpha d(t)|\log d(t)|^{-\gamma}(1 - o(1))$ lies in $\big(S_{\lambda(t)}^{i,+}(t)\big)^c$, and firing orthogonally across $\Sigma_i(t)$ as in Proposition~\ref{prop:fixed-sets}(B) yields \eqref{eq:config2-scales}.
\end{proof}

\subsection{Configuration 3: Axisymmetric Swirling Vortices with a Logarithmically Depleted Tornado Eye}

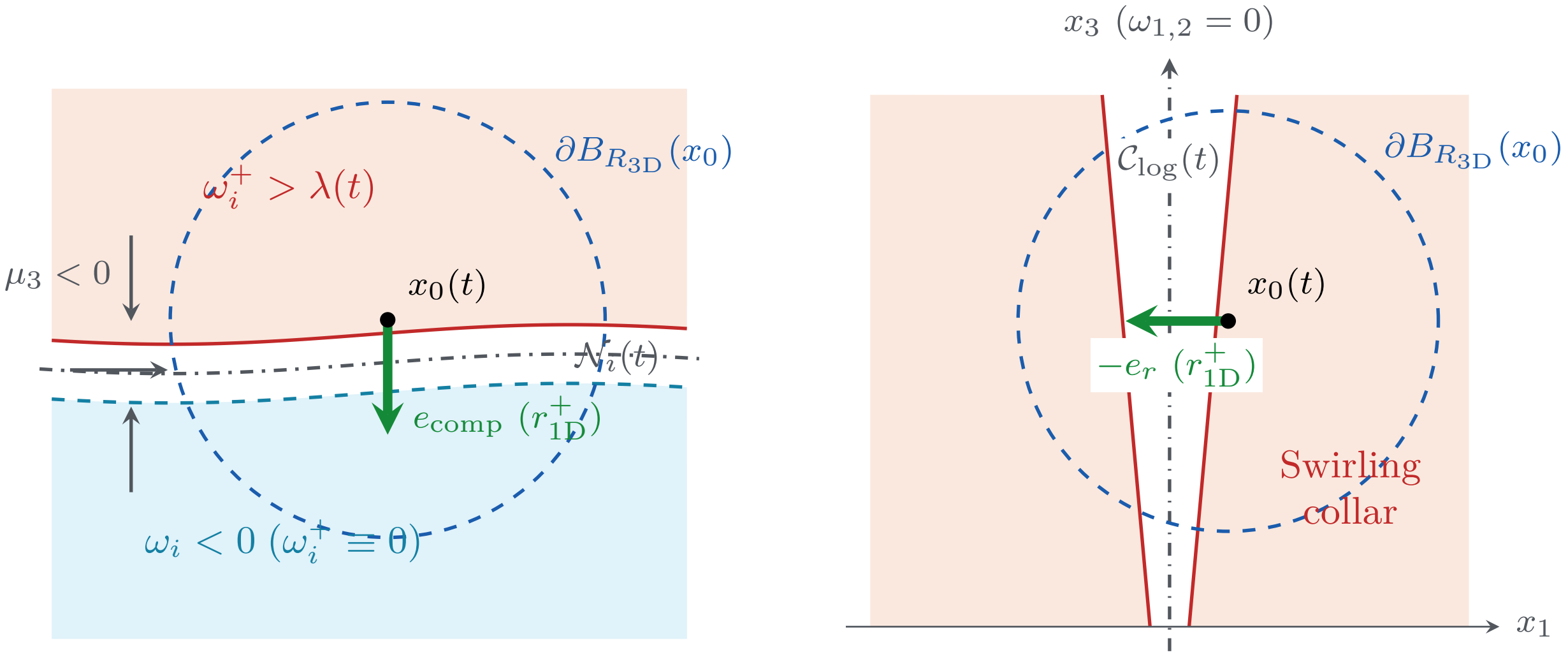
\begin{figure}[htbp]
\centering
\noindent\resizebox{\textwidth}{!}{%
\begin{tikzpicture}[>=stealth]
  \begin{scope}[shift={(0, 0)}]
    \fill[softamber] (-2.6, 0.24)
      -- plot[domain=-2.6:2.6, samples=80, variable=\x] (\x, {0.24 + 0.08*sin(55*\x)})
      -- (2.6, 2.25) -- (-2.6, 2.25) -- cycle;
    \draw[thick, lobecrimson]
      plot[domain=-2.6:2.6, samples=80, variable=\x] (\x, {0.24 + 0.08*sin(55*\x)});
    \fill[softcyan] (-2.6, -0.24)
      -- plot[domain=-2.6:2.6, samples=80, variable=\x] (\x, {-0.24 + 0.08*sin(55*\x)})
      -- (2.6, -2.25) -- (-2.6, -2.25) -- cycle;
    \draw[thick, dashed, lobecyan]
      plot[domain=-2.6:2.6, samples=80, variable=\x] (\x, {-0.24 + 0.08*sin(55*\x)});
    \draw[thick, dashdotted, darkgray]
      plot[domain=-2.7:2.7, samples=80, variable=\x] (\x, {0.08*sin(55*\x)});
    \draw[->, thick, darkgray] (-1.95, 1.05) -- (-1.95, 0.35);
    \draw[->, thick, darkgray] (-1.95, -1.05) -- (-1.95, -0.35);
    \node[font=\scriptsize, darkgray, anchor=east] at (-1.98, 0.72) {$\mu_3 < 0$};
    \draw[->, thick, darkgray] (-2.45, -0.05) -- (-1.65, -0.05);
    \draw[dashed, thick, coreblue] (0.15, 0.36) circle (1.78);
    \draw[line width=2.2pt, escapegreen, ->] (0.15, 0.36) -- (0.15, -0.58);
    \fill[black] (0.15, 0.36) circle (1.8pt);
    \node[font=\scriptsize, anchor=south west] at (0.18, 0.36) {$x_0(t)$};
    \node[font=\footnotesize, lobecrimson] at (-0.65, 1.45) {$\omega_i^+ > \lambda(t)$};
    \node[font=\footnotesize, lobecyan] at (-0.70, -1.45) {$\omega_i < 0 \; (\omega_i^+ \equiv 0)$};
    \node[font=\scriptsize, darkgray, anchor=west] at (1.55, 0.05) {$\mathcal{N}_i(t)$};
    \node[font=\scriptsize, escapegreen, anchor=west] at (0.22, -0.44) {$e_{\mathrm{comp}}$ ($r_{1\mathrm{D}}^+$)};
    \node[font=\scriptsize, coreblue, anchor=west] at (1.38, 1.72) {$\partial B_{R_{3\mathrm{D}}}(x_0)$};
    \node[font=\footnotesize, anchor=north, align=center] at (0, -2.55) {\textbf{(a)} Biaxial strain nodal layer\\(Prop.~\ref{prop:config1-nodal})};
  \end{scope}

  \begin{scope}[shift={(6.55, 0)}]
    \fill[softamber] (0.16, -2.15)
      -- plot[domain=-2.15:2.20, samples=50, variable=\y] ({0.16 + 0.09*(\y + 2.15)}, \y)
      -- (2.45, 2.20) -- (2.45, -2.15) -- cycle;
    \draw[thick, lobecrimson]
      plot[domain=-2.15:2.20, samples=50, variable=\y] ({0.16 + 0.09*(\y + 2.15)}, \y);
    \fill[softamber] (-0.16, -2.15)
      -- plot[domain=-2.15:2.20, samples=50, variable=\y] ({-0.16 - 0.09*(\y + 2.15)}, \y)
      -- (-2.45, 2.20) -- (-2.45, -2.15) -- cycle;
    \draw[thick, lobecrimson]
      plot[domain=-2.15:2.20, samples=50, variable=\y] ({-0.16 - 0.09*(\y + 2.15)}, \y);
    \draw[dashdotted, thick, darkgray, ->] (0, -2.35) -- (0, 2.50) node[above, font=\scriptsize] {$x_3$ ($\omega_{1,2} = 0$)};
    \draw[->, darkgray] (-2.65, -2.15) -- (2.70, -2.15) node[right, font=\scriptsize] {$x_1$};
    \draw[dashed, thick, coreblue] (0.48, 0.35) circle (1.72);
    \draw[line width=2.2pt, escapegreen, ->] (0.48, 0.35) -- (-0.36, 0.35);
    \fill[black] (0.48, 0.35) circle (1.8pt);
    \node[font=\scriptsize, anchor=south west] at (0.50, 0.37) {$x_0(t)$};
    \node[font=\scriptsize, darkgray, fill=white, inner sep=1.2pt] at (0.0, 1.65) {$\mathcal{C}_{\log}(t)$};
    \node[font=\footnotesize, lobecrimson] at (1.48, -0.85) {Swirling};
    \node[font=\footnotesize, lobecrimson] at (1.48, -1.20) {collar};
    \node[font=\scriptsize, escapegreen, fill=white, inner sep=1.2pt, anchor=north] at (0.06, 0.22) {$-e_r$ ($r_{1\mathrm{D}}^+$)};
    \node[font=\scriptsize, coreblue, anchor=west] at (1.62, 1.75) {$\partial B_{R_{3\mathrm{D}}}(x_0)$};
    \node[font=\footnotesize, anchor=north, align=center] at (0, -2.55) {\textbf{(b)} Swirling collar \& tornado eye\\(Prop.~\ref{prop:config3-tornado})};
  \end{scope}
\end{tikzpicture}%
}
\caption{One-sided directional escape in Configurations 1 and 3. \textbf{(a)} Compressive strain ($\mu_3 < 0$) thins the nodal shear layer around $\mathcal{N}_i(t) = \{\omega_i = 0\}$, allowing a short forward ray along $e_{\mathrm{comp}}$ to cross into the opposing lobe where $\omega_i^+ \equiv 0$. \textbf{(b)} Smoothness on the symmetry axis ($\omega_1 = \omega_2 = 0$ at $r_{\mathrm{cyl}} = 0$) and centrifugal expulsion create a hollow axial chimney $\mathcal{C}_{\log}(t)$ traversed by $-e_r$ at scale $r_{1\mathrm{D}}^+ \asymp d(t)|\log d(t)|^{-\gamma} \ll R_{3\mathrm{D}}$.}
\label{fig:nodal-tornado}
\end{figure}

In cylindrical coordinates $(r_{\mathrm{cyl}}, \theta, x_3)$ with $r_{\mathrm{cyl}} = |x'| = \sqrt{x_1^2 + x_2^2}$ and orthonormal frame $e_r = (\cos\theta, \sin\theta, 0)$, $e_\theta = (-\sin\theta, \cos\theta, 0)$, $e_3 = (0, 0, 1)$, an axisymmetric velocity field $u = u^r(r_{\mathrm{cyl}}, x_3, t)e_r + u^\theta(r_{\mathrm{cyl}}, x_3, t)e_\theta + u^z(r_{\mathrm{cyl}}, x_3, t)e_3$ has vorticity $\omega = \omega^r e_r + \omega^\theta e_\theta + \omega^z e_3$ given by \cite{CSTY09,LH14}:
\begin{equation}
\label{eq:axisym-vorticity}
\omega^r = -\partial_{x_3} u^\theta, \qquad \omega^\theta = \partial_{x_3} u^r - \partial_{r_{\mathrm{cyl}}} u^z, \qquad \omega^z = \frac{1}{r_{\mathrm{cyl}}}\partial_{r_{\mathrm{cyl}}}\big(r_{\mathrm{cyl}} u^\theta\big),
\end{equation}
and the Cartesian vorticity components are related to $(\omega^r, \omega^\theta, \omega^z)$ by
\begin{equation}
\label{eq:cartesian-from-cyl}
\omega_1 = -\omega^\theta \sin\theta + \omega^r \cos\theta, \quad \omega_2 = \omega^\theta \cos\theta + \omega^r \sin\theta, \quad \omega_3 = \omega^z.
\end{equation}
When the swirl vanishes ($u^\theta \equiv 0$), Ladyzhenskaya \cite{Lad68} and Ukhovskii and Yudovich \cite{UY68} proved global regularity. With non-zero swirl ($\Gamma_0 \in L^\infty$), the total circulation $\Gamma(r_{\mathrm{cyl}}, x_3, t) := r_{\mathrm{cyl}} u^\theta(r_{\mathrm{cyl}}, x_3, t)$ satisfies the drift-diffusion maximum principle $\|\Gamma(\cdot, t)\|_{L^\infty} \le \|\Gamma_0\|_{L^\infty}$, and the theorems of Chen, Strain, Tsai, and Yau \cite{CSYT08,CSTY09} and Koch, Nadirashvili, Seregin, and \v{S}ver\'ak \cite{KNSS09} rule out Type I singularities (cf.~Remark~\ref{rem:axisym-unconditional}), motivating logarithmic core depletion near $r_{\mathrm{cyl}} = 0$ in axisymmetric and nearly axisymmetric swirling vortices (Figure~\ref{fig:nodal-tornado}b).

\begin{proposition}[Tornado-Eye Depletion in Axisymmetric and Nearly Axisymmetric Swirling Flows]
\label{prop:config3-tornado}
Let $u(\cdot, t)$ be a smooth velocity field on $\R^3$.
\begin{enumerate}
\item[(i)] \emph{(Exact Vanishing of Horizontal Components on the Symmetry Axis.)} If $u(\cdot, t)$ is axisymmetric, smoothness at $r_{\mathrm{cyl}} = 0$ forces $u^r(0, x_3, t) = u^\theta(0, x_3, t) = 0$ and $\omega^r(0, x_3, t) = \omega^\theta(0, x_3, t) = 0$. Consequently, by \eqref{eq:cartesian-from-cyl}, both horizontal Cartesian components vanish identically on the $x_3$-axis:
\begin{equation}
\label{eq:axis-vanishing}
\omega_1(0, 0, x_3, t) = \omega_2(0, 0, x_3, t) = 0 \qquad \forall x_3 \in \R.
\end{equation}
\item[(ii)] \emph{(Logarithmic Scale Separation at the Tornado Eye Wall.)} Suppose $\omega(\cdot, t)$ satisfies the critical annular bound \eqref{eq:critical-envelope} on $\mathcal{A}(t)$ (axisymmetric or non-axisymmetrically perturbed), and at threshold $\lambda(t) \asymp d(t)^{-2}$ let $S_{\lambda(t)}^\sharp(t)$ denote either $S_{\lambda(t)}(t)$ or $S_{\lambda(t)}^{3,\pm}(t)$ for any $\delta \in (0, 1)$, or $S_{\lambda(t)}^{1,\pm}(t), S_{\lambda(t)}^{2,\pm}(t)$ for $\delta \in (0, 1/2)$. Suppose $S_{\lambda(t)}^\sharp(t)$ is depleted inside the logarithmically thin axial chimney (tornado eye)
\begin{equation}
\label{eq:tornado-eye}
\mathcal{C}_{\log}(t) := \left\{ (x', x_3) \in \mathcal{A}(t) : |x'| < \frac{|x_3|}{\big|\log|x_3|\big|^\gamma} \right\} \subset \big(S_{\lambda(t)}^\sharp(t)\big)^c \qquad (\gamma > 0),
\end{equation}
and fills the surrounding swirling collar $\{|x_3|\,|\log|x_3||^{-\gamma} \le |x'| \le |x_3|\}$ (all $\theta \in [0, 2\pi)$ for $|\omega|, \omega_3^\pm$, or an azimuthal half-collar of span $\pi$ for $\omega_{1,2}^\pm$). Then for sufficiently small $d(t)$, at any active collar-wall point $x_0(t) \in S_{\lambda(t)}^\sharp(t)$ at height $|x_3| = d(t) \in [2l(t), R_0/2]$ with radial wall offset $r_{\mathrm{cyl}}(x_0(t)) - d(t)|\log d(t)|^{-\gamma} = \varepsilon d(t)|\log d(t)|^{-\gamma}$ satisfying $0 < \varepsilon < \frac{2\delta}{1-\delta}$ (and $\varepsilon \ge \frac{3\delta}{2(1-\delta)}$ when $\delta \in (1/2, 1)$), firing $e = -e_r$ radially across the eye yields
\begin{equation}
\label{eq:tornado-scales}
r_{1\mathrm{D}}^+\big(x_0(t), t; S_{\lambda(t)}^\sharp(t)\big) \lesssim \frac{d(t)}{\big|\log d(t)\big|^\gamma} \ll R_{3\mathrm{D}}\big(x_0(t), t; S_{\lambda(t)}^\sharp(t)\big) \asymp d(t),
\end{equation}
with $r_{1\mathrm{D}}^+ \asymp d(t)|\log d(t)|^{-\gamma}$ whenever $\varepsilon \asymp 1$.
\end{enumerate}
\end{proposition}

\begin{proof}
(i) For any smooth axisymmetric vector field $v = v^r e_r + v^\theta e_\theta + v^z e_3$, continuity at $r_{\mathrm{cyl}} = 0$ requires $v^r(0, x_3)\cos\theta - v^\theta(0, x_3)\sin\theta$ to be independent of $\theta \in [0, 2\pi)$, forcing $v^r(0, x_3) = v^\theta(0, x_3) = 0$. Applying this to $u(\cdot, t)$ and $\omega(\cdot, t) = \nabla \times u(\cdot, t)$ yields \eqref{eq:axis-vanishing}.

(ii) Set $w_d := d(t)|\log d(t)|^{-\gamma}$ and $x_0(t) = ((1 + \varepsilon)w_d\cos\theta_0, \allowbreak (1 + \varepsilon)w_d\sin\theta_0, \allowbreak \pm d(t))$ (centered on the active azimuthal half-collar in the case of $\omega_{1,2}^\pm$). Along $x_0(t) - s e_r(\theta_0)$, the ray enters $\mathcal{C}_{\log}(t)$ at $s = \varepsilon w_d$ and remains inside $\mathcal{C}_{\log}(t)$ up to $s = (2 + \varepsilon)w_d > \varepsilon w_d / \delta$, giving $\delta_1^+(-e_r; x_0(t), r) \le \delta$ at $r = (\varepsilon/\delta)w_d \lesssim w_d$ (with $r_{1\mathrm{D}}^+ \ge (\varepsilon/\delta)w_d(1 - o(1))$ by Lemma~\ref{lem:attainment}(i)). For the 3D scale on $R \in (0, d(t)/2]$, every $x \in B_R(x_0(t))$ satisfies $|x'| - |x_3| \le (1+\varepsilon)w_d - (1 - \frac{1}{\sqrt{2}})d(t) < 0$ for small $d(t)$. For $|\omega|$ or $\omega_3^\pm$, $\mathcal{C}_{\log}(t) \cap B_R(x_0(t))$ lies inside both the half-space $\{x \cdot e_r(\theta_0) < w_d(1 + o(1))\}$ (giving $1 - \delta_3 < \frac{1}{2} - \frac{3\varepsilon w_d}{4R} + \frac{\varepsilon^3 w_d^3}{4R^3} + o(1) < 1 - \delta$ for all $\delta \in (0, 1/2]$, and $< \frac{5}{32} + o(1) < 1 - \delta$ when $\delta \in (1/2, 2/3)$ and $\varepsilon w_d/R \ge 1/2$) and a cylinder of radius $w_d(1+o(1))$ (giving $1 - \delta_3 \le \frac{3 w_d^2}{2 R^2}(1+o(1))$, which is $< \frac{2(1-\delta)^2}{3\delta^2}(1+o(1)) \le \frac{1}{2}(1-\delta)(1+o(1))$ for $\delta \in [2/3, 1)$ and $R > \varepsilon w_d$, and $< \frac{1}{3}(1-\delta)(1+o(1))$ for $\delta \in (1/2, 2/3)$ and $\varepsilon w_d/R < 1/2$). For $\omega_{1,2}^\pm$ ($\delta \in (0, 1/2)$), choosing $\theta_0$ along the active half-collar bisector places the nodal plane at distance $(1+\varepsilon)w_d$ from $x_0(t)$, giving $\delta_3(x_0(t), R) \ge \frac{1}{2} + c_\varepsilon > \delta$ on $R \lesssim w_d$ and $\delta_3(x_0(t), R) = \frac{1}{2} + \frac{3(1+\varepsilon)w_d}{4R} - \mathcal{O}((w_d/R)^2) > \frac{1}{2} > \delta$ up to $R = c_0 d(t)$, locking $R_{3\mathrm{D}} \asymp d(t)$ via Lemma~\ref{lem:lorentz-biot-savart}(i).
\end{proof}

\subsection{Configuration 4: Curved Inter-Braid Channels and the Three-Tier Chord--Sagitta Hierarchy}

In 3D vortex reconnection and filament braiding (such as Moffatt--Kimura tilted vortex configurations \cite{MK19a,MK19b,Gru25}), the active core at scale $d(t) = \max(|x_0(t)|, l(t)) \asymp \lambda(t)^{-1/2}$ is partitioned by curved vortex tubes or rolled sheets separated by curved depleted channels (or curved nodal sheets of $\omega_i^\pm$) of normal thickness
\begin{equation}
\label{eq:channel-width}
w\big(d(t), t\big) \asymp \frac{d(t)}{\big|\log d(t)\big|^{2\gamma}},
\end{equation}
whose centerlines $\Gamma(t)$ have scale-invariant longitudinal curvature $\kappa(d(t), t) \asymp d(t)^{-1}$ as in \eqref{eq:direction-gradient} and third-order arc-length derivative bounds $\lesssim d(t)^{-2}$, while transverse gradients across the channel scale as $w(d(t), t)^{-1}$ (Figure~\ref{fig:sagitta-hou}a).

\begin{proposition}[Three-Tier Chord--Sagitta Scale Hierarchy for Curved Channels]
\label{prop:chord-sagitta}
Fix $\delta \in (0, 1)$, and suppose at scale $d(t) \in [l(t), R_0/2]$ and threshold $\lambda(t) \asymp d(t)^{-2}$ that $S_{\lambda(t)}^{i,\pm}(t)$ is penetrated by a smooth curved depleted channel $\mathcal{W}(t) = \{x \in \R^3 : \allowbreak \operatorname{dist}(x, \Gamma(t)) < w(d(t), t)\} \subset \big(S_{\lambda(t)}^{i,\pm}(t)\big)^c$ of normal radius $w(d(t), t) \ll d(t)$ around a regular $C^3$ curve $\Gamma(t)$ extending arc-length $\ge c_\Gamma d(t)$ on both sides of a closest point $y_0 \in \Gamma(t)$ to $x_0(t)$, with curvature $|\gamma''(s)| = \kappa(s) \le C_1 d(t)^{-1}$ and third-order arc-length bound $|\gamma'''(s)| \le C_2 d(t)^{-2}$ ($= \sqrt{(\kappa')^2 + \kappa^2(\kappa^2 + \tau_{\mathrm{tor}}^2)}$ wherever $\kappa > 0$), while $S_{\lambda(t)}^{i,\pm}(t)$ occupies volume fraction $> \delta$ on balls $B_R(x_0(t))$ for all $R \in (0, c_0 d(t)]$. Then for sufficiently small $d(t)$ and any active point $x_0(t) \in S_{\lambda(t)}^{i,\pm}(t)$ within distance $\frac{\delta}{2} w(d(t), t)$ of $\mathcal{W}(t)$ (on the concave, convex, or binormal wall), firing a one-sided ray along an inward-tilted tangent $e_* = (\cos\theta)T(y_0) - (\sin\theta)n_{\mathrm{wall}}$ ($\theta \asymp \sqrt{w(d(t), t)/d(t)} \ll 1$) achieves 1D $\delta$-sparseness at the intermediate chord--sagitta scale $r_{\mathrm{chord}} \asymp \sqrt{w(d(t), t)/(C_1 d(t)^{-1})}$, yielding the three-tier hierarchy:
\begin{equation}
\label{eq:chord-sagitta-hierarchy}
\begin{aligned}
\underbrace{w\big(d(t), t\big) \asymp \frac{d(t)}{\big|\log d(t)\big|^{2\gamma}}}_{\text{Transverse normal width}}
&\;\ll\; \underbrace{r_{\mathrm{chord}}\big(x_0(t), t\big) \asymp \sqrt{\frac{w(d(t), t)}{C_1 d(t)^{-1}}} \asymp \frac{d(t)}{\big|\log d(t)\big|^\gamma}}_{\text{Tilted-tangent chord scale ($\ge r_{1\mathrm{D}}^+(x_0(t), t)$)}} \\
&\;\ll\; \underbrace{R_{3\mathrm{D}}\big(x_0(t), t\big) \asymp d(t)}_{\text{3D volumetric ball scale}}.
\end{aligned}
\end{equation}
Moreover, if $x_0(t)$ lies on the concave-normal wall within distance $\varepsilon \in (0, \frac{1}{2}\delta^2 w(d(t), t)]$ of $\mathcal{W}(t)$ and $\kappa(y_0) \ge c_1 d(t)^{-1} > 0$, firing the centered pure tangent $e = T(y_0)$ gives $r_{1\mathrm{D}}(x_0(t), t) \lesssim \sqrt{d(t)w(d(t), t)}$, with exact two-sided scaling $r_{1\mathrm{D}}(x_0(t), t) \asymp \sqrt{d(t)w(d(t), t)}$ whenever $\delta \in (0, 1/2)$, $\varepsilon \asymp w(d(t), t)$, and $B_{c_0 d(t)}(x_0(t))\setminus\mathcal{W}(t) \subset S_{\lambda(t)}^{i,\pm}(t)$ (likewise, on the convex wall at offsets $\varepsilon \in \big(\frac{2\delta}{1-\delta}w, \frac{5\delta}{2(1-\delta)}w\big]$ where transverse normal rays fail $\delta$-sparseness, a grazing tilted tangent yields $r_{1\mathrm{D}}^+(x_0(t), t) \asymp \sqrt{d(t)w(d(t), t)}$ for every $\delta \in (0, 1)$).
\end{proposition}

\begin{proof}
Let $\gamma : (-c_\Gamma d(t), c_\Gamma d(t)) \to \Gamma(t)$ be the arc-length parametrization centered at $y_0 = \gamma(0) \in \Gamma(t)$ with unit tangent $T(0) = \gamma'(0)$. Since $S_{\lambda(t)}^{i,\pm}(t)$ is open and disjoint from $\mathcal{W}(t)$, $x_0(t) = y_0 + (w + \varepsilon)n_{\mathrm{wall}}$ with $w := w(d(t), t)$, $n_{\mathrm{wall}} \in T(0)^\perp \cap \Sph$, and $0 < \varepsilon = \operatorname{dist}(x_0(t), \mathcal{W}(t)) \le \frac{\delta}{2}w$. Choose $\theta \in (0, \pi/4)$ via $\sin\theta := \frac{2}{\delta}\sqrt{C_1 w / d(t)} \ll 1$, set $e_* := (\cos\theta)T(0) - (\sin\theta)n_{\mathrm{wall}}$, and define $r := \frac{3w}{2\sin\theta} = \frac{3\delta}{4}\sqrt{d(t)w / C_1} \ll c_\Gamma d(t)$. For $\tau \in [0, r]$, write $u := (\tau\sin\theta)/w \in [0, \frac{3}{2}]$. By Taylor's theorem on $\gamma(\tau\cos\theta) = y_0 + (\tau\cos\theta)T(0) + \frac{1}{2}\gamma''(0)(\tau\cos\theta)^2 + R_3(\tau\cos\theta)$,
\[
\big|x_0(t) + \tau e_* - \gamma(\tau\cos\theta)\big| \le |w + \varepsilon - \tau\sin\theta| + \frac{C_1}{2 d(t)} \tau^2 + \frac{C_2}{6 d(t)^2} \tau^3 \le w\Big(f(u) + C_3\sqrt{w/d(t)}\Big),
\]
where $f(u) := |1 + \frac{\varepsilon}{w} - u| + \frac{\delta^2}{8}u^2$ is convex on $[0, \frac{3}{2}]$. Since $0 < \frac{\varepsilon}{w} \le \frac{\delta}{2}$, evaluating $f$ at $u_1 := \frac{3}{2}\delta$ and $u_2 := \frac{3}{2}$ gives $f(\frac{3}{2}\delta) \le \max\big(1 - \frac{23}{32}\delta, \frac{25}{32}\big) < 1$ and $f(\frac{3}{2}) = \frac{1}{2} - \frac{\varepsilon}{w} + \frac{9}{32}\delta^2 < \frac{25}{32} < 1$. By convexity of $f$, $\max_{u \in [\frac{3}{2}\delta, \frac{3}{2}]} f(u) \le 1 - c_\delta$ with $c_\delta := \min(\frac{23}{32}\delta, \frac{7}{32}) > 0$. Thus for $w/d(t)$ sufficiently small, $x_0(t) + \tau e_* \in \mathcal{W}(t) \subset \big(S_{\lambda(t)}^{i,\pm}(t)\big)^c$ for all $\tau \in [\delta r, r]$, giving $\delta_1^+(e_*; x_0(t), r) \le \delta$ and $r_{1\mathrm{D}}^+(x_0(t), t) \le r \asymp \sqrt{d(t)w}$ (note that for $0 < \varepsilon < \frac{2\delta}{1-\delta}w$, firing $-n_{\mathrm{wall}}$ straight across $B_w(y_0) \subset \mathcal{W}(t)$ also gives $r_{1\mathrm{D}}^+(x_0(t), t) \le \varepsilon/\delta \lesssim w$, whereas on the convex wall $x_0(t) = y_0 - (w+\varepsilon)N(0)$ with $\varepsilon \in (\frac{2\delta}{1-\delta}w, \frac{5\delta}{2(1-\delta)}w]$ and $\kappa(0) \ge c_1 d(t)^{-1}$, local straight-cylinder secants force $\delta_1^+(e; x_0(t), \rho) > \delta$ for $\rho \ll \sqrt{d(t)w}$ while $e_* = (\cos\theta)T(0) + (\sin\theta)N(0)$ with $\frac{\sin^2\theta}{2\kappa(0)\cos^2\theta} = \varepsilon + (2 - \frac{\delta}{2})w$ yields $r_{1\mathrm{D}}^+(x_0(t), t) \asymp \sqrt{d(t)w}$). On the concave wall $x_0(t) = y_0 + (w + \varepsilon)N(0)$ with $0 < \varepsilon \le \frac{1}{2}\delta^2 w$ and $\kappa(0) \ge c_1 d(t)^{-1}$, the centered chord $x_0(t) + s T(0)$ has distance to $\Gamma(t)$ at most $|w + \varepsilon - \frac{1}{2}\kappa(0)s^2| + \mathcal{O}(w\sqrt{w/d(t)}) \le w\max(1 - \delta^2, \frac{1}{2}) + o(w) < w$ for all $|s| \in [\delta r_{\mathrm{cent}}, r_{\mathrm{cent}}]$ with $r_{\mathrm{cent}} := \sqrt{3w/\kappa(0)}$, giving $r_{1\mathrm{D}}(x_0(t), t) \le r_{\mathrm{cent}}$; conversely, for $0 < \rho \le \sqrt{\varepsilon/(3C_1 d(t)^{-1})}$, $\mathcal{W}(t) \cap B_\rho(x_0(t))$ lies strictly inside $\{(x - x_0(t))\cdot N(0) < 0\}$, forcing $\delta_1(e; x_0(t), \rho) \ge 1/2 > \delta$ for all $e \in \Sph$ when $\delta < 1/2$ and $B_{c_0 d(t)}(x_0(t))\setminus\mathcal{W}(t) \subset S_{\lambda(t)}^{i,\pm}(t)$. Finally, $|B_R(x_0(t)) \cap \mathcal{W}(t)|_3 = \mathcal{O}(R w^2) \ll R^3$ for $w \ll R \le c_0 d(t)$ and Lemma~\ref{lem:lorentz-biot-savart}(i) lock $R_{3\mathrm{D}}(x_0(t), t) \asymp d(t)$, proving \eqref{eq:chord-sagitta-hierarchy}.
\end{proof}

\begin{remark}[Curved Sheet Channels and Asymptotic Directions of the Second Fundamental Form]
\label{rem:asymptotic-directions}
If the depleted region $\mathcal{W}_{\mathrm{sheet}}(t) = \{x : \operatorname{dist}(x, \Sigma(t)) < w(d(t), t)\}$ is a curved \emph{two-dimensional sheet} around a smooth surface $\Sigma(t) \subset \R^3$ with second fundamental form $\mathrm{II}_{y_0} : T_{y_0}\Sigma(t) \times T_{y_0}\Sigma(t) \to \R$ satisfying $|\mathrm{II}_{y_0}| \lesssim d(t)^{-1}$ and third-order surface derivative bound $\lesssim d(t)^{-2}$, then for any unit tangent vector $e \in T_{y_0}\Sigma(t) \cap \Sph$, the normal deviation of $y_0 + se$ from $\Sigma(t)$ is $\frac{1}{2}|\mathrm{II}_{y_0}(e,e)|s^2 + \mathcal{O}(d(t)^{-2}|s|^3)$. When $\Sigma(t)$ has non-positive Gaussian curvature at $y_0$ ($\det \mathrm{II}_{y_0} \le 0$), firing the ray along an \emph{asymptotic tangent direction} $e_{\mathrm{asymp}} \in T_{y_0}\Sigma(t) \cap \Sph$ where $\mathrm{II}_{y_0}(e_{\mathrm{asymp}}, e_{\mathrm{asymp}}) = 0$ cancels the quadratic sagitta entirely and extends the straight escape chord to at least the cubic inflection scale $s_{\max} \gtrsim \big(d(t)^2 w(d(t), t)\big)^{1/3}$ (with $\asymp$ when the cubic normal variation is $\asymp d(t)^{-2}$).
\end{remark}

\subsection{Configuration 5: Lundgren-Type Stretched Spiral Vortex Sheets}

In Lundgren's strained spiral vortex model of 3D turbulence \cite{Lun82}, differential rotation around a core axis winds a non-axisymmetric vorticity layer into a tight spiral sheet. Logarithmic winding creates an arbitrarily large separation between $r_{1\mathrm{D}}^+$ and $R_{3\mathrm{D}}$ by combining 1D normal escape across an adjacent negative spiral turn with 3D oscillatory equidistribution across multiple turns.

\begin{proposition}[Scale Separation in Logarithmically Wound Lundgren Spiral Sheets]
\label{prop:config5-lundgren}
Consider a spiral vortex sheet in cylindrical coordinates $(r_{\mathrm{cyl}}, \theta, x_3)$ where, on the equatorial belt $\{|x_3| \le r_{\mathrm{cyl}}\} \cap \mathcal{A}(t)$, a signed component $\omega_i(x,t)$ has the modulated spiral form
\begin{equation}
\label{eq:lundgren-spiral}
\begin{aligned}
\omega_i(x,t) &= \frac{\Phi_0(x/|x|, t)}{|x|^2}\,\sin\Big(\theta - \Omega_{\mathrm{wind}}\big(\log(1/r_{\mathrm{cyl}}), t\big)\Big), \\
\Omega_{\mathrm{wind}}(\tau, t) &= \omega_0\,\tau^{\gamma+1},
\end{aligned}
\end{equation}
with $\omega_0 > 0$, $\gamma > 0$, $0 < c_0 \le \Phi_0 \le C_0$, and $\|\nabla_{\Sph}\Phi_0(\cdot, t)\|_{L^\infty(\Sph)} \le C_1$. For any threshold parameter $\alpha \in (0, 1/32)$, set $\lambda(t) = \alpha c_0 d(t)^{-2}$, $p_\alpha := \frac{1}{2} - \frac{1}{\pi}\arcsin(2\alpha) > 0.48$, and $q_\alpha := p_\alpha\Big(1 - \frac{(1 - p_\alpha)^{3/2}}{2\sqrt{3 - 6p_\alpha + \frac{5}{4}p_\alpha^2}}\Big) > 0.339$, and fix any sparseness parameter $\delta \in \big[\frac{1}{3}, \, q_\alpha\big)$. Then for sufficiently small $d(t)$:
\begin{enumerate}
\item[(i)] \emph{(1D Escape Across an Adjacent Spiral Turn.)} At any active point $x_0(t)$ in a positive spiral turn of $S_{\lambda(t)}^{i,+}(t)$ inside the inner equatorial sub-belt $\{|x_3| \le \frac{1}{2}r_{\mathrm{cyl}}\}$ at cylindrical radius $r_{\mathrm{cyl}}(x_0(t)) = d(t) \in [2l(t), R_0/2]$, the radial inter-turn pitch of the spiral is
\begin{equation}
\label{eq:spiral-pitch}
\Delta\rho\big(d(t), t\big) := \frac{2\pi}{\big|\partial_{r_{\mathrm{cyl}}}\big(\Omega_{\mathrm{wind}}(\log(1/r_{\mathrm{cyl}}), t)\big)\big|} = \frac{2\pi\,d(t)}{(\gamma+1)\omega_0 \big|\log d(t)\big|^\gamma},
\end{equation}
and firing a one-sided radial ray along $+e_r$ or $-e_r$ across the nearer nodal surface into the adjacent negative spiral turn (where $\sin(\theta - \Omega_{\mathrm{wind}}) \le 0$, so $\omega_i^+ \equiv 0$) yields $r_{1\mathrm{D}}^+(x_0(t), t; \omega_i^+) \le \Delta\rho(d(t), t) \asymp d(t)|\log d(t)|^{-\gamma}$.
\item[(ii)] \emph{(3D Volumetric Saturation Across Sub-Turn and Multi-Turn Radii.)} For every ball radius $R \in (0, d(t)/4]$, $\delta_3\big(x_0(t), R; S_{\lambda(t)}^{i,+}(t)\big) > \delta$; in particular, for $R \in [d(t)|\log d(t)|^{-\gamma/2}, \allowbreak d(t)/4]$, $B_R(x_0(t))$ intersects $N(R) \asymp \frac{R}{\Delta\rho(d(t), t)} \asymp \frac{R}{d(t)}|\log d(t)|^\gamma \ge |\log d(t)|^{\gamma/2} \gg 1$ full spiral turns and satisfies
\begin{equation}
\label{eq:spiral-3D-density}
\delta_3\big(x_0(t), R; S_{\lambda(t)}^{i,+}(t)\big) \ge p_\alpha\big(1 - \mathcal{O}(N(R)^{-1})\big) > \delta,
\end{equation}
locking $R_{3\mathrm{D}}(x_0(t), t; \omega_i^+) \asymp d(t) \gg r_{1\mathrm{D}}^+(x_0(t), t; \omega_i^+)$.
\end{enumerate}
\end{proposition}

\begin{proof}
Along the radial line $r_{\mathrm{cyl}}(s) = d(t) + s$ with $\theta = \theta_0$ and $x_3$ fixed, the phase $\psi(s) := \theta_0 - \omega_0 |\log(d(t)+s)|^{\gamma+1}$ satisfies $\psi'(s) = \frac{(\gamma+1)\omega_0 |\log d(t)|^\gamma}{d(t)}(1 + \mathcal{O}(s/d(t))) = \frac{2\pi}{\Delta\rho(d(t), t)}(1 + o(1))$ for $|s| \le 2\Delta\rho(d(t), t)$. On each $2\pi$-phase cycle, $\{s : \omega_i^+ > \lambda(t)\} \subset \{\sin\psi > \frac{\alpha c_0}{2C_0}\}$ has radial width $W_+ \le \mu_0 \Delta\rho(1 + o(1))$ with $\mu_0 := \frac{1}{2} - \frac{1}{\pi}\arcsin(\frac{\alpha c_0}{2C_0}) < \frac{1}{2}$, while each adjacent inactive gap has radial width $W_- \ge (1 - \mu_0)\Delta\rho(1 - o(1))$. Every active point $x_0(t)$ lies within radial distance $h \le \frac{1}{2}W_+$ of the nearer gap; firing $\pm e_r$ across that gap to $r := h + W_- < \Delta\rho$ gives $\delta_1^+(\pm e_r; x_0(t), r) \le \frac{h}{h + W_-} \le \frac{\mu_0}{2 - \mu_0}(1 + o(1)) < \frac{1}{3} \le \delta$, proving (i).

For (ii), for every $R \in (0, d(t)/4]$ and $x \in B_R(x_0(t))$, we have $|x_3| \le \frac{3}{4}d(t) \le r_{\mathrm{cyl}}(x)$ and $|x|^2 \le (\sqrt{5/4} + \frac{1}{4})^2 d(t)^2 < 2 d(t)^2$, so $B_R(x_0(t)) \subset \{|x_3| \le r_{\mathrm{cyl}}\} \cap \mathcal{A}(t)$ and $\Phi_0|x|^{-2} \ge \frac{1}{2}c_0 d(t)^{-2}$. On $R \in (0, \frac{1}{2}p_\alpha\Delta\rho]$, the level surface $\{\omega_i = \lambda(t)\}$ has principal curvatures $\mathcal{O}(d(t)^{-1}) \ll \Delta\rho^{-1}$ and $x_0(t) \in S_{\lambda(t)}^{i,+}(t)$, giving $\delta_3(x_0(t), R) \ge \frac{1}{2} - o(1) > \delta$. On $R \in [\frac{1}{2}p_\alpha\Delta\rho, d(t)|\log d(t)|^{-\gamma/2}]$, $\Phi_0(x/|x|, t)|x|^{-2} = \Phi_0(x_0/|x_0|, t)|x_0|^{-2}(1 + o(1))$ with $\frac{\lambda(t)|x_0|^2}{\Phi_0(x_0/|x_0|, t)} \le \frac{5}{4}\alpha < 2\alpha$, so rescaling by $\Delta\rho$ ($\tilde{R} := R/\Delta\rho$) reduces $S_{\lambda(t)}^{i,+}(t) \cap B_R(x_0(t))$ up to $o(1)$ to a 1-periodic slab union $S_p = \bigcup_{k\in\mathbb{Z}}(k-p, k) \times \R^2$ of active fraction $p \ge p_\alpha$ around an active point $(x_{0,1}, 0, 0)$ with $x_{0,1} \in [-p, 0]$. For every $x_{0,1} \in [-p_\alpha, 0]$, the 1D slice length $M(\rho) := |S_{p_\alpha} \cap (x_{0,1}-\rho, x_{0,1}+\rho)|_1$ satisfies $M(\rho) \ge \rho$ on $[0, p_\alpha]$, $M(\rho) \ge p_\alpha$ on $[p_\alpha, 1 - \frac{1}{2}p_\alpha]$, and $M(\rho) \ge 2p_\alpha\rho - p_\alpha(1 - p_\alpha)$ on $[1 - \frac{1}{2}p_\alpha, \infty)$. Integrating by parts across parallel slabs gives $\delta_3(x_0(t), R) \ge \frac{3}{2\tilde{R}^3}\int_0^{\tilde{R}} \rho M(\rho)\dd\rho - o(1)$, whose exact minimum over $\tilde{R} > 0$ is attained at $\tilde{R}_{\min} = \big(\frac{3 - 6p_\alpha + \frac{5}{4}p_\alpha^2}{1 - p_\alpha}\big)^{1/2} > 1 - \frac{1}{2}p_\alpha$ and equals $q_\alpha - o(1) > \delta$. Finally, on $R \in [d(t)|\log d(t)|^{-\gamma/2}, d(t)/4]$, summing the per-cycle radial length $p_\alpha\Delta\rho(1 + \mathcal{O}(R/d(t)))$ across $N(R) \gg 1$ turns yields \eqref{eq:spiral-3D-density}, and Lemma~\ref{lem:lorentz-biot-savart}(i) gives $R_{3\mathrm{D}} \asymp d(t)$.
\end{proof}

\subsection{Configuration 6: Two-Scale and One-Scale Axisymmetric Traveling Waves and Sharp Dipole Fronts (Hou--Huang)}
\label{subsec:hou-huang}

\begin{figure}[htbp]
\centering
\noindent\resizebox{\textwidth}{!}{%
\begin{tikzpicture}[>=stealth]
  \begin{scope}[shift={(0, 0)}]
    \begin{scope}
      \clip (-2.75, -2.15) rectangle (2.75, 2.30);
      \fill[softamber] (-2.75, -2.15) rectangle (2.75, 2.30);
      \fill[white] (0, -3.20) circle (3.90);
      \fill[softamber] (0, -3.20) circle (3.30);
      \draw[thick, lobecrimson] (0, -3.20) circle (3.90);
      \draw[thick, lobecrimson] (0, -3.20) circle (3.30);
      \draw[dotted, thick, darkgray] (0, -3.20) circle (3.60);
      \draw[dashed, thick, coreblue] (0, 0.02) circle (2.22);
    \end{scope}
    \draw[line width=2.2pt, escapegreen, <->] (-1.88, 0.02) -- (1.88, 0.02);
    \draw[<->, thick, darkgray] (-1.94, -0.53) -- (-2.29, -0.04);
    \fill[black] (0, 0.02) circle (1.8pt);
    \draw[->, thin, darkgray] (0, -1.85) -- (0, -0.10);
    \node[font=\scriptsize, darkgray, fill=softamber, inner sep=1pt] at (0, -1.15) {$\kappa^{-1} \asymp d(t)$};
    \node[font=\scriptsize, anchor=north west] at (0.04, 0.00) {$x_0$};
    \node[font=\scriptsize, darkgray, anchor=south east] at (-2.08, -0.28) {$2w$};
    \node[font=\scriptsize, escapegreen, fill=white, inner sep=1pt, anchor=south] at (0.95, 0.10) {$r_{1\mathrm{D}} \asymp \sqrt{w/\kappa}$};
    \node[font=\footnotesize, lobecrimson] at (-1.65, 1.72) {Active braid};
    \node[font=\scriptsize, darkgray, fill=white, inner sep=1pt] at (1.92, -0.32) {$\mathcal{W}(t)$};
    \node[font=\scriptsize, coreblue, anchor=west] at (1.35, 1.98) {$\partial B_{R_{3\mathrm{D}}}(x_0)$};
    \node[font=\footnotesize, anchor=north, align=center] at (0, -2.45) {\textbf{(a)} Chord--sagitta hierarchy\\(Prop.~\ref{prop:chord-sagitta})};
  \end{scope}

  \begin{scope}[shift={(6.45, 0)}]
    \fill[softblue] (0.0, 0.38) circle (1.88);
    \draw[dashed, thick, coreblue] (0.0, 0.38) circle (1.88);
    \draw[dashdotted, thick, darkgray] (-2.65, 0) -- (2.65, 0);
    \fill[softamber] (0.0, 0.38) ellipse (1.24 and 0.30);
    \draw[thick, lobecrimson] (0.0, 0.38) ellipse (1.24 and 0.30);
    \fill[softcyan] (0.0, -0.38) ellipse (1.24 and 0.30);
    \draw[thick, dashed, lobecyan] (0.0, -0.38) ellipse (1.24 and 0.30);
    \draw[line width=2.2pt, escapegreen, <->] (0.0, -0.34) -- (0.0, 1.10);
    \fill[black] (0.0, 0.38) circle (1.8pt);
    \node[font=\scriptsize, anchor=west] at (0.08, 0.38) {$x_*(t)$};
    \node[font=\scriptsize, lobecrimson] at (-0.65, 0.38) {$\omega_i^+ > \lambda$};
    \node[font=\scriptsize, lobecyan] at (-0.62, -0.38) {$\omega_i^+ \equiv 0$};
    \node[font=\scriptsize, darkgray, anchor=west] at (1.36, 0.16) {$x_3 = 0$};
    \node[font=\scriptsize, escapegreen, anchor=west] at (0.08, 0.94) {$r_{1\mathrm{D}}^+ \asymp \delta_{\mathrm{front}}(t)$};
    \node[font=\scriptsize, coreblue, anchor=west] at (1.18, 1.90) {$\partial B_{\rho_{\mathrm{anal}}(t)}(x_*)$};
    \draw[->, thin, coreblue] (1.18, 1.87) -- (0.98, 1.74);
    \node[font=\footnotesize, anchor=north, align=center] at (0, -2.45) {\textbf{(b)} Traveling dipole front across $\{x_3=0\}$\\(Prop.~\ref{prop:hou-huang-twoscale})};
  \end{scope}
\end{tikzpicture}%
}
\caption{Directional escape in Configurations 4 and 6. \textbf{(a)} In a curved inter-braid channel $\mathcal{W}(t)$ of normal width $2w \asymp d|\log d|^{-2\gamma}$ and curvature $\kappa \asymp d^{-1}$, a concave-wall tangent chord (or inward-tilted tangent chord) remains inside $\mathcal{W}(t)$ up to the intermediate sagitta scale $r_{1\mathrm{D}} \asymp \sqrt{w/\kappa} \asymp d|\log d|^{-\gamma} \ll R_{3\mathrm{D}}$. \textbf{(b)} In an axisymmetric dipole traveling wave, a meridian ray along $-e_3$ crosses $\{x_3 = 0\}$ into the opposing dipole lobe ($\omega_i^+ \equiv 0$) strictly inside the constant-viscosity analyticity radius $\rho_{\mathrm{anal}}(t)$.}
\label{fig:sagitta-hou}
\end{figure}
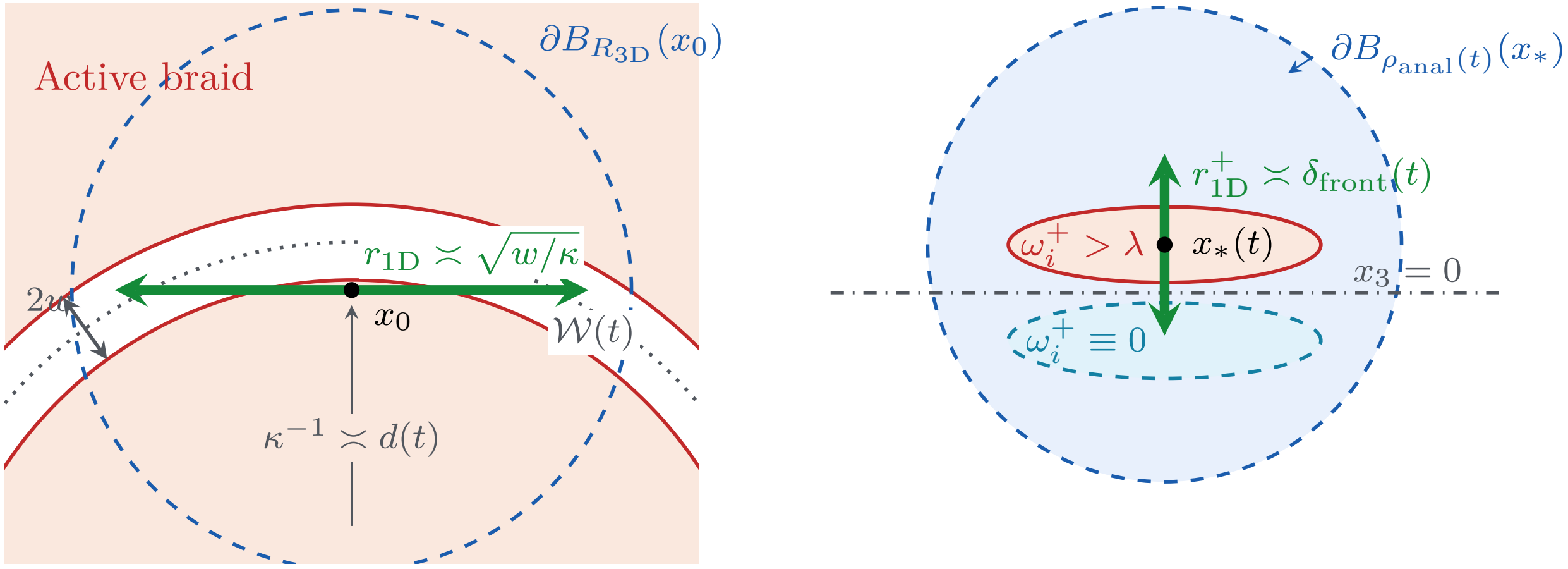

Recent numerical and analytical investigations by Hou and Huang \cite{HH22,HH23} and Hou \cite{Hou23} (building on \cite{LH14}) have uncovered potentially singular axisymmetric swirling profiles for the 3D Euler and Navier--Stokes equations driven by an antisymmetric vortex dipole ($\omega^\theta(r_{\mathrm{cyl}}, -x_3, t) = -\omega^\theta(r_{\mathrm{cyl}}, x_3, t)$, $u^r(r_{\mathrm{cyl}}, -x_3, t) = u^r(r_{\mathrm{cyl}}, x_3, t)$, $u^z(r_{\mathrm{cyl}}, -x_3, t) = -u^z(r_{\mathrm{cyl}}, x_3, t)$) approaching the origin along the symmetry axis (Figure~\ref{fig:sagitta-hou}b).

\subsubsection{Regime 6A: The Two-Scale Traveling Wave Ring (\texorpdfstring{$Z(t) \sim (T^*-t) \ll R_{\mathrm{ring}}(t) \sim (T^*-t)^{1/2}$}{Z(t) << R\_ring(t)})}

In the two-scale traveling wave profile of Hou and Huang \cite{HH22,HH23}, the active vortex core is a thin toroidal ring centered at cylindrical radius $R_{\mathrm{ring}}(t) \asymp (T^*-t)^{1/2}$ and vertical height $Z(t) \asymp (T^*-t)$ above $\{x_3 = 0\}$, while the cross-sectional thickness of the ring and the leading-edge dipole front thickness scale at the faster inner rate:
\begin{equation}
\label{eq:hou-huang-scales}
\begin{aligned}
\delta_{\mathrm{front}}(t) \asymp Z(t) \asymp (T^* - t) &\;\ll\; R_{\mathrm{ring}}(t) \asymp (T^* - t)^{1/2}, \\
M(t) = \|\omega(\cdot, t)\|_{L^\infty} &\;\asymp\; (T^* - t)^{-1}.
\end{aligned}
\end{equation}

\begin{proposition}[Polynomial Sub-Criticality of 1D Sparseness in the Two-Scale Traveling Wave]
\label{prop:hou-huang-twoscale}
Let $\omega(\cdot, t)$ be an axisymmetric swirling dipole satisfying \eqref{eq:hou-huang-scales} and \eqref{eq:lorentz-bound} for $t \in (t_0, T^*)$, and along active escape-time slices let $\rho_{\mathrm{anal}}(t) \asymp (\nu/C_L^{1/2}) M(t)^{-1/2} \asymp (T^*-t)^{1/2}$ denote the constant-viscosity Navier--Stokes spatial analyticity radius. At any peak point $x_*(t) = (R_{\mathrm{ring}}(t)\cos\theta, \allowbreak R_{\mathrm{ring}}(t)\sin\theta, Z(t))$ of the intense vortex ring (at threshold $\lambda(t) = \alpha M(t)$):
\begin{enumerate}
\item[(i)] Any meridian ray along $\pm e_3$ or $\pm e_r$ exits the active ring cross-section of meridian radius $\asymp \delta_{\mathrm{front}}(t)$ (and crosses $\{x_3 = 0\}$ along $-e_3$ into the opposing lobe for components odd in $x_3$) at the inner front scale $r_{1\mathrm{D}}^+(x_*(t), t) \le r_{1\mathrm{D}}(x_*(t), t) \asymp \delta_{\mathrm{front}}(t) \asymp (T^* - t) \asymp R_{\mathrm{ring}}(t)^2$ for both $|\omega|$ and $\omega_i^\pm$.
\item[(ii)] Along the azimuthal ring tangent $e = e_\theta$, the straight chord exits the curved toroidal tube of major radius $R_{\mathrm{ring}}(t)$ and cross-sectional radius $\asymp \delta_{\mathrm{front}}(t)$ at the intermediate chord--sagitta scale $\inf\{r > 0 : \delta_1(e_\theta; x_*(t), r) \le \delta\} \asymp \sqrt{R_{\mathrm{ring}}(t)\delta_{\mathrm{front}}(t)} \asymp (T^*-t)^{3/4}$.
\item[(iii)] Consequently, relative to $\rho_{\mathrm{anal}}(t) \asymp (T^*-t)^{1/2}$, the existential 1D sparseness scale is \emph{polynomially sub-critical}:
\begin{equation}
\label{eq:twoscale-ratio}
\frac{r_{1\mathrm{D}}^+\big(x_*(t), t; \omega_i^\pm\big)}{\rho_{\mathrm{anal}}(t)} \le \frac{r_{1\mathrm{D}}\big(x_*(t), t; \omega_i^\pm\big)}{\rho_{\mathrm{anal}}(t)} \asymp (T^* - t)^{1/2} \asymp M(t)^{-1/2} \longrightarrow 0 \quad \text{as } t \uparrow T^*.
\end{equation}
\end{enumerate}
\end{proposition}

\begin{proof}
In the meridian $(r_{\mathrm{cyl}}, x_3)$-plane, the active ring cross-section is confined to a disc of radius $\asymp \delta_{\mathrm{front}}(t) \asymp (T^*-t)$ around $(R_{\mathrm{ring}}(t), Z(t))$, giving (i). Along $x_*(t) + s e_\theta$, $r_{\mathrm{cyl}}(s) = \sqrt{R_{\mathrm{ring}}(t)^2 + s^2} = R_{\mathrm{ring}}(t) + \frac{s^2}{2R_{\mathrm{ring}}(t)}(1 + o(1))$ exits $|r_{\mathrm{cyl}} - R_{\mathrm{ring}}(t)| \lesssim \delta_{\mathrm{front}}(t)$ at $|s| \asymp \sqrt{R_{\mathrm{ring}}(t)\delta_{\mathrm{front}}(t)}$, giving (ii), and dividing (i) by $\rho_{\mathrm{anal}}(t) \asymp (T^*-t)^{1/2}$ yields \eqref{eq:twoscale-ratio}.
\end{proof}

\subsubsection{Regime 6B: The One-Scale Tornado-Like Traveling Wave and Sharp Dipole Front}

When constant viscosity forces a single spatial scale $R_{\mathrm{ring}}(t) \asymp Z(t) \asymp d(t) \asymp l(t) \asymp \rho_{\mathrm{anal}}(t)$ (the one-scale tornado-like traveling wave of Hou \cite{Hou23}), $R_{3\mathrm{D}}(x_*(t), t) \asymp d(t)$ is critical, yet the signed Cartesian components $\omega_1^\pm, \omega_2^\pm, \omega_3^\pm$ still exhibit three simultaneous nodal cancellation mechanisms.

\begin{proposition}[Three-Way Directional Cancellations of Signed Components in One-Scale Axisymmetric Dipoles]
\label{prop:onescale-dipole}
Let $u(\cdot, t)$ be a smooth axisymmetric swirling dipole in the one-scale regime $R_{\mathrm{ring}}(t) \asymp Z(t) \asymp d(t)$. Then:
\begin{enumerate}
\item[(i)] \emph{(Equatorial Dipole Front Steepening Across $\{x_3 = 0\}$.)} Under dipole antisymmetry across $\{x_3 = 0\}$, the vorticity components odd in $x_3$ (specifically $\omega^\theta$ and $\omega_3 = \omega^z$ when $u^\theta$ is odd in $x_3$ as in \cite{LH14,HH22,Hou23}, or $\omega^\theta$ and $\omega_1, \omega_2$ when $u^\theta$ is even in $x_3$) vanish identically on $\{x_3 = 0\}$. Whenever hyperbolic axial compression ($u^z < 0$ for $x_3 > 0$, $\partial_{x_3} u^z(r_{\mathrm{cyl}}, 0, t) < 0$) steepens the leading dipole front of an odd-in-$x_3$ component $\omega_i^\pm$ against $\{x_3 = 0\}$ to thickness $w_{\mathrm{front}}(d(t), t) \asymp d(t)|\log d(t)|^{-\gamma}$ above an opposing lobe of thickness $\ge \frac{1-\delta}{\delta}w_{\mathrm{front}}$ while filling volume fraction $> \delta$ up to $R \asymp d(t)$, the downward ray $e = -e_3$ yields $r_{1\mathrm{D}}^+(x_*(t), t; \omega_i^\pm) \lesssim d(t)|\log d(t)|^{-\gamma} \ll R_{3\mathrm{D}} \asymp d(t)$ for every $\delta \in (0, 1)$.
\item[(ii)] \emph{(Exact First-Harmonic Azimuthal Oscillation and Orthogonal Meridian Nodal Surfaces for $\omega_1, \omega_2$.)} By \eqref{eq:cartesian-from-cyl}, on every circle $(r_{\mathrm{cyl}}, x_3) = \mathrm{const}$ where $(\omega^\theta)^2 + (\omega^r)^2 > 0$, $\omega_1$ and $\omega_2$ are exact first-harmonic sinusoids in $\theta$:
\begin{equation}
\label{eq:first-harmonic-w12}
\begin{aligned}
\omega_1 &= \sqrt{(\omega^\theta)^2 + (\omega^r)^2}\,\sin(\phi_0 - \theta), \\
\omega_2 &= \sqrt{(\omega^\theta)^2 + (\omega^r)^2}\,\cos(\phi_0 - \theta),
\end{aligned}
\end{equation}
where $(\cos\phi_0, \sin\phi_0) := (\omega^\theta, \omega^r)/\sqrt{(\omega^\theta)^2 + (\omega^r)^2}$, vanishing on the orthogonal meridian surfaces $\mathcal{M}_1(t) = \{\theta \equiv \phi_0 \pmod\pi\}$ and $\mathcal{M}_2(t) = \{\theta \equiv \phi_0 + \pi/2 \pmod\pi\}$ meeting at the tornado eye $r_{\mathrm{cyl}} = 0$. Logarithmic radial winding of $\phi_0$ (as in Proposition~\ref{prop:config5-lundgren}) winds $\mathcal{M}_1(t), \mathcal{M}_2(t)$ into spiral sheets with $r_{1\mathrm{D}}^+(x_*(t), t; \omega_{1,2}^\pm) \ll R_{3\mathrm{D}}$.
\item[(iii)] \emph{(Stokes Circulation Cancellation for $\omega_3 = \omega^z$.)} By Stokes' theorem on horizontal discs $D_R(x_3)$, $\int_{D_R(x_3)} \omega_3(x', x_3, t)\dd x_1\dd x_2 = 2\pi R u^\theta(R, x_3, t)$. Whenever $u^\theta(\cdot, x_3, t) \not\equiv 0$ and $\lim_{R\to\infty} R u^\theta(R, x_3, t) = 0$, the circulation $\Gamma(r_{\mathrm{cyl}}, x_3, t) = r_{\mathrm{cyl}}u^\theta(r_{\mathrm{cyl}}, x_3, t)$ vanishes at $0$ and at $\infty$, so Rolle's theorem forces $\omega_3(\cdot, x_3, t) = r_{\mathrm{cyl}}^{-1}\partial_{r_{\mathrm{cyl}}}\Gamma$ to vanish on a nodal circle $\{r_{\mathrm{cyl}} = R_{\mathrm{nodal}}(x_3, t)\}$ (and change sign between inner and outer swirl zones whenever $\Gamma(\cdot, x_3, t)$ has a strict extremum).
\end{enumerate}
\end{proposition}

\begin{proof}
Combine Proposition~\ref{prop:config1-nodal}, trigonometric addition in \eqref{eq:cartesian-from-cyl}, Proposition~\ref{prop:config5-lundgren}, and Rolle's theorem on $\Gamma(\cdot, x_3, t)$ on $[0, \infty)$.
\end{proof}

\begin{remark}[Unconditional Exclusion of Exact Axisymmetric Build-Ups vs.~Non-Axisymmetric Perturbations]
\label{rem:axisym-unconditional}
Any \emph{exact} finite-energy axisymmetric flow (with $r_{\mathrm{cyl}}u_{\mathrm{lab},0}^\theta \in L^\infty(\R^3)$) satisfying the critical spatial envelope of Definition~\ref{def:dynamic-buildup} around a center $X(t) = (0, 0, Z_*(t))$ on the symmetry axis $\{r_{\mathrm{cyl}} = 0\}$ satisfies $r_{\mathrm{cyl}}(x_{\mathrm{lab}}) \le |x_{\mathrm{lab}} - X(t)| = |x|$ everywhere in $\R^3$, so Lemma~\ref{lem:lorentz-biot-savart}(ii) and Lemma~\ref{lem:lorentz-supremum-interp} directly yield the scaling-invariant cylindrical velocity bound $r_{\mathrm{cyl}}(x_{\mathrm{lab}})\,|u_{\mathrm{lab}}(x_{\mathrm{lab}}, t)| \le \frac{\pi^2 C_0}{4} + (6/\pi)^{1/3} R_0 C_{\mathrm{ext}} < \infty$ on $\{r_{\mathrm{cyl}} \le R_0\} \times (t_0, T^*)$ (without any temporal Type I hypothesis), unconditionally ruling out blow-up on the symmetry axis at $T^*$ by the localized axisymmetric regularity criteria of \cite{CSTY09,LZ11} (cf.~the global Liouville framework of \cite{CSYT08,KNSS09} and Theorem~2.9(ii) of \cite{Gru26d}). Propositions~\ref{prop:config3-tornado}, \ref{prop:hou-huang-twoscale}, and \ref{prop:onescale-dipole} nonetheless play a vital geometric role: because one-sided 1D $\delta$-sparseness is stable under $L^\infty$-small non-axisymmetric perturbations that break exact rotational symmetry (where cylindrical Liouville theorems no longer apply), the directional escape channels along $-e_r$, $-e_3$, and $\mathcal{M}_{1,2}(t)$ persist for perturbed three-dimensional swirling dipoles and tornado collars.
\end{remark}

\begin{table}[htbp]
\centering
\caption{Summary of 3D Navier--Stokes vortex configurations exhibiting sub-critical 1D directional sparseness.}
\label{tab:configurations}
\vspace{4pt}
\footnotesize
\setlength{\tabcolsep}{4pt}
\renewcommand{\arraystretch}{1.25}
\begin{tabular}{|>{\raggedright\arraybackslash}p{4.1cm}|>{\raggedright\arraybackslash}p{2.8cm}|>{\raggedright\arraybackslash}p{3.8cm}|>{\raggedright\arraybackslash}p{3.6cm}|}
\hline
\textbf{3D Vortex Configuration} & \textbf{Super-Level Set} & \textbf{Optimal Escape Ray $e_*^+(x_0)$} & \textbf{Sub-Critical Scale Ratio} \\
\hline
1. Biaxial Strain Nodal Layer & Signed $S_{\lambda(t)}^{i,\pm}(t)$ & Compressive axis $e_{\mathrm{comp}} \perp \mathcal{N}_i$ & $r_{1\mathrm{D}}^+/R_{3\mathrm{D}} \lesssim |\log R_{3\mathrm{D}}|^{-\gamma}$ \\
\hline
2. Equatorial Collar ($\xi\cdot e_i = 0$) & Signed $S_{\lambda(t)}^{i,\pm}(t)$ & Normal $-n_{\Sigma_i}$ across $\Sigma_i$ & $r_{1\mathrm{D}}^+/R_{3\mathrm{D}} \lesssim |\log R_{3\mathrm{D}}|^{-\gamma}$ \\
\hline
3. Swirling Tornado Eye & Magnitude or $\omega_{1,2,3}^\pm$ & Radial $-e_r$ across eye & $r_{1\mathrm{D}}^+/R_{3\mathrm{D}} \lesssim |\log R_{3\mathrm{D}}|^{-\gamma}$ \\
\hline
4. Curved Inter-Braid Channel & Magnitude or $S_{\lambda(t)}^{i,\pm}(t)$ & Tilted tangent $T(y_0) - \theta n_{\mathrm{wall}}$ & $r_{1\mathrm{D}}^+/R_{3\mathrm{D}} \lesssim |\log R_{3\mathrm{D}}|^{-\gamma}$ \\
\hline
5. Lundgren Spiral Sheet & Signed $S_{\lambda(t)}^{i,\pm}(t)$ & Sheet normal $\pm e_r$ & $r_{1\mathrm{D}}^+/R_{3\mathrm{D}} \lesssim |\log R_{3\mathrm{D}}|^{-\gamma}$ \\
\hline
6A. Hou--Huang Two-Scale Wave & Signed $S_{\lambda(t)}^{i,\pm}(t)$ or $|\omega|$ & Meridian $\pm e_3, \pm e_r$ & $r_{1\mathrm{D}}^+/\rho_{\mathrm{anal}} \asymp M(t)^{-1/2}$ \\
\hline
6B. One-Scale Sharp Dipole Front & Signed $S_{\lambda(t)}^{i,\pm}(t)$ & Normal $-e_3$ or meridian $\mathcal{M}_{1,2}$ & $r_{1\mathrm{D}}^+/R_{3\mathrm{D}} \lesssim |\log R_{3\mathrm{D}}|^{-\gamma}$ \\
\hline
\end{tabular}
\end{table}

\section{Breaking the Critical Scaling Barrier in Spatial Analyticity Bootstraps}
\label{sec:analyticity-bootstrap}

We now prove rigorously how sub-critical one-sided 1D directional scale separation $r_{1\mathrm{D}}^+ \le r_{1\mathrm{D}} \ll R_{3\mathrm{D}}$ breaks the critical scaling stalemate in the $Z_\alpha$ spatial analyticity regularity program \cite{GK98,Gru01,Gru13,BFG18,Gru22,GX24,Gru26a}. Four analytical ingredients make the bootstrap sharp and remove auxiliary global $L^1$ vorticity assumptions:
\begin{enumerate}
\item Anchoring the mild vorticity complexification directly in the Lorentz--$L^\infty$ interpolation bounds $\|\omega(\cdot, t)\|_{L^2(\R^3)} \le 2 C_L^{3/4} M(t)^{1/4}$ and $\|u(\cdot, t)\|_{L^\infty(\R^3)} \le (6/\pi)^{1/3} C_L^{1/2} M(t)^{1/2}$ of Lemma~\ref{lem:lorentz-supremum-interp} eliminates any need for $\sup_{t \in (0, T^*)}\|\omega(\cdot, t)\|_{L^1(\R^3)} < \infty$ under Definition~\ref{def:dynamic-buildup}.
\item Working either in the componentwise supremum norm
\begin{equation}
\label{eq:M-infty-def}
M_\infty(t) := \max_{1 \le i \le 3} \|\omega_i(\cdot, t)\|_{L^\infty(\R^3)}, \qquad \frac{1}{\sqrt{3}} M(t) \le M_\infty(t) \le M(t),
\end{equation}
or directly in the Euclidean norm $M(t) = \|\omega(\cdot, t)\|_{L^\infty(\R^3)}$ by projecting $W$ onto the frozen intrinsic unit vector $f_0 := \xi(x_0, s) \in \Sph$ at each core point $x_0$, eliminates the $\sqrt{3}$ Euclidean-to-$\ell^\infty$ reconstruction factor and allows the harmonic-measure contraction to close for \emph{every} sparseness threshold $\delta \in (0, 1)$ at an \emph{escape time} $t_1 \in (t_0, T^*)$ \cite{BFG18,GX24,FG25}.
\item Applying subharmonic majorization to the \emph{harmonic real part} $v(z) = \operatorname{Re}\big(f_0 \cdot W(x_0 + z e_*^+, s)\big)$ (or $\operatorname{Re}(\pm W_i)$) on the slit complex disc $\D_r \setminus E$---rather than to $\log|W_i|$---ensures that points on the real segment where $\omega$ opposes $f_0$ or turns orthogonal ($\omega \cdot f_0 \le 0$, even with $|\omega| = M(s)$) satisfy $v(\tau) \le 0 \le \alpha M(s)$.
\item Polarizing a \emph{one-sided} sparse complement $K^+ \subset [0, r]\setminus\{0\}$ onto the single boundary slit $[\delta r, r]$ yields a strictly positive extremal harmonic measure $h_*^+(\delta) > 0$ for every $\delta \in (0, 1)$, closing the contraction across single-sided nodal sheets where centered segments remain immersed in a fat active lobe on $(-r, 0)$.
\end{enumerate}

\subsection{Lorentz-Anchored Spatial Analyticity and Solynin's Single- and Double-Slit Harmonic Measures}

Combining Lemma~\ref{lem:lorentz-supremum-interp} with the $L^\infty \cap L^2$ mild complexification method of Gruji\'c and Kukavica \cite{GK98}, Guberovi\'c \cite{Gub10}, and Bradshaw, Farhat, and Gruji\'c \cite{BFG18} yields local-in-time uniform spatial analyticity with an $SO(3)$-covariant complex bound directly from the critical Lorentz bound \eqref{eq:lorentz-bound}.

\begin{theorem}[Lorentz-Anchored Uniform Spatial Analyticity of Vorticity {\cite{GK98,Gub10,BFG18}}]
\label{thm:vorticity-analyticity}
Let $u$ be a smooth strong solution to \eqref{eq:nse-vorticity}--\eqref{eq:biot-savart} on $\R^3 \times (0, T^*)$, where $T^*$ is a putative singular time, satisfying the weak-$L^{3/2}$ distribution bound \eqref{eq:lorentz-bound} with constant $C_L > 0$ on $(t_0, T^*)$ (in particular, any flow satisfying Definition~\ref{def:dynamic-buildup}, with no assumption on $\|\omega\|_{L^1(\R^3)}$). For any amplification factor $B > 1$ and any base time $t_1 \in (t_0, T^*)$ (noting $M(t_1) > 0$), there exist constants $c_{\mathrm{time}}(B) > 0$ and $c_{\mathrm{anal}}(B) > 0$ depending only on $B$ such that on the time window
\begin{equation}
\label{eq:analyticity-timespan}
s \in \big(t_1, \, t_1 + \Delta t_1\big] \subset (t_0, T^*), \qquad \Delta t_1 := c_{\mathrm{time}}(B)\,\frac{\nu}{C_L}\,M(t_1)^{-1},
\end{equation}
the vorticity $\omega(\cdot, s)$ is the $\R^3$-restriction of a holomorphic vector field $W(\cdot, s)$ on the complex tube $\Omega_{\rho(s)} := \{x + iy \in \C^3 : |y| < \rho_{\mathrm{anal}}(s)\}$ of uniform spatial analyticity radius
\begin{equation}
\label{eq:analyticity-radius}
\rho_{\mathrm{anal}}(s) := c_{\mathrm{anal}}(B)\,\sqrt{\nu(s - t_1)},
\end{equation}
satisfying both the coordinate-axis bound and the $SO(3)$-invariant directional bound
\begin{equation}
\label{eq:complex-Linfty-bound}
\begin{aligned}
\max_{1 \le i \le 3} \sup_{z \in \Omega_{\rho(s)}} \big|W_i(z, s)\big| &\le B\,M_\infty(t_1), \\
\sup_{f \in \Sph} \sup_{z \in \Omega_{\rho(s)}} \big|f \cdot W(z, s)\big| &\le \sup_{z \in \Omega_{\rho(s)}} |W(z, s)|_{\C^3} \le B\,M(t_1).
\end{aligned}
\end{equation}
In particular, $\Delta t_1 < T^* - t_1$, and for every $s \in [t_1 + \frac{1}{4}\Delta t_1, t_1 + \Delta t_1]$:
\begin{equation}
\label{eq:rho-anal-peak}
\rho_{\mathrm{anal}}(s) \ge c_*(B)\,\frac{\nu}{C_L^{1/2}}\,M(t_1)^{-1/2}
\ge c_*(B)\,B^{-1/2}\,\frac{\nu}{C_L^{1/2}}\,M(s)^{-1/2},
\end{equation}
where $c_*(B) := \frac{1}{2}c_{\mathrm{anal}}(B)\sqrt{c_{\mathrm{time}}(B)}$. (By contrast, replacing \eqref{eq:lorentz-bound} with $\sup_{t \in (0, T^*)}\|\omega(\cdot, t)\|_{L^1(\R^3)} \le C_{\omega,1} < \infty$ yields $\|u\|_{L^\infty} \lesssim C_{\omega,1}^{1/3}M^{2/3}$ and only the sub-critical radius $\rho_{\mathrm{anal}} \asymp \nu^{1/2}C_{\omega,1}^{-1/3}M(t_1)^{-2/3}$ of \cite{BFG18}, narrowed via spatial localization in \cite{GX24}.)
\end{theorem}

\begin{proof}
By Lemma~\ref{lem:lorentz-supremum-interp}, $\|\omega(\cdot, t_1)\|_{L^2(\R^3)} \le 2 C_L^{3/4} M(t_1)^{1/4}$ (and $M(t_1) > 0$ since $\omega(\cdot, t_1) \equiv 0$ would imply $u(\cdot, t_1) \equiv 0$ via \eqref{eq:lorentz-L2-Linfty}). Fix any target elapsed time $T := s - t_1 \in (0, \Delta t_1]$ and set $\beta_s := c_{\mathrm{anal}}(B)\sqrt{\nu/T}$. Complexifying the mild vorticity equation $\partial_t\omega - \nu\Delta\omega = -\nabla\cdot(u\otimes\omega - \omega\otimes u)$ along $y(\tau) = \beta_s\tau\eta$ ($\tau \in [0, T]$, $|\eta| < 1$) in $L^\infty(\R^3; \C^3) \cap L^2(\R^3; \C^3)$ \cite{GK98,BFG18}, for all $0 \le \tau' < \tau \le T$ the shifted heat kernel $K_{\tau-\tau'}(x) := G_{\nu(\tau-\tau')}(x - i\beta_s(\tau-\tau')\eta)$ satisfies $\|K_{\tau-\tau'}\|_{L^1(\R^3)} \le e^{\beta_s^2(\tau-\tau')/(4\nu)} \le e^{c_{\mathrm{anal}}(B)^2/4}$ and $\|\nabla K_{\tau-\tau'}\|_{L^1(\R^3)} \le C(1 + c_{\mathrm{anal}}(B))(\nu(\tau-\tau'))^{-1/2}e^{c_{\mathrm{anal}}(B)^2/4}$. On the closed ball where $\||W(\cdot + iy(\tau), t_1+\tau)|_{\C^3}\|_{L^\infty} \le B M(t_1)$, $\max_{1\le i\le 3}\|W_i(\cdot + iy(\tau), t_1+\tau)\|_{L^\infty} \le B M_\infty(t_1)$, and $\|W(\cdot + iy(\tau), t_1+\tau)\|_{L^2} \le 4 C_L^{3/4} M(t_1)^{1/4}$, splitting the linear Biot--Savart convolution $U = K_{\mathrm{BS}} * W$ at radius $R = (\|W\|_{L^2}/\|W\|_{L^\infty})^{2/3}$ yields $\|U(\cdot + iy(\tau), t_1+\tau)\|_{L^\infty} \le C_{\mathrm{BS}}\|W\|_{L^\infty}^{1/3}\|W\|_{L^2}^{2/3} \le C' B^{1/3} C_L^{1/2} M(t_1)^{1/2}$. Integrating the Duhamel bilinear term over $\tau' \in (0, \tau)$ ($\tau \le T \le \Delta t_1$) contributes at most $C''(1 + c_{\mathrm{anal}})e^{c_{\mathrm{anal}}^2/4}\sqrt{c_{\mathrm{time}}(B)}\,B^{4/3} M(t_1)$ in $|W|_{\C^3}$ (and $\le \sqrt{3}$ times the same factor with $M_\infty(t_1)$ in each $|W_i|$ by \eqref{eq:M-infty-def}) and at most $C'''(1 + c_{\mathrm{anal}})e^{c_{\mathrm{anal}}^2/4}\sqrt{c_{\mathrm{time}}(B)}\,B^{1/3} C_L^{3/4}M(t_1)^{1/4}$ in $L^2$. Choosing $c_{\mathrm{anal}}(B) > 0$ so small that $e^{c_{\mathrm{anal}}(B)^2/4} \le \min\big(\frac{1+B}{2}, \frac{3}{2}\big)$ and then $c_{\mathrm{time}}(B) > 0$ so small that the Picard map is a strict contraction preserving all three bounds, evaluating at $\tau = T = s - t_1$ ($y(T) = \rho_{\mathrm{anal}}(s)\eta$, $|\eta| < 1$) gives \eqref{eq:analyticity-radius}--\eqref{eq:complex-Linfty-bound}. Since $\sup_{s \in (t_1, \min(T^*, t_1+\Delta t_1)]} M(s) \le B M(t_1) < \infty$, Beale--Kato--Majda continuation \cite{BKM84} forces $t_1 + \Delta t_1 < T^*$, and \eqref{eq:rho-anal-peak} follows.
\end{proof}

To translate either centered or one-sided 1D $\delta$-sparseness on the complex disc $\D_r := \{z \in \C : |z| < r\}$ into a quantitative contraction at $z = 0$, we combine subharmonic harmonic-measure principle \cite[Thm.~4.3.7]{Ran95} with Solynin's extremal polarization theorem \cite{Sol99} (Figure~\ref{fig:slit-disc}; see also \cite{BFG18,GX24,Gru25,Gru26a}).

\begin{lemma}[Harmonic-Measure Majorization on Single- and Double-Slit Discs {\cite{Ran95,Sol99}}]
\label{lem:ransford-solynin}
Fix $r > 0$ and $\delta \in (0, 1)$, and let $h(z, \D_r \setminus E, E)$ denote the harmonic measure of a compact radial subset $E \subset [-r, r] \setminus \{0\}$ at $z$ relative to the slit disc $\D_r \setminus E$.
\begin{enumerate}
\item[(i)] \emph{(Solynin's Two-Sided and One-Sided Extremal Lower Bounds.)} Among all compact sets $K \subset [-r, r] \setminus \{0\}$ of centered 1D measure $|K|_1 \ge 2r(1-\delta)$, $h(0, \D_r \setminus K, K)$ is minimized (uniquely up to polar sets) by the symmetric boundary slits $K_{*,r} := [-r, -\delta r] \cup [\delta r, r]$, where
\begin{equation}
\label{eq:solynin-constant}
h(0, \D_r \setminus K, K) \ge h_*(\delta) := \frac{2}{\pi}\arcsin\left(\frac{1 - \delta^2}{1 + \delta^2}\right) = 1 - \frac{4}{\pi}\arctan\delta \in (0, 1).
\end{equation}
Likewise, among all compact one-sided subsets $K^+ \subset [0, r] \setminus \{0\}$ of 1D measure $|K^+|_1 \ge r(1-\delta)$, $h(0, \D_r \setminus K^+, K^+)$ is minimized (uniquely up to polar sets) by the single boundary slit $K_{*,r}^+ := [\delta r, r]$, where
\begin{equation}
\label{eq:solynin-onesided}
h(0, \D_r \setminus K^+, K^+) \ge h_*^+(\delta) := \frac{2}{\pi}\arcsin\left(\frac{1 - \delta}{1 + \delta}\right) = 1 - \frac{4}{\pi}\arctan\sqrt{\delta} \in (0, 1).
\end{equation}
\item[(ii)] \emph{(Signed Subharmonic Majorization.)} Let $W : \D_r \to \C$ be holomorphic on $\D_r$ (and continuous up to $\overline{\D}_r$) such that $W(\tau) \in \R$ for all real $\tau \in [-r, r]$ and $\sup_{z \in \D_r} |W(z)| \le M_0$. If $E \subset [-r, r] \setminus \{0\}$ is compact with $h(0, \D_r \setminus E, E) \ge \underline{h} \in (0, 1)$ and $\operatorname{Re} W(\tau) = W(\tau) \le m$ for all $\tau \in E$ (with $m \le M_0$), then
\begin{equation}
\label{eq:ransford-convex-comb}
W(0) \le m\,\underline{h} + M_0\,\big(1 - \underline{h}\big).
\end{equation}
\end{enumerate}
\end{lemma}

\begin{proof}
(i) By dilation invariance $z \mapsto z/r$, set $r = 1$. For any $c \in (0, 1)$, let $H_c(w)$ denote the harmonic measure $h(w, \D_1 \setminus [c, 1], [c, 1])$ on the single-slit unit disc. Composing the M\"obius map $w_1 = \frac{w - c}{1 - c w}$ (mapping $\D_1 \setminus [c, 1] \to \D_1 \setminus [0, 1]$ with $0 \mapsto -c$), the holomorphic square root $\zeta = \sqrt{w_1}$ on $\C \setminus [0, \infty)$ ($\operatorname{Im}\zeta > 0$, mapping $\D_1 \setminus [0, 1]$ onto the upper semidisc $\D_1^+$ with $[0, 1] \mapsto [-1, 1]$ and $-c \mapsto i\sqrt{c}$), and the squared Cayley transform $Z(\zeta) = \big(\frac{1+\zeta}{1-\zeta}\big)^2$ (mapping $\D_1^+$ onto the upper half-plane $\mathbb{H}^+$ with $(-1, 1) \mapsto (0, \infty)$, $\partial\D_1^+ \setminus [-1, 1] \mapsto (-\infty, 0)$, and $i\sqrt{c} \mapsto e^{4i\arctan\sqrt{c}}$) gives by conformal invariance of harmonic measure:
\[
H_c(0) = h\big(e^{4i\arctan\sqrt{c}}, \, \mathbb{H}^+, \, (0, \infty)\big) = 1 - \frac{4}{\pi}\arctan\sqrt{c} = \frac{2}{\pi}\arcsin\left(\frac{1 - c}{1 + c}\right),
\]
using $\sin(\frac{\pi}{2} - 2\arctan\sqrt{c}) = \cos(2\arctan\sqrt{c}) = \frac{1 - c}{1 + c}$. For one-sided $K^+ \subset [0, 1] \setminus \{0\}$ with $|K^+|_1 \ge 1 - \delta$, Solynin's radial shove/polarization theorem \cite{Sol99} gives $h(0, \D_1 \setminus K^+, K^+) \ge H_\delta(0)$, proving \eqref{eq:solynin-onesided}. For two-sided $K \subset [-1, 1] \setminus \{0\}$ with $|K|_1 \ge 2(1 - \delta)$, Solynin's theorem gives $h(0, \D_1 \setminus K, K) \ge h(0, \D_1 \setminus K_{*,1}, K_{*,1})$, where by even symmetry $h(z, \D_1 \setminus K_{*,1}, K_{*,1}) = H_{\delta^2}(z^2)$ under $w = z^2$, yielding $H_{\delta^2}(0)$ and \eqref{eq:solynin-constant}.

(ii) Since $W$ is holomorphic on $\D_r$, its real part $v(z) := \operatorname{Re} W(z)$ is harmonic (hence subharmonic) on the connected open set $\Omega := \D_r \setminus E$, bounded above on $\Omega$ by $v(z) \le |W(z)| \le M_0$, and satisfies $\limsup_{z \to \zeta} v(z) = W(\zeta) \le m$ for every $\zeta \in E$. Applying Theorem~4.3.7 of Ransford \cite{Ran95} gives $W(0) = v(0) \le m\,h(0, \Omega, E) + M_0\big(1 - h(0, \Omega, E)\big)$. Since $m - M_0 \le 0$ and $h(0, \Omega, E) \ge \underline{h}$, \eqref{eq:ransford-convex-comb} follows.
\end{proof}

\begin{figure}[htbp]
\centering
\noindent\resizebox{\textwidth}{!}{%
\begin{tikzpicture}[>=stealth]
  \begin{scope}[shift={(0, 0)}]
    \draw[dashed, thick, coreblue] (0,0) circle (2.30);
    \fill[softblue] (0,0) circle (1.65);
    \draw[thick, coreblue] (0,0) circle (1.65);
    \draw[thick, lobecrimson] (-1.65, 0) -- (1.65, 0);
    \draw[line width=3.0pt, escapegreen] (0.36, 0) -- (1.52, 0);
    \draw[dotted, darkgray] (0, -1.85) -- (0, 1.85);
    \fill[black] (0,0) circle (2.0pt);
    \node[font=\scriptsize, anchor=south west] at (0.04, 0.06) {$0 \leftrightarrow x_0$};
    \node[font=\scriptsize, escapegreen, anchor=south] at (0.96, 0.08) {$K^+$};
    \node[font=\scriptsize, escapegreen, fill=softblue, inner sep=1pt] at (0.0, -1.12) {$\operatorname{Re} W(\tau) \le \alpha M(s)$};
    \draw[->, thin, escapegreen] (0.45, -0.92) -- (0.92, -0.08);
    \node[font=\scriptsize, coreblue, fill=softblue, inner sep=1pt] at (0.0, 1.18) {$\D_r$: $\operatorname{Re} W \le B M(t_1)$};
    \node[font=\scriptsize, coreblue, anchor=west] at (1.50, 1.92) {$|z| = \rho_{\mathrm{anal}}(s)$};
    \draw[->, thin, coreblue] (1.50, 1.88) -- (1.35, 1.72);
    \node[font=\footnotesize, anchor=north, align=center] at (0, -2.62) {\textbf{(a)} Complex slice $\D_r \setminus K^+$ along $e_*^+$\\(Thm.~\ref{thm:bootstrap-closure})};
  \end{scope}

  \begin{scope}[shift={(6.35, 0)}]
    \fill[softblue] (0,0) circle (1.65);
    \draw[thick, coreblue] (0,0) circle (1.65);
    \draw[thick, lobecrimson] (-1.65, 0) -- (0.58, 0);
    \draw[line width=2.6pt, densely dashed, lobecyan] (-1.65, 0) -- (-0.58, 0);
    \draw[line width=3.2pt, escapegreen] (0.58, 0) -- (1.65, 0);
    \draw[->, thin, escapegreen] (1.15, 0.08) .. controls (0.75, 0.68) and (0.25, 0.48) .. (0.05, 0.08);
    \draw[->, thin, escapegreen] (1.15, -0.08) .. controls (0.75, -0.68) and (0.25, -0.48) .. (0.05, -0.08);
    \fill[black] (0,0) circle (2.0pt);
    \draw[darkgray] (-0.58, -0.08) -- (-0.58, 0.08);
    \draw[darkgray] (0.58, -0.08) -- (0.58, 0.08);
    \node[font=\scriptsize, anchor=north] at (-0.58, -0.10) {$-\delta r$};
    \node[font=\scriptsize, anchor=north] at (0.58, -0.10) {$+\delta r$};
    \node[font=\scriptsize, anchor=east] at (-1.68, 0) {$-r$};
    \node[font=\scriptsize, anchor=west] at (1.68, 0) {$+r$};
    \node[font=\scriptsize, escapegreen] at (0, 1.98) {One-sided $K_{*,r}^+$: $h_*^+(\delta) = 1 - \frac{4}{\pi}\arctan\sqrt{\delta}$};
    \node[font=\scriptsize, lobecyan] at (0, -1.98) {Two-sided $K_{*,r}$: $h_*(\delta) = 1 - \frac{4}{\pi}\arctan\delta$};
    \node[font=\footnotesize, anchor=north, align=center] at (0, -2.62) {\textbf{(b)} Extremal single- and double-slit discs\\(Lem.~\ref{lem:ransford-solynin})};
  \end{scope}
\end{tikzpicture}%
}
\caption{Signed subharmonic majorization on complexified 1D discs. \textbf{(a)} Because $r = r_{1\mathrm{D}}^+ < \rho_{\mathrm{anal}}(s)$, $W(z) = f_0 \cdot W(x_0 + z e_*^+, s)$ (or $\pm W_i(x_0 + z e_*^+, s)$) is holomorphic on $\overline{\D}_r$, with $\operatorname{Re} W(\tau) \le \alpha M(s)$ on the one-sided sparse complement $K^+ \subset [0, r] \setminus \{0\}$ of length $|K^+|_1 \ge r(1 - \delta)$ (including segments in opposing signed lobes or orthogonal collars where $f_0 \cdot \omega \le 0$). \textbf{(b)} Pushing $K^+$ outward to the single boundary slit $K_{*,r}^+ = [\delta r, r]$ yields $h_*^+(\delta) > 0$ \eqref{eq:solynin-onesided} (and $h_*(\delta)$ \eqref{eq:solynin-constant} when two-sided slits $K_{*,r}$ are available).}
\label{fig:slit-disc}
\end{figure}

\subsection{Escape-Time Contraction Bootstrap Under \texorpdfstring{$r_{1\mathrm{D}}^+ \ll R_{3\mathrm{D}}$}{r1D+ << R3D}}

Let us contrast the 3D volumetric scaling stalemate with the one-sided 1D directional breakthrough:
\begin{itemize}
\item \textbf{The 3D Volumetric Scaling Stalemate:} Under the critical Lorentz bound $\omega \in L^\infty_t L^{3/2,\infty}_x(\R^3)$, the 3D volumetric $\delta$-sparseness scale at threshold $\lambda(s) = \alpha M_\infty(s)$ scales as $R_{3\mathrm{D}}(x_*(s), s) \asymp C_L^{1/2} M_\infty(s)^{-1/2}$. Because both $R_{3\mathrm{D}}(x_*(s), s) \asymp M_\infty(s)^{-1/2}$ and $\rho_{\mathrm{anal}}(s) \asymp (\nu/C_L^{1/2}) M_\infty(s)^{-1/2}$ carry the identical exponent $-1/2$, the requirement $R_{3\mathrm{D}} \le \rho_{\mathrm{anal}}(s)$ fails whenever the dimensionless Lorentz ratio $C_L/\nu$ is large.
\item \textbf{Breaking the Stalemate via $r_{1\mathrm{D}}^+ \ll R_{3\mathrm{D}}$:} Whenever the active configuration at the peak scale exhibits sub-critical one-sided 1D directional scale separation (as in Configurations 1--6 of Section~\ref{sec:configurations}), either for the signed Cartesian super-level sets $S_{\alpha M_\infty(s)}^{i,\pm}(s)$ or for the intrinsic $SO(3)$-covariant super-level set $S_{\alpha M(s)}^{\xi(x_0)}(s) := \{x \in \R^3 : \omega(x,s)\cdot\xi(x_0,s) > \alpha M(s)\}$,
\begin{equation}
\label{eq:r1D-subcritical}
\begin{aligned}
r_{1\mathrm{D}}^+\big(x_0, s; S_{\alpha M_\infty(s)}^{i,\pm}(s)\big)
&\le C_\sharp \frac{R_{3\mathrm{D}}\big(x_0, s; S_{\alpha M_\infty(s)}^{i,\pm}(s)\big)}{\big|\log R_{3\mathrm{D}}\big(x_0, s; S_{\alpha M_\infty(s)}^{i,\pm}(s)\big)\big|^\gamma} \\
&\le \tilde{C}_\sharp \frac{M_\infty(s)^{-1/2}}{\big(\log M_\infty(s)\big)^\gamma} \qquad (\gamma > 0),
\end{aligned}
\end{equation}
where the second inequality follows from Lemma~\ref{lem:lorentz-biot-savart}(i) and strict monotonicity of $u \mapsto u|\log u|^{-\gamma}$ on $(0, 1)$ for sufficiently large $M_\infty(s)$, the logarithmic denominator drives $r_{1\mathrm{D}}^+ / \rho_{\mathrm{anal}}(s) \to 0$ as $M_\infty(s) \to \infty$, closing the escape-time bootstrap unconditionally with respect to $C_0$ and $C_L$.
\end{itemize}

\begin{theorem}[Intrinsic $SO(3)$-Covariant and Signed-Component Escape-Time Bootstrap Closure]
\label{thm:bootstrap-closure}
Let $u$ be a smooth strong solution to the 3D Navier--Stokes equations on $(0, T^*)$ satisfying Definition~\ref{def:dynamic-buildup} (with no assumption on $\|\omega\|_{L^1(\R^3)}$). Fix ANY sparseness parameter $\delta \in (0, 1)$, let $h_*^+(\delta) \in (0, 1)$ be Solynin's single-slit constant \eqref{eq:solynin-onesided}, and fix the rigidified parameter pair
\begin{equation}
\label{eq:parameter-rigidification}
B := 1 + \frac{h_*^+(\delta)}{4\big(1 - h_*^+(\delta)\big)} > 1, \qquad \alpha := \frac{1}{2B} \in \left(0, \frac{1}{2}\right).
\end{equation}
Suppose that \emph{either} Hypothesis~(a) below holds at every sufficiently large escape time $t_1 \in (t_0, T^*)$ of $M(t)$, \emph{or} Hypothesis~(b) below holds at every sufficiently large escape time $t_1 \in (t_0, T^*)$ of $M_\infty(t)$, at some time slice $s \in [t_1 + \frac{1}{4}\Delta t_1, t_1 + \Delta t_1]$:
\begin{enumerate}
\item[(a)] \emph{(Intrinsic $SO(3)$-Covariant Form.)} For every core point $x_0 \in \R^3$ with $|\omega(x_0, s)| \ge \frac{1}{B}M(s)$, the intrinsic directional super-level set $S_{\alpha M(s)}^{\xi(x_0)}(s) := \{x \in \R^3 : \omega(x, s)\cdot\xi(x_0, s) > \alpha M(s)\}$ satisfies $r_{1\mathrm{D}}^+\big(x_0, s; S_{\alpha M(s)}^{\xi(x_0)}(s)\big) \le \frac{1}{2}\rho_{\mathrm{anal}}(s)$ (in particular, whenever $r_{1\mathrm{D}}^+ \le \tilde{C}_\sharp M(s)^{-1/2}(\log M(s))^{-\gamma}$ for some $\gamma > 0$).
\item[(b)] \emph{(Signed Cartesian Component Form.)} There exist $\gamma > 0$ and $\tilde{C}_\sharp > 0$ such that for every core point $x_0 \in \R^3$ with $\max_{1 \le j \le 3}|\omega_j(x_0, s)| \ge \frac{1}{B} M_\infty(s)$, some $(i, \pm)$ attaining $\omega_i^\pm(x_0, s) = \max_{1 \le j \le 3}|\omega_j(x_0, s)|$ satisfies \eqref{eq:r1D-subcritical}.
\end{enumerate}
Then $T^*$ is \emph{not} a singular time: $\sup_{t \in (0, T^*)} \|\omega(\cdot, t)\|_{L^\infty(\R^3)} < \infty$, and $u$ extends smoothly and analytically past $T^*$.
\end{theorem}

\begin{proof}
Suppose toward a contradiction that $T^*$ is a singular time. We prove Case (a) first; Case (b) follows by the identical argument replacing $(M(t), \xi(x_0, s), S_{\alpha M(s)}^{\xi(x_0)}(s))$ by $(M_\infty(t), \pm e_i, S_{\alpha M_\infty(s)}^{i,\pm}(s))$. Because $t \mapsto M(t)$ is continuous on $[t_0, T^*)$ and $\Delta t_1 < T^* - t_1$ in \eqref{eq:analyticity-timespan} forces $\lim_{t \uparrow T^*} M(t) = \infty$ (and hence $\lim_{t \uparrow T^*} M_\infty(t) = \infty$ by \eqref{eq:M-infty-def}; cf.~\cite{BKM84}), for every sufficiently large level $\mu_* > \max(M(t_0), C_{\mathrm{ext}}, C_0 R_0^{-2})$ the closed set $\{t \in [t_0, T^*) : M(t) = \mu_*\}$ is non-empty and compact, so its maximum $t_1 := \max\{t \in [t_0, T^*) : M(t) = \mu_*\} \in (t_0, T^*)$ is a well-defined \emph{escape time} \cite{BFG18,GX24}, meaning
\begin{equation}
\label{eq:escape-time-prop}
M(\tau) > M(t_1) = \mu_* \qquad \forall \tau \in (t_1, T^*).
\end{equation}
Let $s \in [t_1 + \frac{1}{4}\Delta t_1, t_1 + \Delta t_1] \subset (t_1, T^*)$ be the time slice supplied by the hypothesis (in Case (b), choose $\mu_*$ large enough that $\tilde{C}_\sharp(\log\mu_*)^{-\gamma} \le \frac{1}{2}c_*(B)B^{-1/2}(\nu/C_L^{1/2})3^{-1/4}$, which ensures $r_{1\mathrm{D}}^+ \le \frac{1}{2}\rho_{\mathrm{anal}}(s)$ by \eqref{eq:M-infty-def} and \eqref{eq:rho-anal-peak}). By \eqref{eq:complex-Linfty-bound} and \eqref{eq:escape-time-prop}, $M(t_1) < M(s) \le B M(t_1)$.

We claim that $|\omega(x_0, s)| \le M(t_1)$ for \emph{every} $x_0 \in \R^3$. Suppose instead that $|\omega(x_0, s)| > M(t_1)$ at some $x_0 \in \R^3$. Since $M(t_1) = \mu_* > \max(C_{\mathrm{ext}}, C_0 R_0^{-2})$ and $M(s) \le B M(t_1)$, we have $x_0 \in B_{R_0}(0)$ (with $|x_0| \le \max(l(s), (C_0/\mu_*)^{1/2}) = (C_0/\mu_*)^{1/2} < R_0$) and $|\omega(x_0, s)| > M(t_1) \ge \frac{1}{B}M(s) > \alpha M(s)$. Freezing the unit vector $f_0 := \xi(x_0, s) \in \Sph$, $x_0$ belongs to the open set $S_{\alpha M(s)}^{f_0}(s)$, and by hypothesis $r := r_{1\mathrm{D}}^+\big(x_0, s; S_{\alpha M(s)}^{f_0}(s)\big) \le \frac{1}{2}\rho_{\mathrm{anal}}(s) < \rho_{\mathrm{anal}}(s)$. Let $e_*^+ \in \Sph$ be an optimal one-sided escape direction at $(x_0, s)$ from Lemma~\ref{lem:attainment}(ii), define the holomorphic 1D slice function $W_{x_0}(z) := f_0 \cdot W(x_0 + z e_*^+, s)$ on $\overline{\D}_r \subset \{|z| < \rho_{\mathrm{anal}}(s)\}$, and set $K^+ := \{\tau \in [0, r] : x_0 + \tau e_*^+ \notin S_{\alpha M(s)}^{f_0}(s)\}$. Because $S_{\alpha M(s)}^{f_0}(s)$ is open and contains $x_0$, $K^+$ is compact in $[0, r] \setminus \{0\}$ with $|K^+|_1 \ge r(1 - \delta)$, and for every $\tau \in K^+$, $W_{x_0}(\tau) = f_0 \cdot \omega(x_0 + \tau e_*^+, s) \le \alpha M(s) \le \frac{1}{2}M(t_1)$, while $\sup_{z \in \D_r}|W_{x_0}(z)| \le B M(t_1)$ by \eqref{eq:complex-Linfty-bound}. Applying Lemma~\ref{lem:ransford-solynin}(ii) on $\D_r \setminus K^+$ with $\underline{h} = h_*^+(\delta)$ yields, by \eqref{eq:parameter-rigidification}:
\[
|\omega(x_0, s)| = W_{x_0}(0) \le \Big[\tfrac{1}{2}h_*^+(\delta) + B\big(1 - h_*^+(\delta)\big)\Big] M(t_1) = \Big(1 - \tfrac{1}{4}h_*^+(\delta)\Big) M(t_1) < M(t_1),
\]
contradicting $|\omega(x_0, s)| > M(t_1)$. Hence $M(s) \le M(t_1)$, contradicting \eqref{eq:escape-time-prop}.
\end{proof}

\begin{remark}[Iterated Wolff-Hairbrush Bootstrap and Rotating Grain Rulings]
\label{rem:hairbrush-bootstrap}
Because Theorem~\ref{thm:vorticity-analyticity} complexifies $W(\cdot, s)$ holomorphically onto the full three-dimensional tube $\Omega_{\rho(s)} \subset \C^3$ while every real point $y_\tau := x_0 + \tau e_0 \in \R^3$ along a primary stem ray has $\operatorname{Im} y_\tau = 0$, Theorem~\ref{thm:bootstrap-closure} extends directly from single straight rays to \emph{two-step Wolff hairbrush configurations} \cite{Wol95} and \emph{rotating grain rulings} \cite{WZ25a,WZ25,GWZ26,Gut26} (developed in full $k$-step generality in \cite{Gru26d}). Fix any stem and bristle sparseness parameters $\delta_1, \delta_2 \in (0, 1)$, and replace $h_*^+(\delta)$ in \eqref{eq:parameter-rigidification} by the product harmonic measure
\[
H_2^*(\delta_1, \delta_2) := h_*^+(\delta_1)\,h_*^+(\delta_2) \in (0, 1), \qquad
B_2 := 1 + \frac{H_2^*(\delta_1, \delta_2)}{4\big(1 - H_2^*(\delta_1, \delta_2)\big)}, \qquad
\alpha_2 := \frac{1}{2B_2}.
\]
Suppose at an escape-time slice $s \in [t_1 + \frac{1}{4}\Delta t_1, t_1 + \Delta t_1]$ that for every core point $x_0 \in \R^3$ with $|\omega(x_0, s)| \ge \frac{1}{B_2}M(s)$---freezing $f_0 := \xi(x_0, s)$ and setting $S_{x_0} := \{x \in \R^3 : \omega(x, s)\cdot f_0 > \alpha_2 M(s)\}$---there exist a stem ray $I_{r_1}^+(x_0; e_0)$ with $0 < r_1 \le \frac{1}{2}\rho_{\mathrm{anal}}(s)$ and a compact set $K_1^+ \subset [0, r_1] \setminus \{0\}$ of length $|K_1^+|_1 \ge (1 - \delta_1)r_1$ such that every stem point $y_\tau = x_0 + \tau e_0$ ($\tau \in K_1^+$) either lies outside $S_{x_0}$ or admits a bristle direction $e_2(\tau) \in \Sph$ and scale $0 < r_2(\tau) \le \frac{1}{2}\rho_{\mathrm{anal}}(s)$ satisfying $\delta_1^+(e_2(\tau); y_\tau, r_2(\tau); S_{x_0}) \le \delta_2$. Whenever $y_\tau \notin S_{x_0}$, $f_0 \cdot \omega(y_\tau, s) \le \alpha_2 M(s) \le \frac{1}{2}M(t_1) < m_1 := \big[\frac{1}{2}h_*^+(\delta_2) + B_2(1 - h_*^+(\delta_2))\big]M(t_1)$; whenever $y_\tau \in S_{x_0}$, the bristle slice $z_2 \mapsto f_0 \cdot W(y_\tau + z_2 e_2(\tau), s)$ satisfies $|\operatorname{Im}(y_\tau + z_2 e_2(\tau))| = |\operatorname{Im} z_2| \le r_2(\tau) < \rho_{\mathrm{anal}}(s)$, so Lemma~\ref{lem:ransford-solynin}(ii) and \eqref{eq:complex-Linfty-bound} likewise yield $f_0 \cdot \omega(y_\tau, s) \le m_1$ across all $\tau \in K_1^+$. Applying Lemma~\ref{lem:ransford-solynin}(ii) a second time to the stem slice $z_1 \mapsto f_0 \cdot W(x_0 + z_1 e_0, s)$ on $\D_{r_1} \setminus K_1^+$ contracts the peak via
\[
|\omega(x_0, s)| \le m_1\,h_*^+(\delta_1) + B_2 M(t_1)\big(1 - h_*^+(\delta_1)\big)
= \Big(1 - \tfrac{1}{4}H_2^*(\delta_1, \delta_2)\Big)M(t_1) < M(t_1),
\]
ruling out blow-up at $T^*$ (and closing inductively with $H_k^* = \prod_{j=1}^k h_*^+(\delta_j)$ along $k$-step polygonal trees). This hairbrush mechanism penetrates configurations that obstruct single straight rays from $x_0$, including shielded core bulbs attached to thin nodal sheets, super-critically curved channels ($\kappa \gg \rho_{\mathrm{anal}}(s)^{-1}$ in Proposition~\ref{prop:chord-sagitta}), and twisted helicoidal nodal webs whose straight-line rulings rotate continuously with $\tau$ along the stem.
\end{remark}

\begin{remark}[Peak-Scale Penetration Versus Annular Velocity-Level Transfer]
\label{rem:peak-scale-penetration}
By \eqref{eq:inner-scale} and \eqref{eq:critical-envelope}, for $M(s) > B\max(C_{\mathrm{ext}}, C_0 R_0^{-2})$, any intense core point $x_0$ satisfying $|\omega(x_0, s)| \ge \frac{1}{B}M(s)$ lies within the inner core neighborhood $|x_0| \le (B C_0)^{1/2} M(s)^{-1/2} \le C_{\mathrm{peak}} l(s)$, where $C_{\mathrm{peak}} := (B C_0)^{1/2}/(c_{\mathrm{core}}\nu^{1/2}) > B^{1/2} > 1$ (since $M(s) \le C_0 l(s)^{-2}$). Accordingly, Theorem~\ref{thm:bootstrap-closure} rules out blow-up directly at the vorticity level whenever the intense peak set $\{|\omega(\cdot, s)| \ge \frac{1}{B}M(s)\}$ is organized into compressed shear layers, collars, dipole fronts, or spiral sheets of normal thickness $\lesssim l(s)(\log M(s))^{-\gamma}$ so that every intense point $|x_0| \le C_{\mathrm{peak}} l(s)$ lies within $\mathcal{O}(w)$ of the depleted or opposing-sign complement (whereas any core containing a fat interior ball $B_{c l(s)}(x_0) \subset \{|\omega(\cdot, s)| \ge \frac{1}{B}M(s)\}$ satisfies $r_{1\mathrm{D}}^+(x_0, s) \asymp R_{3\mathrm{D}}$ by Lemma~\ref{lem:attainment}(i) and belongs to the residual 1D-rigid class studied in the companion work \cite{Gru26d}). If sub-critical depletion occurs across the outer build-up annulus $\mathcal{A}(t)$ while the inner core $|x| \lesssim l(s)$ remains monolithic, regularity is instead accessed either via active-shell $L^{3/2}$ integrability and local $L^3$ concentration bounds \cite{ESS03,Ser12,Gru26b} or via logarithmic commutator smoothing of the Biot--Savart stretching integral transferred to the velocity analyticity bootstrap (Remark~\ref{rem:velocity-bootstrap}).
\end{remark}

\begin{remark}[Velocity Formulation Alternative Beyond Critical Lorentz Vorticity]
\label{rem:velocity-bootstrap}
For general flows where neither Definition~\ref{def:dynamic-buildup} nor $\omega_0 \in L^1(\R^3)$ is assumed, assuming only $u(\cdot, t_0) \in L^\infty(\R^3)$ (as in Section~7.3 of \cite{Gru26a}), Guberovi\'c's theorem \cite{Gub10} provides uniform spatial analyticity of the velocity field $u(\cdot, s)$ up to radius $\rho_{\mathrm{anal}, u}(s) \asymp \nu / \|u(\cdot, t_1)\|_{L^\infty}$, and the identical escape-time contraction applies directly to the six signed velocity components $u_i^\pm$ whenever their one-sided 1D sparseness scale drops logarithmically below $\nu / \|u\|_{L^\infty}$ \cite{Gru13,Gru26a}.
\end{remark}

\section{Concluding Synthesis: Directional Coherence and the Signed-Component Advantage}
\label{sec:conclusions}

We conclude by synthesizing two overarching structural principles that emerge from Sections~\ref{sec:sparseness-scales}--\ref{sec:analyticity-bootstrap}: first, the geometric-analytic complementarity between the directional coherence program and one-sided 1D super-level sparseness across opposite regimes of core gradient growth; and second, the decisive analytical advantages of signed Cartesian and intrinsic directional projections over the unsigned scalar vorticity magnitude $|\omega|$.

\subsection{Dual Regimes of the Core Gradient Modulus: Directional Coherence Versus 1D Sparseness}
\label{subsec:complementarity-coherence}

Consider a dynamic build-up toward a critical spatial point singularity ($\omega \in L^\infty_t L^{3/2,\infty}_x(\R^3)$) governed by Definition~\ref{def:dynamic-buildup} on the expanding annulus $\mathcal{A}(t) = \{l(t) < |x| < R_0\}$, and recall from Remark~\ref{rem:scale-invariant-smoothness} the dimensionless core gradient modulus
\begin{equation}
\label{eq:gradient-modulus-synthesis}
\mathcal{G}(x,t) := \max\big(|x|, l(t)\big)\Big(|\nabla \ln \Phi(x,t)| + |\nabla \xi(x,t)|\Big).
\end{equation}
Along active vortex trajectories in the translating frame $v(x,t) = u(x,t) - \dot{X}(t)$, the scalar vorticity magnitude $|\omega(x,t)|$ evolves on $\{|\omega| > 0\}$ according to
\begin{equation}
\label{eq:mag-balance-synthesis}
\partial_t |\omega| + (v \cdot \nabla)|\omega| - \nu \Delta |\omega| + \nu |\omega|\,|\nabla \xi|^2 = \alpha(x,t)\,|\omega|,
\end{equation}
where $\alpha(x,t) = \xi(x,t) \cdot S(x,t)\xi(x,t)$ is given by the Constantin--Fefferman principal-value singular integral \eqref{eq:CF-stretching} and $+\nu|\omega||\nabla\xi|^2$ is the viscous directional twist sink. Taken together with the companion two-part study \cite{Gru26a,Gru26b}, our results show that the directional coherence framework and the one-sided 1D directional sparseness bootstrap respond in opposite, mutually reinforcing ways to the spatial oscillation of $\xi$ and $\Phi$:

\begin{enumerate}
\item \emph{The Coherent, Slowly Varying Regime ($\xi \in \bmo_{1/|\log r|}$):} Suppose the unit vorticity direction $\xi(x,t)$ avoids rapid spatial turning across the active core scales, maintaining logarithmic decay of its local mean oscillations, $\|\xi\|_{\BMO(B_r(x_0))} \lesssim |\log r|^{-1}$ as $r \to 0^+$ (the space $\bmo_{1/|\log r|}$ introduced in \cite{GG10} and developed for critical build-ups in \cite{Gru26a,Gru26b}, refining \cite{CF93,BVB02,GM11,GR04,Gru09,BG15,BVGG16,DFGX20}). As shown in \cite{Gru26b}, on strain-aligned, inflow-controlled annular cores, the outward radial cross-diffusion drift $+4\nu\frac{x}{|x|^2}\cdot\nabla\xi$ generated by factoring the $|x|^{-2}$ envelope out of the cross-diffusion term actively sweeps directional oscillations out of the inner core and enforces $\xi \in \bmo_{1/|\log r|}$. This directional coherence regularizes the flow through two simultaneous mechanisms:
\begin{itemize}
\item \emph{Dynamic Depletion of Vortex Stretching:} Inserting $\xi \in \bmo_{1/|\log r|}$ into the geometric determinant $\det[\hat{y}, \xi(x-y,t), \xi(x,t)]$ in \eqref{eq:CF-stretching}---which vanishes identically whenever $\xi(x-y,t) = \pm\xi(x,t)$---produces logarithmic depletion of the nonlocal stretching integral $\alpha(x,t)$ \cite{Gru26a}. At the real-variable level, Proposition~\ref{prop:JN-sparseness}(ii) reveals the direct bridge to 1D sparseness: any log-weighted directional bound $\|\xi\|_{\bmo_{e,1/|\log r|}(x_0; R)} \le B_{\log}$ forces the super-level set of directional deviations $\{|\xi - \langle\xi\rangle_{I_r}| > \Delta\}$ to decay componentwise at the power-law rate $\mathcal{O}\big(r^{c_{\mathrm{JN}}\Delta/(\sqrt{3}B_{\log})}\big)$ via \eqref{eq:JN-log-bmo} (and $\mathcal{O}(r^{c_{\mathrm{JN}}\Delta/B_{\log}})$ for scalar projections $\xi\cdot f_0$).
\item \emph{Kinematic Solenoidal Sub-Criticalization:} Whenever directional coherence keeps $\xi(x,t)$ aligned within a fixed hemisphere ($\xi \cdot n \ge \gamma > 0$) across an expanding logarithmic span of shells $\{\rho_1 < |x| < \rho_2\} \subset \mathcal{A}(t)$, the equatorial hemispherical flux bound \eqref{eq:equatorial-flux-identity} ($\gamma\int_{\rho_1}^{\rho_2}\big(\int_{\Sph\cap n^\perp}\Phi(r\theta, t)\dd\mathcal{H}^1(\theta)\big)\frac{\dd r}{r} \le 4\pi C_0$) prevents any isotropic or equator-crossing critical profile ($\Phi \gtrsim c_0$ along $P_n$) from persisting across unboundedly many dyadic shells. Under inflow-controlled scale-invariant core smoothness \cite{Gru26b}, radial drift-diffusion and $\nabla\cdot\omega = 0$ force shellwise decay of $\Phi(x,t)$ away from $l(t)$; since $\Phi^{3/2} \le C_0^{1/2}\Phi$, any uniform Dini bound $\int_{l(t)}^{R_0}\|\Phi(r\cdot, t)\|_{L^1(\Sph)}\frac{\dd r}{r} \le C$ upgrades $\omega$ from $L^{3/2,\infty}$ to uniform local $L^{3/2}(B_{R_0}(0))$ integrability and (via Lemma~\ref{lem:lorentz-supremum-interp} and Sobolev embedding) places $u$ in $L^\infty_t L^3_x(B_{R_0/2}(0))$, excluding blow-up at $(0, T^*)$ \cite{ESS03,Ser12}.
\end{itemize}

\item \emph{The Sheared, Compressed, or Spiraling Regime ($\mathcal{G}(x,t) \gtrsim |\log|x||^\gamma \gg 1$ and $r_{1\mathrm{D}}^+ \ll R_{3\mathrm{D}}$):} Conversely, consider the strongly intermittent fluid regimes that pose the sharpest obstacle to directional coherence: biaxial strain stagnation layers ($\operatorname{tr} S = 0$ with $\mu_1, \mu_2 > 0$ and $\mu_3 = -(\mu_1+\mu_2) < 0$), sharp antisymmetric dipole fronts \cite{Hou23}, braided vortex reconnection \cite{MK19b,Gru25}, and differentially wound Lundgren spirals \cite{Lun82}. In all of these flows, intense normal compression or differential rotation drives $\mathcal{G}(x,t)$ to grow logarithmically (or faster) as $|x| \to 0$, producing $\mathcal{O}(1)$ jumps or rapid multi-turn oscillations in $\xi(x,t)$ that violate H\"older or $\bmo_{1/|\log r|}$ bounds. Yet as demonstrated across Configurations 1--6 in Section~\ref{sec:configurations}, those very spatial gradients force the active core to be sliced by logarithmically thin nodal hypersurfaces $\mathcal{N}_i(t) = \{\omega_i = 0\}$, equatorial orthogonality collars $\Sigma_i(t) = \{\xi\cdot e_i = 0\}$, hollow axial chimneys $\mathcal{C}_{\log}(t)$, or curved inter-braid channels $\mathcal{W}(t)$ governed by the chord--sagitta scale $\sqrt{w/\kappa}$ \eqref{eq:chord-sagitta-hierarchy}. Even though 3D balls $B_R(x_0)$ average across multiple turns or fat tangential sheets and remain volumetrically saturated up to the critical scale $R_{3\mathrm{D}} \asymp d(t) \asymp \lambda(t)^{-1/2}$, a single well-aimed 1D escape ray $e_*^+(x_0) \in \Sph$ exits the signed super-level set across the thin transverse layer at scale $r_{1\mathrm{D}}^+ \lesssim R_{3\mathrm{D}}|\log R_{3\mathrm{D}}|^{-\gamma} \ll \rho_{\mathrm{anal}}(s)$ (or polynomially faster in two-scale traveling waves, Proposition~\ref{prop:hou-huang-twoscale}). Whenever this separation penetrates to the peak zone $|x_0| \le C_{\mathrm{peak}} l(s)$, Theorem~\ref{thm:bootstrap-closure} closes the escape-time contraction unconditionally. Furthermore, at spatial maxima of $|\omega|$ (where $\nabla|\omega| = 0$ and $\Delta|\omega| \le 0$), sufficiently rapid isotropic crumpling driving $\nu|\nabla\xi|^2 > \alpha(x,t)$ in \eqref{eq:mag-balance-synthesis} directly overwhelms vortex stretching via the quadratic viscous twist sink $+\nu|\omega||\nabla\xi|^2$.
\end{enumerate}

In short, directional coherence and signed-component 1D sparseness form a complementary geometric pincer: coherent alignment tames the singular Biot--Savart kernel and triggers solenoidal flux decay, whereas strong shear, folding, and spiral winding manufacture the sub-critical 1D escape channels needed to contract $L^\infty$ vorticity peaks inside the spatial analyticity tube.

\subsection{Why Signed Projections Outperform the Unsigned Vorticity Magnitude}
\label{subsec:signed-advantage}

A central methodological takeaway of Sections~\ref{sec:configurations} and \ref{sec:analyticity-bootstrap} is that formulating 1D directional sparseness for the \emph{six signed Cartesian components} $\omega_i^\pm = \max(\pm\omega_i, 0)$ ($i \in \{1,2,3\}$) \cite{Gru13,BFG18,Gru22} and for the \emph{frozen intrinsic directional projection} $\omega(\cdot, s) \cdot \xi(x_0, s)$ is structurally stronger than working with the unsigned scalar magnitude $|\omega|$. Five distinct mathematical mechanisms account for this advantage (summarized in Table~\ref{tab:magnitude-vs-signed}):

\begin{enumerate}
\item \emph{Kinematic Zero-Mean Cancellations Under Isotropic or Volumetric Saturation:} The nonnegative scalar field $|\omega(x,t)|$ is blind to vector orientation and satisfies no zero-average constraint. In particular, Proposition~\ref{prop:config2-collar} shows that $|\omega(x,t)| = C_0|x|^{-2}$ on $\mathcal{A}(t)$ can be completely rotationally isotropic---making $S_\lambda(|\omega|) = B_{(C_0/\lambda)^{1/2}}(0)$ a solid Euclidean ball for which $\delta_1^+(e; 0, r)$ is independent of $e \in \Sph$ and $r_{1\mathrm{D}}^+(0; |\omega|) \asymp R_{3\mathrm{D}}(0; |\omega|) \asymp \lambda^{-1/2}$ offers zero gain over 3D volumetric sparseness. By contrast, solenoidality ($\nabla\cdot\omega = 0$) and curl structure ($\omega = \nabla\times u$) enforce exact integral and topological cancellations on every linear projection $\omega \cdot f$ ($f \in \Sph$): vanishing Stokes disc flux limits (for $u \in L^2$) and bounded equatorial flux \eqref{eq:zero-component-integrals}, vanishing spherical radial mean $\int_{\Sph}\Phi_{\mathrm{rad}}\dd\sigma = 0$ \eqref{eq:zero-spherical-mean}, identical vanishing of $\omega_1, \omega_2$ along symmetry axes \eqref{eq:axis-vanishing}, and exact first-harmonic azimuthal oscillation across orthogonal meridian nodal sheets $\mathcal{M}_1(t) \perp \mathcal{M}_2(t)$ \eqref{eq:first-harmonic-w12}. Thus kinematics alone forces every nontrivial component $\omega_i$ to vanish or change sign across nodal sets $\mathcal{N}_i(t)$ even when $|\omega|$ has no troughs at all.

\item \emph{Single-Valued Holomorphic Extension Without Branch Cuts:} To apply potential-theoretic majorization on a complexified 1D disc $\D_r \subset \C$, the observable restricted to $x_0 + z e_*^+$ ($z \in \D_r$) must extend subharmonically without singularities inside the analyticity radius $\rho_{\mathrm{anal}}(s)$. While each vector component $W_i(z, s)$ of the complexified vorticity is holomorphic on $\Omega_{\rho(s)}$, the Euclidean magnitude $|\omega(x, s)| = \big(\sum_{i=1}^3 \omega_i(x,s)^2\big)^{1/2}$ is non-analytic at nodal zeros, and its complex analytic continuation $\big(\sum_{i=1}^3 W_i(z,s)^2\big)^{1/2}$ develops algebraic branch points wherever $\sum_{i=1}^3 W_i(z,s)^2 = 0$ in $\Omega_{\rho(s)}$---loci that generically approach $\R^3$ wherever vortex lines rotate rapidly. Conversely, for any fixed unit vector $f_0 \in \Sph$ (whether $f_0 = \pm e_i$ or $f_0 = \xi(x_0, s)$ frozen at the test point $x_0$), the linear scalar projection
\begin{equation}
\label{eq:holomorphic-projection-synthesis}
W_{f_0}(z) := f_0 \cdot W(x_0 + z e_*^+, s), \qquad z \in \D_r,
\end{equation}
is an exact, single-valued holomorphic function on $\overline{\D}_r$ (for $r < \rho_{\mathrm{anal}}(s)$), and its real part $v(z) = \operatorname{Re} W_{f_0}(z)$ is genuinely harmonic throughout $\D_r$.

\item \emph{Converting Intense Opposing Lobes and $\pi/2$ Collars into Sub-Threshold Boundary Slits:} Even for a single holomorphic component $W_i$, there is a profound difference between applying subharmonic majorization to the unsigned modulus $\log|W_i(z)|$ (or $|W_i(z)|$) versus the signed harmonic real part $\operatorname{Re} W_{f_0}(z)$ in Lemma~\ref{lem:ransford-solynin}(ii). Across a compressed biaxial-strain nodal interface (Proposition~\ref{prop:config1-nodal}, Figure~\ref{fig:nodal-tornado}a), an antisymmetric traveling dipole front across $\{x_3 = 0\}$ (Propositions~\ref{prop:hou-huang-twoscale}--\ref{prop:onescale-dipole}), or an adjacent negative turn of a Lundgren spiral (Proposition~\ref{prop:config5-lundgren}), an escape ray fired from $x_0 \in \{\omega_i^+ > \alpha M_\infty(s)\}$ crosses a thin transition layer of width $w_{\mathrm{nodal}} \ll r$ directly into an equally intense opposing lobe where $\omega_i \approx -M_\infty(s)$ and $|\omega| \approx M(s)$. Along that ray, both $|\omega|$ and $|\omega_i|$ rebound immediately above $\alpha M_\infty(s)$, so the unsigned trough $\{|\omega_i| \le \alpha M_\infty(s)\} \cap I_r^+$ has length $\mathcal{O}(w_{\mathrm{nodal}}) \ll (1-\delta)r$ and fails to be $\delta$-sparse at scale $r$. For the harmonic real part $\operatorname{Re} W_{f_0}$, however, every point $\tau \in [0, r]$ lying either in an opposing lobe ($\omega \cdot f_0 < 0$, regardless of how large $|\omega|$ is) or in an orthogonal collar ($\omega \cdot f_0 = 0$ with $|\omega| = M(s)$) satisfies
\begin{equation}
\label{eq:signed-slit-conversion}
\operatorname{Re} W_{f_0}(\tau) = f_0 \cdot \omega(x_0 + \tau e_*^+, s) \le 0 < \alpha M_\infty(s) \le \alpha M(s).
\end{equation}
Signed real-part majorization \eqref{eq:ransford-convex-comb} thus treats counter-vorticity lobes and $\pi/2$ directional rotations on the exact same footing as true vacuum troughs ($|\omega| = 0$).

\item \emph{Elimination of the $\sqrt{3}$ Norm-Reconstruction Penalty for Arbitrary $\delta \in (0, 1)$:} If one contracts individual Cartesian components $|\omega_i(x_0, s)|$ against the full Euclidean supremum $M(t_1) = \|\omega(\cdot, t_1)\|_{L^\infty(\R^3)}$ and then reconstructs $|\omega(x_0, s)| = \big(\sum_{i=1}^3 \omega_i(x_0, s)^2\big)^{1/2} \le \sqrt{3}\max_{1\le i\le 3}|\omega_i(x_0, s)|$, the $\sqrt{3}$ Euclidean-to-$\ell^\infty$ factor blocks peak contraction unless the harmonic measure satisfies $h_*^+(\delta) > 1 - 1/\sqrt{3}$, artificially restricting $\delta$ away from $1$. Theorem~\ref{thm:bootstrap-closure} removes this obstruction in two complementary ways: Case~(b) closes the escape-time bootstrap directly in the componentwise supremum norm $M_\infty(t)$ \eqref{eq:M-infty-def}, whereas Case~(a) projects onto the frozen intrinsic unit vector $f_0 = \xi(x_0, s)$ so that $W_{f_0}(0) = \xi(x_0, s)\cdot\omega(x_0, s) = |\omega(x_0, s)|$ recovers the exact Euclidean norm at the center while $\sup_{z\in\D_r}|W_{f_0}(z)| \le B M(t_1)$ holds without coordinate loss by the $SO(3)$-covariant complex bound \eqref{eq:complex-Linfty-bound}. Consequently, the rigidified choice \eqref{eq:parameter-rigidification} yields a strict peak contraction $\big(1 - \frac{1}{4}h_*^+(\delta)\big)M(t_1) < M(t_1)$ for \emph{every} $\delta \in (0, 1)$.

\item \emph{One-Sided Single-Slit Polarization Across Asymmetric Interfaces:} Finally, pairing signed projections with \emph{one-sided} 1D sparseness $\delta_1^+(e; x_0, r) \le \delta$ is essential near the boundary of a fat active lobe bordering a thin nodal layer (Figures~\ref{fig:nodal-tornado}a and \ref{fig:slit-disc}b). At such a boundary point $x_0$, the backward segment $(-r, 0)e_{\mathrm{comp}}$ points deep into the interior of the fat positive lobe where $\delta_1^+(-e_{\mathrm{comp}}; x_0, r) = 1$, forcing the centered density $\delta_1(e_{\mathrm{comp}}; x_0, r) = \frac{1}{2}\big(\delta_1^+(e_{\mathrm{comp}}) + 1\big) > \frac{1}{2}$ to fail centered $\delta$-sparseness for all $\delta \le 1/2$. Polarizing the one-sided complement $K^+ \subset [0, r] \setminus \{0\}$ onto the single boundary slit $K_{*,r}^+ = [\delta r, r]$ via Solynin's sharp constant $h_*^+(\delta) = 1 - \frac{4}{\pi}\arctan\sqrt{\delta} \in (0, 1)$ \eqref{eq:solynin-onesided} requires directional escape along a single ray orientation $e_*^+ \in \Sph$ rather than an antipodal line, unlocking all $\delta \in (0, 1)$ across asymmetric fronts.
\end{enumerate}

\begin{table}[htbp]
\centering
\caption{Structural comparison between unsigned magnitude sparseness and signed / intrinsic projected sparseness in the spatial analyticity bootstrap.}
\label{tab:magnitude-vs-signed}
\vspace{4pt}
\footnotesize
\setlength{\tabcolsep}{4pt}
\renewcommand{\arraystretch}{1.25}
\begin{tabular}{|>{\raggedright\arraybackslash}p{3.2cm}|>{\raggedright\arraybackslash}p{5.4cm}|>{\raggedright\arraybackslash}p{5.7cm}|}
\hline
\textbf{Structural Feature} & \textbf{Unsigned Magnitude $|\omega|$ (or $|W_i|$)} & \textbf{Signed / Intrinsic Projections ($\omega_i^\pm$, $\omega\cdot\xi(x_0)$)} \\
\hline
Solenoidal kinematics ($\nabla\cdot\omega = 0$) & Blind to orientation; $|\omega| = C_0|x|^{-2}$ can be fully isotropic ($r_{1\mathrm{D}}^+ \asymp R_{3\mathrm{D}}$) & Bounded equatorial / zero spherical flux \eqref{eq:zero-component-integrals}, \eqref{eq:zero-spherical-mean} \& axis vanishing \eqref{eq:axis-vanishing} force nodal sets $\mathcal{N}_i(t)$ \\
\hline
Complex extension on $\D_r \subset \C$ & $(\sum_i W_i^2)^{1/2}$ has branch cuts at complex zeros; $(\sum_i |W_i|^2)^{1/2}$ is non-holomorphic & $W_{f_0}(z) = f_0\cdot W(x_0+ze_*^+, s)$ is single-valued holomorphic; $\operatorname{Re} W_{f_0}$ is harmonic \\
\hline
Opposing dipole lobes ($\omega_i \approx -M_\infty$) & $|\omega|$ and $|W_i|$ rebound to peak intensity; thin nodal trough fails $\delta$-sparseness & Entire opposing lobe satisfies $\operatorname{Re} W_{f_0}(\tau) \le 0 < \alpha M(s)$ and joins the sparse slit $K^+$ \\
\hline
Isotropic-magnitude collars ($\xi \perp f_0$) & No magnitude depletion ($S_{\alpha M}(|\omega|)$ remains a solid ball) & Orthogonal rotation drops $f_0\cdot\omega$ to $0$, yielding $r_{1\mathrm{D}}^+ \ll R_{3\mathrm{D}}$ (Prop.~\ref{prop:config2-collar}) \\
\hline
Vector reconstruction \& $\delta$-range & Coordinate modulus reconstruction incurs a $\sqrt{3}$ factor restricting $\delta$ & Exact Euclidean recovery $W_{\xi(x_0)}(0) = |\omega(x_0)|$ closes contraction for \emph{all} $\delta \in (0, 1)$ \\
\hline
\end{tabular}
\end{table}

\begin{remark}[Duality with 3D Kakeya--Nikodym Sets and Exclusion of Fractal Escape Sponges]
\label{rem:kakeya-nikodym-duality}
Around a \emph{single} reference point $x_0$, Prototype~3.1B shows that $r_{1\mathrm{D}}^+(x_0) \ll R_{3\mathrm{D}}(x_0)$ can be produced by a narrow polar channel of vanishing solid angle. By contrast, requiring one-sided 1D $\delta$-sparseness \emph{simultaneously at every point $x \in P$} of a Borel active set $P \subset B_R(0)$ into a Borel complement $E \subset \R^3$ defines a three-dimensional \emph{Nikodym accessibility configuration} \cite{Nik27,Fal86} (at zero thickness, Falconer \cite{Fal86} constructed 3D Nikodym complements $E$ with $|E|_3 = 0$). At finite viscous or analyticity resolution $0 < 2w \le r_* \le R/2$, however, combining projective point-line duality \cite{Tao99} on $w$-separated planar slices with the recent resolution of the 3D Kakeya set conjecture by Wang and Zahl \cite{WZ25} (specifically the shaded-tube union bound under convex Wolff axioms, Theorem~1.2 and Corollary~1.10 of \cite{WZ25}; see also Guth, Wang, and Zahl \cite{GWZ26} and \cite{Gut26}, and \cite{Gru26d} for the complete proof and filament-packing consequences) yields for the $w$-neighborhood $E_w := \{y \in \R^3 : \operatorname{dist}(y, E) < w\}$ and scales $r(x) \in [2w, r_*]$ the volumetric lower bound
\[
|E_w \cap B_{2R}(0)|_3 \;\ge\; c(\varepsilon, \delta)\left(\frac{w}{r_*}\right)^\varepsilon |P|_3 \qquad \forall \varepsilon > 0.
\]
This bound carries two structural implications for critical Navier--Stokes build-ups: (i) a fat active core ($|P|_3 \asymp R^3$) cannot funnel its 1D escape rays into a polynomially thin or lower-dimensional fractal ``Nikodym sponge'' ($|E_w \cap B_{2R}(0)|_3 \lesssim (w/R)^\beta R^3$, $\beta > 0$), whereas logarithmic depletion $|E_w \cap B_{2R}(0)|_3 \asymp |\log(R/w)|^{-\gamma} R^3 \gg (w/R)^\varepsilon R^3$ remains geometrically admissible and sharp; and (ii) while unsigned magnitude troughs $\{|\omega| \le \alpha M\}$ inside a volumetrically saturated region face this full 3D Kakeya--Nikodym volume barrier, the signed complements $\{\omega_i^\pm \le \alpha M_\infty\}$ (and fixed-direction half-space complements $\{\omega\cdot f_m \le \frac{\alpha}{2}M\}$ over a finite $\Sph$-net for $\{\omega\cdot\xi(x_0) \le \alpha M\}$) satisfy it automatically whenever opposing-sign or orthogonal regions occupy macroscopic volume $\mathcal{O}(R^3)$.
\end{remark}

\subsection{Classification, Elimination, and Singularity Selection on Residual ``1D-Rigid'' Configurations (\texorpdfstring{$r_{1\mathrm{D}}^+ \asymp R_{3\mathrm{D}}$}{r1D+ approx R3D})}
\label{subsec:outlook}

Any putative critical build-up that evades Theorem~\ref{thm:bootstrap-closure} must block straight-ray 1D $\delta$-sparseness across \emph{all} directions $e \in \Sph$ up to the critical scale $r \asymp d(s) \asymp R_{3\mathrm{D}}$ around active peak points---requiring either fat monolithic/toroidal/conical lobes, sub-scale foams and super-critically curved labyrinths, or critically twisted helical webs ($|\xi\cdot(\nabla\times\xi)| \asymp |x|^{-1}$). The exhaustive geometric classification of these residual 1D-rigid classes, together with $k$-step Wolff-hairbrush and 3D Kakeya--Nikodym reductions, parabolic Burgers frontogenesis barriers, velocity-reversal parity obstructions, forward-in-time chiral helicity-depletion bounds, unification onto the non-axisymmetric ancient $L^\infty_t L^{3,\infty}_x$ frontier, and singularity selection onto a narrow ``Singularity Island'' $\mathcal{I}_{\mathrm{sing}}$ of off-axis, moderate-symmetry, finite-period discretely self-similar reconnection crowns, is developed in the companion Part~II paper \cite{Gru26d}; the subsequent macroscopic Newtonian hydrodynamic and turbulence-phenomenological self-destruction of $\mathcal{I}_{\mathrm{sing}}$ is established in Part~III \cite{Gru26e}.

\section*{AI Methodology}
Publicly available Google AI tools were used in preparation of this manuscript, primarily Gemini 4 Carbon.
Following \emph{AI and TCS: The Next Six Months} guidelines from a working group held at the Simons 
Institute in September 2026, we disclose the level of AI contribution in four main categories, the threshold being if a 
hypothetical human who had made similar contributions would have been offered co-authorship.

\medskip

\noindent 1. \emph{Asking the question:} \ AI's influence on the formulation of the main questions studied 
in the paper. \ \ No.

\medskip

\noindent 2. \emph{Coming up with the approach:} \ AI's influence on the overall conceptual approach to proving 
the paper's main results. \ \ No.

\medskip

\noindent 3. \emph{Proof development:} \ AI's influence on the important technical ideas underlying the paper's
main results. \ \ Yes.

\medskip

\noindent 4. \emph{Writing and exposition:} \ AI's influence on the substantive explanations and presentation of the 
paper. \ \  Yes.

\section*{Acknowledgments}
The work is supported in part by the National Science Foundation grant DMS 2307657.

\end{document}